\documentclass[12pt]{article}
\usepackage{amsmath,amssymb,amsthm,mathtools,booktabs}
\usepackage[margin=1in]{geometry}
\usepackage{hyperref}
\newtheorem{theorem}{Theorem}[section]

\newtheorem{proposition}[theorem]{Proposition}
\newtheorem{corollary}[theorem]{Corollary}
\newtheorem{lemma}[theorem]{Lemma}

\newtheorem{conjecture}[theorem]{Conjecture}

\newcommand{\BSR}{\operatorname{BSR}}

\newcommand{\R}{\mathbb R}
\newcommand{\C}{\mathbb C}
\newcommand{\im}{\operatorname{im}}
\newcommand{\rk}{\operatorname{rank}}
\newcommand{\Sym}{\operatorname{Sym}}
\newcommand{\Span}{\operatorname{span}}
\newcommand{\inn}[2]{\langle #1,#2\rangle}
\newcommand{\secname}[1]{\section{#1}}

\newcommand{\rad}{\operatorname{rad}}
\newcommand{\PSD}{\operatorname{PSD}}

\newcommand{\dd}{\mathrm d}
\newcommand{\imathx}{\mathcal I}
\newcommand{\om}{\omega}

\newcommand{\HH}{\mathbb H}

\newcommand{\Vol}{\operatorname{vol}}
\newcommand{\exc}{\operatorname{E}}
\newcommand{\subp}[1]{\par\medskip\noindent\textbf{#1}\enspace}

\newcommand{\sph}{\mathbb S}

\newcommand{\GG}{\mathcal G}
\newcommand{\Gr}{\operatorname{Gr}}

\newcommand{\pr}{\operatorname{pr}}

\newcommand{\PP}{\mathbb P}

\newcommand{\FF}{\mathbb F}
\newcommand{\ann}{\operatorname{ann}}
\newcommand{\cof}{\operatorname{cof}}

\title{Exterior Squares, Inertia Bounds, and the Slope $8/3$ of
Four-Column Biquadratic Sums of Squares
\thanks{Zenodo. doi:10.5281/zenodo.25156415.}}
\author{Yi Xu\footnote{School of Mathematics, Southeast University, Nanjing 211189, China. Nanjing Center for Applied Mathematics, Nanjing 211135, China. Jiangsu Provincial Scientific Research Center of Applied Mathematics, Nanjing 211189, China. ({\tt yi.xu1983@hotmail.com})}
		\and {and \ Liqun Qi\footnote{Jiangsu Provincial Scientific Research Center of Applied Mathematics, Nanjing 211189, China.
			Department of Applied Mathematics, The Hong Kong Polytechnic University, Hung Hom, Kowloon, Hong Kong.
			({\tt maqilq@polyu.edu.hk})}
		}
	}

\date{December 18, 2026}

\begin{document}
\hypersetup{
  pdftitle={Exterior Squares, Inertia Bounds, and the Slope 8/3 of Four-Column Biquadratic Sums of Squares},
  pdfauthor={Yi Xu and Liqun Qi},
  pdfkeywords={biquadratic form; sum of squares; SOS rank; Pythagoras number; Zarankiewicz number; Gram spectrahedron; Hankel form; boundary method; quadratic persistence; exterior squares; inertia; characteristic classes; semidefinite programming},
  pdfsubject={Primary 11E25; Secondary 05C35, 13J30, 14M15, 14P10, 15A22, 15A63, 15A69, 57R20, 90C22}
}

\maketitle

\begin{abstract}
Let $P(m)=\BSR(m,4)$ be the maximum length of a real biquadratic sum of squares in $m$ rows and four columns. We prove, for $m\ge2$,
\[
 \left\lfloor(8m+1)/3\right\rfloor\le P(m)
 \le \frac{8m}{3}+\frac{\log_2\log_2m}{3}+\frac56 .
\]
The lower bound is sharp for forms with a unique Gram tensor and, for $m\ge3$, for forms with $m-3$ independent real zero tensors. For $m\ge3$ we also attain it on the strictly positive part of the SOS boundary. We vary the mixed blocks of a Gram tensor and count simultaneous real zeros of the resulting Schur complements. Circle moments on a disk bundle give a quadratic increase in the number of mixed relations at each reduction. The resulting integer bounds give equality on the left for $m\equiv1\pmod3$ through $52$. Exterior squares and characteristic classes also give equality for $m=5,6,9,12,15$.
At the ten determined orders with $4\le m\le18$, nine agree with the second-order number $z_2(m,4)$; the exception is $4\times4$, where $\BSR(4,4)=z_{2A}(4,4)=z_{2M}(4,4)=11>10=z_2(4,4)$. 
\end{abstract}


\secname{Introduction}\label{cns:1}
Let $A=\R^m$, $B=\R^4$ be spaces of linear forms in two sets of variables. Write $V=A\otimes B$, $R_2=\Sym^2 A\otimes\Sym^2 B$, and let $\mu:\Sym^2 V\to R_2$ be multiplication. Set $\Sigma_s=\{\sum_{i=1}^s f_i^2:f_i\in V\}$, $\Sigma=\bigcup_s\Sigma_s$ and $P(m)=\BSR(m,4)=\min\{s:\Sigma_s=\Sigma\}$. For a subspace $L\subset V$ write
\[
 \imathx(L)=\ker\mu\cap\Sym^2L,\qquad
 \Sigma(L)=\mu(\PSD(L)).
\]
Here $\PSD(L)\subset\Sym^2 L$ consists of sums of tensors $f\otimes f$, $f\in L$. Its dual is the cone of positive semidefinite forms on $L$.

For $F\in\Sigma$ its length $\ell(F)$ is the least $s$ with $F\in\Sigma_s$.
The maximum of this length is $P(m)$. All forms considered here are sums of
squares. The full cone of nonnegative forms may be larger.
Write $P(0)=0$, $P(1)=4$ and put
\[
 p(m)=\left\lfloor\frac{8m+1}{3}\right\rfloor,\qquad
 \exc(m)=3P(m)-8m .
\]
Thus $P(m)\le p(m)$ is equivalent to $\exc(m)\le1$.
We call a nonzero rank-one tensor simple and a subspace $u\otimes B$
with $u\ne0$ a full row.

The survey \cite{QO} asks for the five-row value and for bounds at
larger orders. The two-column case belongs to the theory of varieties
of minimal degree \cite{BPSV}. The three-column bound is $2m$
for $m\ge2$ \cite{Mar3,BDZ}. For four columns, the literature
includes the eleven-square bound for $4\times4$ \cite{Mar4},
lower bounds from quadratic persistence \cite{MP} and upper bounds
from the geometry of the SOS boundary \cite{MQO}.

We use a family of linear
costs on Gram tensors and study the supports selected by their optimal
dual slacks. Exterior squares convert the rank of each slack into a
bound on a dimension difference. Its evolution controls the growth of
$\exc(m)$.

\begin{theorem}\label{th:slope}
For every $m\ge2$,
\[
 p(m)\le P(m)\le
 \left\lfloor\frac{8m+\log_2\log_2 m+5/2}{3}\right\rfloor .
\]
In particular, $P(m)=8m/3+O(\log\log m)$ and $\lim_{m\to\infty}P(m)/m=8/3$.
\end{theorem}

For small and moderate orders the integer recurrence in Theorem~\ref{th:threshold} gives a sharper upper bound. The next result describes two classes of forms for which the lower bound is sharp.

\begin{theorem}\label{th:zero}
Let $m\ge2$. Then $\ell(F)\le p(m)$ if either of the following conditions holds.
\begin{enumerate}
\item $F$ has a unique positive semidefinite Gram tensor.
\item There are $z=\max(0,m-3)$ real zeros $(\alpha_i,\gamma_i)$ of $F$, where the
$\alpha_i\in A^*$ are linearly independent and $0\ne\gamma_i\in B^*$. The column
factors may repeat.
\end{enumerate}
For each $m$ an integral example satisfying both conditions has length $p(m)$.
\end{theorem}

The second condition permits three rows with no specified zero, and will be used
on the rows left after a compression. The next theorem concerns arbitrary sums of
squares.

\begin{theorem}\label{th:finite}
We have $P(m)=p(m)$ for $m=3j+1$, $1\le j\le17$, and for $m=2,3,5,6,9,12,15$. The values from five rows onwards are
\[
\begin{array}{c|rrrrrrrrrrr}
 m&5&6&7&9&10&12&13&15&16&19&22\\ \hline
 P(m)&13&16&19&24&27&32&35&40&43&51&59\\[4pt]
 m&25&28&31&34&37&40&43&46&49&52\\ \hline
 P(m)&67&75&83&91&99&107&115&123&131&139
\end{array}
\]
\end{theorem}

The second-order Zarankiewicz number \cite{LQ} and its extended
version \cite{OQY} arise from combinatorial constructions of biquadratic
sums of squares. Studies of the extended number include the values
at five, six and seven rows \cite{MZ} and the analysis of the
Chen--Chen configuration at twenty-one rows \cite{MQY}.
Section~\ref{cns:30} relates these parameters to $P(m)$.

\subp{Organization.}
Part~I treats five rows and the four-row bound. Part~II gives the construction, the support calculus and the two sharp classes in Theorem~\ref{th:zero}. In Part~III we first use an optimal slack to find a block with sufficiently many mixed relations. We then minimize over nested blocks, allowing the form to change. A count of real zeros on a single Schur complement leads to Theorems~\ref{th:threshold} and~\ref{th:slope} and settles the progression $3j+1$ above. Section~\ref{dualrank} strengthens the zero criterion by using the rank of a dual support. The last argument treats $6,9,12,15$ rows by induction. Only the fifteen-row case requires the compatibility of two levels proved in Section~\ref{sevenjoin}.

\clearpage
\begin{center}
\rule{0.55\linewidth}{0.4pt}\\[2pt]
{\scshape Part I. Five rows and the four-row bound}\\[2pt]
\rule{0.55\linewidth}{0.4pt}
\end{center}
\medskip

\secname{The five-row problem and the two steps of the proof}\label{cns:2}\label{sec:five}
Let $A$ and $B$ be real Euclidean spaces of linear forms of dimensions five and four. Put $V=A\otimes B$. A sum of squares (SOS) here is
\[
 F(x,y)=\sum_{i=1}^s f_i(x,y)^2,\qquad
 f_i\in V,\quad (x,y)\in A^*\times B^*.
\]
Question~10.1 of \cite{QO} asks for the maximum length $\BSR(5,4)$.

\begin{theorem}\label{th:54}
Every such $F$ has $\ell(F)\le13$. The construction in Section~\ref{p3:lower} attains this bound, so $\BSR(5,4)=13$.
\end{theorem}

Using the multiplication map $\mu$ of the introduction, define the Gram spectrahedron
\[
 \GG(F)=\{X\succeq0:\mu X=F\}.
\]
Gram tensors $X$ act from $V^*$ to $V$, and minimum Gram rank equals length by factoring $X$. The trace in fixed orthonormal product coordinates is prescribed by the sum of the coefficients of $x_i^2y_j^2$. Thus fibres are compact, and each set $\{\ell\le s\}$ is closed by taking convergent subsequences of bounded Gram tensors. Strict feasibility means there is an $X_0\succ0$ in the fibre. If the upper bound fails we may add $\epsilon\mu(\mathrm{Id}_V)$ for small $\epsilon>0$ and assume
\begin{equation}\label{ass}
     F\text{ is strictly feasible},\qquad \ell(F)\ge14 .
\end{equation}
In particular no member of $\GG(F)$ has a nonzero simple covector in its kernel, since $F$ is positive on nonzero projective pairs.

The proof turns on the existence of a single configuration
\begin{equation}\label{event}
 \begin{gathered}
 X\in\GG(F),\qquad E\subseteq\ker X,\qquad
 E\subseteq P\otimes Q,\qquad \dim E=\dim P=\dim Q=2,\\
                    P\subset A^*,\qquad Q\subset B^* .
 \end{gathered}
\end{equation}
All three planes are real. Equivalently the restriction of $X$ as a quadratic form to $P\otimes Q$ has rank two. Its rank cannot be smaller since fixing one nonzero factor gives an injective evaluation on the other plane, by \eqref{ass}. Thus two kernel relations belong to the very same representation. In Section~\ref{sec:local} we exclude \eqref{event} under \eqref{ass}. In Sections~\ref{sec:global}--\ref{sec:cup} we show that avoiding \eqref{event} under \eqref{ass} is impossible. The construction in Section~\ref{p3:lower} will also give the lower bound at five rows.

\secname{Compression, optimality and exterior products}\label{cns:3}\label{sec:basic}
We write $xb$ for $x\otimes b$ when $x\in A$, $b\in B$. Products within a symmetric square are symmetrized with factor $1/2$. Grouping monomials by their row and column multisets shows that
\[
 R(x,y;b,c)=(xb)(yc)-(xc)(yb)
\]
identifies $\Lambda^2 A\otimes\Lambda^2 B$ with $\imathx(V)$, by sending $(x\wedge y)\otimes(b\wedge c)$ to the displayed tensor. If $X$ has range $W$ of dimension fourteen under \eqref{ass}, then
\begin{equation}\label{ind}
                              \imathx(W)=0 .
\end{equation}
Indeed $X$ is positive definite on its range. A nonzero relation supported there gives a line meeting the boundary of the positive semidefinite cone on $W$ at a feasible point, by compactness. This would give rank at most thirteen.

\subp{Compression.}
Say $F$ is supported on $L$ if some Gram range lies in $L$. If $L$ contains $U\otimes B$, $\dim U=k$, write $s$ for the dimension of the projection of that Gram range to $L/(U\otimes B)$. Then
\begin{equation}\label{comp}
 \ell(F)\le s+\BSR(k,4)\le\dim L-4k+\BSR(k,4).
\end{equation}
Indeed an orthogonal change among the summands leaves just $s$ slots with nonzero projection. The other slots can be recompressed as a sum on $U\otimes B$. The transposed statement also holds. We use
\begin{equation}\label{small}
 \BSR(2,4)\le5,\qquad \BSR(5,2)\le6,\qquad \BSR(3,4)\le8.
\end{equation}
All three follow from Proposition~\ref{prop:smallblocks}. In particular, swapping the two sets of variables gives $\BSR(3,4)=\BSR(4,3)$ without changing the number of squares.

\subp{Optimizing on a subspace.}
Let $K\subseteq V$ and suppose $X_0$ is feasible and positive definite on $K$, with range $K$. Given $\lambda\in \imathx(K)^*$, minimize $\lambda(X-X_0)$ over feasible $X$ supported on $K$. By semidefinite duality with strict feasibility \cite{BV}, there exists a positive semidefinite dual slack $Y\in\Sym^2 K^*$ satisfying
\begin{equation}\label{dual}
 \inn{Y}{R}=\lambda(R)\quad(R\in \imathx(K)),\qquad
 YX=0\quad\text{for every minimizer }X.
\end{equation}
Indeed extend $\lambda$ to all symmetric tensors on $K$. The dual subtracts a functional in $\imathx(K)^\perp$, and equality of values gives zero trace pairing, hence the zero product. Conversely these conditions certify optimality, also if the zero product is checked at just one feasible $X$. Write $Y=T^*T$, where $T:K\to\R^r$ is onto and $r=\rk Y$, and put $L=\ker T$. All optimal Gram ranges lie in $L$.

For fixed $K,X_0$ the optimal slacks form a nonempty compact convex set. In fact $\inn{Y}{X_0}=\lambda(X_0-X)$ bounds the trace uniformly for bounded costs. The graph is closed by extracting a convergent subsequence of primal optimizers in \eqref{dual}. It is semialgebraic for semialgebraic families of costs, by projecting the equations and inequalities in \eqref{dual} with an existential feasible $X$ \cite{BCR}.

\subp{An exterior product test.}
Fix a unit volume form on $B$. Define $\omega$ by $\xi\wedge\eta=\omega(\xi,\eta)\Vol_B$ for $\xi,\eta\in\Lambda^2 B^*$. Its signature is $(3,3)$ by pairing complementary basis bivectors. Fix an orthogonal splitting for $\omega$ into positive and negative three-spaces, with projections $\pi_\pm$. For $\Phi=\sum_i e_i\otimes\phi_i\in A\otimes B^*$ and $z=\sum_i e_i^*\otimes z_i\in V^*$ set
\begin{equation}\label{wedge}
 L_\Phi z=\sum_i\phi_i\wedge z_i,\quad
 Q_\Phi(z)=\omega(L_\Phi z,L_\Phi z),\quad
 S(K)=\{\Phi:L_\Phi(K^\perp)=0\}.
\end{equation}
Here and below $K^\perp$ denotes the annihilator in the dual when the ambient spaces are dual. The tensor $Q_\Phi$ vanishes on every simple covector, so belongs to $\imathx(V)$. It is zero exactly for $\rk\Phi\le1$. For rank at least two, complete two independent $\phi_i$ to a basis and use the two complementary covectors in the corresponding $z_i$ to get a nonzero wedge square. For $\Phi\in S(K)$ polarization gives $Q_\Phi\in \imathx(K)$.

We will also use the identity
\begin{equation}\label{eq:obstruction}
 \sum_iQ_{\Phi_i}=0
 \quad\Longleftrightarrow\quad
 \sum_i\Phi_i(b)\wedge\Phi_i(c)=0\quad(b,c\in B).
\end{equation}
Indeed, evaluate on $\alpha\otimes\beta+\alpha'\otimes\beta'$ and
use the nondegenerate pairing of two-forms with the spanning set of
$\beta\wedge\beta'$. For a rank-one map we have
\begin{equation}\label{rank1}
 x\otimes\gamma\in S(K)\ \Longleftrightarrow\
            x\otimes\ker\gamma\subseteq K\qquad(0\ne\gamma\in B^*).
\end{equation}
If $\imathx(W)=0$ and $W$ contains no full row $x\otimes B$ with $x\ne0$, then
\begin{equation}\label{SW}
                             \dim S(W)\le1 .
\end{equation}
Otherwise two independent rank-one tensors in $S(W)$ must share a factor, since their sum has rank at most one. A common row gives a full row by \eqref{rank1}. A common column covector gives a two-by-three grid inside $W$, contradicting $\imathx(W)=0$.

For a slack as in \eqref{dual}, extend the coordinate functionals $z_1,\dots,z_r$ of $T$ arbitrarily to $V$. On $S(K)$ one has
\begin{equation}\label{M}
 M_\lambda(\Phi):=\lambda(Q_\Phi)
                =\sum_{s=1}^r\omega(L_\Phi z_s,L_\Phi z_s).
\end{equation}
On a subspace $H\subseteq S(K)$ with $M_\lambda\ge0$, the simultaneous vanishing of all $\pi_+L_\Phi z_s$ forces $L_\Phi z_s=0$ for every $s$, by negative definiteness on the other summand. Together with $K^\perp$ these $z_s$ span $L^\perp$. Thus
\begin{equation}\label{dimS}
                         \dim S(L)\ge\dim H-3r .
\end{equation}
The analogous assertion holds with both signs reversed.

\secname{Perturbations along a full row}\label{cns:4}\label{sec:full}
Let $0\ne u\in A$, $A=\R u\oplus A'$, and let $W=uB\oplus W'$ with $W'\subseteq A'\otimes B$. Write
\[
 J_u(W)=\ker\big[B\otimes W'\longrightarrow A'\otimes\Sym^2 B\big],
       \qquad b\otimes(xc)\longmapsto x\otimes(bc)
\]
where the multiplication formula extends by linearity from $A'\otimes B$. A member $D$ is a map $B^*\to W'$. Its symmetric off-diagonal block between $uB$ and $W'$ is a relation supported on $W$.

\begin{lemma}\label{lem:full}
If $\dim J_u(W)\ge5$ and $S(W)$ strictly contains $u\otimes B^*$, every SOS supported on $W$ has length at most $\dim W-2$.
\end{lemma}
\begin{proof}
Put $J=J_u(W)$. First take a Gram tensor $X$ positive definite on $W$. For each $D$ on the unit sphere $\sph(J)$ move along
\[
 X+t\begin{pmatrix}0&D^*\\D&0\end{pmatrix},\qquad t\ge0,
\]
up to the first singular point. The endpoint depends continuously on $D$, since after congruence making $X$ the identity the perturbation has a strictly negative least eigenvalue and $t$ is its negative reciprocal. Assume every endpoint has corank one. Its kernel line projects to a nonzero line in $B^*$, since the $W'$ diagonal block is positive definite. These lines vary continuously and lift to a unit vector $f(D)\in\sph(B^*)=S^3$ because $\sph(J)$ is simply connected. Then
\begin{equation}\label{nonco}
                              D f(D)\ne0.
\end{equation}
Indeed if this were zero, the perturbation would have zero quadratic value on the kernel vector, contradicting positivity of $X$.

Choose $0\ne\Phi=\sum e_i\otimes\phi_i\in S(W)$ with rows in $A'$ by subtracting its $u$ component. Use the volume isomorphism $*:\Lambda^2B^*\to\Lambda^2B$ given by contraction against $v,w$ with value $\omega(\,\cdot\,,v\wedge w)$. For $v\in B^*$ define
\[
                   D(v)_i=*(v\wedge\phi_i).
\]
As a tuple in $B\otimes(A'\otimes B)$ this belongs to $J$ and kills $v$. Indeed skew symmetry gives zero multiplication. Contracting in the second factor against $z$ annihilating $W'$ gives zero since $v\wedge L_\Phi z=0$, extending $z$ by zero on $uB$. This proves membership in $B\otimes W'$.

If $\rk\Phi\ge2$, normalize $D(v)$ for unit $v$ to obtain $g:S^3\to\sph(J)$. It never vanishes before normalization. By \eqref{nonco}, $f\circ g$ avoids $v$ at every $v$, so normalized straight-line interpolation gives a homotopy to the antipodal map. Its degree is nonzero, impossible since it factors through a sphere of dimension at least four.

If $\rk\Phi=1$, write $\Phi=x\otimes\gamma$ with $\|\gamma\|=1$. On $N=\sph(\gamma^\perp)\times S^1=S^2\times S^1$ put
\[
 h(n,t)=\cos t\,\gamma+\sin t\, n,\qquad
 g(n,t)=D(n)/\|D(n)\|.
\]
Then $g(n,t)h(n,t)=0$ since the bivectors kill both $n$ and $\gamma$. Here $g$ depends only on $n$, so $f\circ g$ factors through $S^2$ and induces zero on $H_3$. The map $h$ has degree $\pm2$, and $f\circ g$ avoids $h$ pointwise, hence is homotopic to $-h$. This would make the induced map nonzero on $H_3$, a contradiction \cite{Hat}. Thus some endpoint has corank at least two. For a singular initial tensor add $\epsilon\mathrm{Id}_W$ and pass to the limit using closedness of the length bound.
\end{proof}

\subp{Rows on which the cost vanishes.}
Suppose $D\subset A$, $D\otimes B\subseteq K$. For $y\in D$ write $T_y b=T(yb)$. Assume that for each such $y$ the functional on $B\otimes K$ given by
\begin{equation}\label{mixed}
       b\otimes f\longmapsto\inn{T_y b}{Tf}
\end{equation}
factors through multiplication $m:B\otimes K\to A\otimes\Sym^2 B$. This holds whenever $\lambda$ vanishes on all relations $\sum_j(y b_j) f_j$ with $\sum_j m(b_j\otimes f_j)=0$, by \eqref{dual}. Let
\[
   U=\{y\in D:T_y=0\},\qquad k=\dim U,\qquad d=\dim D-k.
\]

\begin{lemma}\label{lem:count}
If $u\in U\setminus0$ and $uB\subseteq W\subseteq L=\ker T$, one can choose the row complement $A'$ so that
\begin{equation}\label{count}
            \dim J_u(W)\ \ge\ 4(\dim W-4)-40+d .
\end{equation}
In particular if $d>0$ and $\dim W=14$, then $\imathx(W)\ne0$.
\end{lemma}
\begin{proof}
Choose $D_0$ complementary to $U$ in $D$ and take $A'$ containing $D_0$. Both $K$ and $W$ split off $uB$ by row projection. For a basis $y$ of $D_0$, extend the functionals induced by \eqref{mixed} on $m(B\otimes K)$ to the entire target. Their restrictions to $A'\otimes\Sym^2 B$ are independent. For a nonzero combination indexed by $y\in D_0$, evaluation at $y\otimes b^2$ gives $\|T_y b\|^2>0$ for some $b$. Each kills $m(B\otimes W')$. Its target has dimension $4\cdot10=40$, proving the bound. Nonzero mixed blocks give nonzero relations.
\end{proof}

\begin{lemma}\label{lem:slice}
Under \eqref{mixed}, a maximal-rank slice $M_b:D\to\R^r$, $x\mapsto T_x b$, has kernel $U$. Thus $r\ge d$. If $r=d>0$, some $T_x$ with $x\in D$ has rank one.
\end{lemma}
\begin{proof}
Put $M_c x=T_xc$ on $D$. We use only the identities
\[
 \langle M_b x,M_c y\rangle=\langle M_c x,M_b y\rangle
                  \qquad (x,y\in D),
\]
which follow from \eqref{mixed}. Choose a basis $b_1,\ldots,b_s$
of the column space. Starting at $D_0=D$, put
$D_i=D_{i-1}\cap\ker M_{b_i}$ and choose
$D_{i-1}=F_i\oplus D_i$. Thus $D_s=U$.
The spaces $M_{b_i}F_i$ are pairwise orthogonal. Indeed, for $i<j$
we may move $M_{b_i}$ to the vector in $F_j$, which it kills.
They have total dimension $\sum_i\dim F_i=d$, proving $r\ge d$.

Apply $M_{\sum_i t_i b_i}$ to the concatenated bases of the $F_i$
and take their exterior product. The coefficient of
$\prod_i t_i^{\dim F_i}$ is the exterior product of the corresponding
$M_{b_i}$-images, which is nonzero. In fact only the first group can
supply $t_1$, then only the second can supply $t_2$, and so on.
Thus a generic slice is injective modulo $U$, and every slice of
maximal rank has kernel $U$.
If $r=d>0$, identify $D/U$ with the target by such a slice.
In these coordinates one matrix is the identity, so the displayed
symmetry first makes every matrix symmetric and then makes them
commute. A simultaneous orthogonal eigenbasis gives the assertion.
\end{proof}

\secname{Two kernel relations on one block}\label{cns:5}\label{sec:local}
\begin{proposition}\label{prop:local}
Under \eqref{ass}, the event \eqref{event} cannot occur.
\end{proposition}
\begin{proof}
Suppose \eqref{event} holds. Set $D=\ann P\subset A$, $C=\ann Q\subset B$ and take orthogonal complements $A=D\oplus R$, $B=C\oplus H$. Thus $\dim D=3$ and $R,C,H$ have dimension two. Let
\begin{equation}\label{K}
 K=E^\perp=(D\otimes B)\oplus(R\otimes C)\oplus G,\qquad
 G=E^\perp\cap(R\otimes H).
\end{equation}
Here $\dim G=2$ and $\dim K=18$. All nonzero elements of $E$ are invertible as maps $R\to Q$, since there is no simple element. In particular the only full rows in $K$ have row vectors in $D$. For each nonzero $\eta\in H^*$, evaluation
\begin{equation}\label{evalG}
               G\longrightarrow R,\qquad g\longmapsto
                        (\mathrm{Id}_R\otimes\eta)g
\end{equation}
is an isomorphism. Failure of surjectivity gives a nonzero simple covector in $E$ by duality.

The form is supported on $K$. We may replace it temporarily by $F+\epsilon\mu(\mathrm{Id}_K)$, taking $\epsilon$ sufficiently small to maintain $\ell\ge14$. We now have a feasible tensor positive definite on $K$, with $E$ still in its kernel. All arguments in this proof use only this restricted strict feasibility, the lower bound on length and the absence of simple elements in $E$.

\subp{A cost on the complementary columns.}
There is a splitting
\[
 S(K)=(D\otimes B^*)\oplus S_0,\qquad S_0\subset R\otimes Q,\qquad
                              \dim S_0=2 .
\]
Indeed choose a basis $z_1,z_2$ of $E$. In two row coordinates on $R$ the entries of $z_1$ form a basis of $Q$. The $C^*\wedge Q$ component of $L_\Phi z_1=0$ forces both active row covectors of $\Phi$ to lie in $Q$ (identifying $C^*$ with the orthogonal complement of $Q$). In $R\otimes Q$ the two equations $L_\Phi z_i=0$ are independent scalar equations, by nondegeneracy of the wedge pairing into $\Lambda^2Q$ in each row. A nonzero $x\otimes\gamma\in S_0$ would give both $z_i(x)$ proportional to $\gamma$, making a nonzero linear combination of the $z_i$ singular. Thus the determinant is definite on $S_0$.

Project a relation in $\imathx(K)$ to $\Sym^2(R\otimes C)$ along \eqref{K}. It is still a relation by projection of both variable spaces, hence a multiple of the single rectangle there. Take $\lambda$ to be this coefficient with a choice of sign. For $\Phi\in S(K)$ the coefficient of $Q_\Phi$ is a fixed nonzero constant times the determinant of its $S_0$ component. Indeed the two $Q$ covectors wedge with the two complementary column covectors in \eqref{wedge}. Consequently one can choose the sign so that
\begin{equation}\label{localM}
     M_\lambda\ge0\text{ on all of }S(K),\qquad \dim S(K)=14 .
\end{equation}
The cost is nonzero, and it vanishes on mixed relations with one row in $D$.

Apply \eqref{dual} on $K$ with this cost. Keep $T,r,L,U,k,d$ as in Section~\ref{sec:full}. Thus $1\le r\le4$ since every primal optimum has rank at least fourteen. The projection of any optimal Gram range to $K/(D\otimes B)$ is onto. Otherwise at most five summands project nontrivially after an orthogonal change. The remaining sum on $D\otimes B$ has length at most eight by \eqref{small}, giving $5+8=13$ in \eqref{comp}. Hence $T(D\otimes B)=\R^r$, since $T$ kills that optimal range. In particular $d=3-k>0$.

\subp{No rank-one row on $D$.}
Suppose $T_x b=v\gamma(b)$ for some $x\in D$, unit $v\in\R^r$ and nonzero $\gamma\in B^*$. Set $z=v^*T\in K^*$. We prove that $z$ extends to a simple covector on $V$. By \eqref{mixed} the functional $\gamma\otimes z$ factors through multiplication. On $D\otimes B$ this gives
\[
             \gamma(b)z(yc)=\gamma(c)z(yb)\qquad (y\in D).
\]
Thus $z$ is of the required form $\alpha\otimes\gamma$ there. Write $r_1,r_2$ for a basis of $R$ and $z_i'(c)=z(r_i c)$ for $c\in C$. Factorization also gives
\begin{align}
 \gamma(c')z_i'(c)&=\gamma(c)z_i'(c')\qquad(c,c'\in C),\nonumber\\
 \gamma(c)z(g)&=\sum_{i=1}^2\gamma(h_i)z_i'(c)
         \qquad\big(g=\textstyle\sum_i r_i h_i\in G,\ c\in C\big).\label{zg}
\end{align}
For the second line multiply $g$ by $c$ and move the factors $h_i$ outside. If $\gamma|_C\ne0$, the first line gives $z_i'=\alpha_i\gamma|_C$, and the second forces $z(g)=\sum_i\alpha_i\gamma(h_i)$. If $\gamma|_C=0$, the vectors $(\gamma(h_1),\gamma(h_2))$ fill $\R^2$ by \eqref{evalG}. Hence $z_i'=0$ and one can choose $\alpha_i$ to represent $z|_G$ by the same formula. Taking $\alpha(r_i)=\alpha_i$ completes the extension in both cases.

Now $z^2$ annihilates $\imathx(K)$, so its pairing with a feasible tensor on $K$ is constant. This value is positive at the positive definite tensor since $z\ne0$, yet zero at an optimum. This contradiction and Lemma~\ref{lem:slice} give
\[
                       r\ge d+1=4-k.
\]

\subp{The final ranks.}
If $k=2$ then $r\ge2$ and compression on $L$ gives $\ell\le18-r-8+5\le13$. Thus $k\le1$, leaving only $r=4$ or $3$. For $k=1$ and $r=4$ the next paragraph applies unchanged, since it uses only $\dim L=18-r$ and $\dim S(L)\ge14-3r$. By \eqref{dimS} and \eqref{localM},
\[
             \dim L=18-r,\qquad \dim S(L)\ge14-3r .
\]
If $r=4$, the optimal range equals $L$, of dimension fourteen, and $\imathx(L)=0$. As $\dim S(L)\ge2$, \eqref{SW} forces a full row. It belongs to $D$, so Lemma~\ref{lem:count} contradicts $\imathx(L)=0$. If $r=3$, then $k=1$ and $d=2$. For $0\ne u\in U$ we have
\[
         \dim L=15,\qquad \dim S(L)\ge5,\qquad \dim J_u(L)\ge6 .
\]
Lemma~\ref{lem:full} gives length at most thirteen, the final contradiction.
\end{proof}

\secname{Optimizing over two oriented Grassmannians}\label{cns:6}\label{sec:global}
We return to $F$ under \eqref{ass}, on the full space $V$. Let
\[
     M=\Gr_2^+(A^*)\times\Gr_2^+(B^*)
\]
be the product of oriented real two-plane Grassmannians. At $(P,Q)\in M$ denote the oriented unit bivectors by $\sigma\in\Lambda^2 A^*$ and $\tau\in\Lambda^2 B^*$. Let $D=\ann P$, $C=\ann Q$ as before. For the primary optimization use
\begin{equation}\label{pure}
        \lambda\big(R(x,y;b,c)\big)=\sigma(x,y)\tau(b,c)
\end{equation}
on $\imathx(V)$. Let $\mathcal Z$ consist of all triples $(P,Q,Y)$ with $Y$ an optimal slack for this cost. By Section~\ref{sec:basic} this is compact semialgebraic, with nonempty convex fibres over $M$. Indeed oriented planes may be represented by their simple unit bivectors.

Fix one triple and write $Y=T^*T$ with $T:V\to\R^l$ onto, $L=\ker T$. Use $T_b:A\to\R^l$ for the column slices $x\mapsto T(xb)$. We have
\begin{equation}\label{flat}
 \inn{T_b x}{T_c y}-\inn{T_c x}{T_b y}
                  =\sigma(x,y)\tau(b,c),\qquad 1\le l\le6 .
\end{equation}
The rank bound follows from the optimal range in $L$ and \eqref{ass}. Every unused row, i.e.\ $x$ with $T(xB)=0$, lies in $D$ by \eqref{flat}. Condition \eqref{mixed} holds for $D$ by the cost formula, since mixed relations project to zero after quotienting by $D$. Let $k$ be the dimension of unused rows, $d=3-k$, and $a=5-k$ the dimension of the row support of $T$. Here the row support of a tensor map is the span in $A^*$ of the row coefficients of its coordinate covectors, the annihilator of its unused rows.

No nonzero simple covector belongs to $\im Y\subseteq\ker X$ for an optimal $X$. We will also use the stronger fact that a nonzero component of $T$ obtained by orthogonal projection in its target cannot have zero cost on all rectangles. Indeed its squared Gram functional would annihilate $\imathx(V)$, have positive pairing with $X_0\succ0$, and vanish on $X$.

Define the integer
\begin{equation}\label{rho}
       \rho=\rk\big[C\to\operatorname{Hom}(A,\R^l),\ b\mapsto T_b\big]
             \in\{0,1,2\}.
\end{equation}
It is intrinsic, since the kernel consists of $b\in C$ with $A\otimes b\subseteq\ker Y$. It is semialgebraic as a rank condition. The largest value needs a rank analysis.

\begin{lemma}\label{lem:rho2}
If $\rho=2$, then $(l,k)=(6,0)$ or $(5,1)$. In the second case, for an unused row $u\ne0$,
\[
        \dim J_u(L)\ge6,\qquad S(L)=u\otimes B^*.
\]
In either case every rank-fourteen optimal range $W$ contains no full row.
\end{lemma}
\begin{proof}
Let $E_0=T(A\otimes C)$, $E_1=E_0^\perp\subseteq\R^l$, and let $T^0,T^1$ be the orthogonal components of $T$. Write $l_0=\dim E_0$ and $h=\dim E_1$, so $l=l_0+h$. The $h$ independent coordinate covectors of $T^1$ are supported on $A^*\otimes Q$ and kill the optimal range. Thus that range projects modulo $A\otimes C$ to dimension at most $10-h$. Compression gives
\begin{equation}\label{hbound}
                      14\le10-h+6,\qquad h\le2 .
\end{equation}
This bound holds for all $\rho$.

Let $R_0,R_1\subseteq A^*$ be the row supports of $T^0,T^1$ and put $a_0=\dim R_0$. For an oriented orthonormal basis $(q_1,q_2)$ of $Q$, the coordinates of $T^1$ in an orthonormal target basis have the form
\[
       \alpha_i\otimes q_1+\beta_i\otimes q_2,\qquad 1\le i\le h .
\]
Thus $R_1$ is the span of the $\alpha_i,\beta_i$. The right side of \eqref{flat} for $T^0$ alone is $\sigma_0(x,y)\tau(b,c)$ where
\begin{equation}\label{sigma0}
 \Omega=\sum_i\alpha_i\wedge\beta_i,\qquad
 \sigma_0=\sigma-\Omega\in\Lambda^2 R_0.
\end{equation}
As $l_0>0$ here, $\sigma_0\ne0$ by the observation following \eqref{flat}.

\subp{Support count.}
We claim $p:=\dim(R_0+R_1)-a_0=a-a_0\le h$. This is immediate for $h=0$. For $h=1$, $p=2$ would give two disjoint supports with nonzero alternating forms $\sigma_0,\Omega$, making $\rk\sigma\ge4$. For $h=2$ and $\dim R_1=4$, $\Omega$ is nondegenerate on $R_1^*$. Contraction of $\sigma$ by vectors in $\ann R_0$ equals contraction of $\Omega$ there, and has rank $p$ since the restriction $\ann R_0\to R_1^*$ has rank $p$. Hence $p\le2$. If $\dim R_1=3$ and $p=3$, the supports are again disjoint and $\Omega\ne0$. Indeed the two nonzero simple bivectors could cancel only with identical support planes, as each coordinate covector has rank two. The smaller dimensions give the claim directly.

\subp{Maximal column slices.}
Choose $b\in C$ maximizing $\rk T^0_b$ on $C$. The orthogonal decomposition in Lemma~\ref{lem:slice}, applied with column space $C$ using \eqref{flat} for $T^0$, shows that $T^0_c$ kills $\ker T^0_b$ for all $c\in C$. For $x$ in this kernel and any $w\in B$,
\[
       \inn{T^0_w x}{T^0_c y}=\inn{T^0_c x}{T^0_w y}=0
                            \qquad(c\in C,\ y\in A).
\]
As the $T^0_c y$ span $E_0$, $x$ is an unused row of $T^0$. Consequently $l_0\ge a_0$.

Suppose $l_0=a_0$. Identify the effective row quotient $A/\ann R_0$ with $E_0$ by $T^0_b$. Complete $b$ to a basis $b,c$ of $C$, and choose two more vectors of $B$ dual to $q_1,q_2$ in $C^\perp$. In these coordinates the four slices of $T^0$ are
\[
                             \mathrm{Id},\ S,\ M_1,\ M_2 .
\]
Equation \eqref{flat} with $b$ gives symmetry of the last three. With $c$ it gives $[S,M_i]=0$, and $\sigma_0$ is represented on the quotient by $[M_1,M_2]$. Since $\rho=2$, $S$ is not scalar. On each of its distinct eigenspaces the commutator must be nonzero. Otherwise simultaneous orthogonal diagonalization on that eigenspace gives a common eigenvector of all three matrices. Pairing $T^0$ with that vector then gives a nonzero simple covector in $\im Y$. There are at least two eigenspaces, and a nonzero skew matrix has rank at least two. Hence
\begin{equation}\label{sigmarank}
                  l_0=a_0\quad\Longrightarrow\quad \rk\sigma_0\ge4.
\end{equation}

\subp{Combining the counts.}
If $l_0>a_0$, then $l\ge a+1=6-k$ by $p\le h$. For $k=2,3$ compression on $L$ gives
\[
                 \ell(F)\le20-l-4k+(3k-1)\le13 .
\]
In the equality case $l_0=a_0$, \eqref{sigmarank} excludes $h=0$. For $h=2$ it forces $l\ge6$. For $h=1$ and $l\le5$ it forces $a_0=l_0=4$. The support of $\sigma_0$ now has dimension four and is contained in both $R_0$ and $P+R_1$, the latter of dimension at most four. Thus $R_0=P+R_1$, $a=4$ and $(l,k)=(5,1)$.

Whenever $l=6$, $\dim L=14$ and $L$ is the optimal range. If $k=3$ compression already gives $\ell\le14-12+8$. If $0<k<3$ then $d>0$ and Lemma~\ref{lem:count} contradicts \eqref{ind}. This leaves $(6,0)$ or $(5,1)$. In the latter case $\dim L=15$, $d=2$, and \eqref{count} gives $\dim J_u(L)\ge6$. Lemma~\ref{lem:full} forces $S(L)=u\otimes B^*$. A full row in any rank-fourteen optimal range would be unused and contradict Lemma~\ref{lem:count}. This proves the lemma.
\end{proof}

\secname{Cohomology on the graph of optima}\label{cns:7}\label{sec:coh}
Use cohomology with coefficients in $\FF_3$ from now on, and write the same symbols for classes and their pullbacks. Orient $C$ by $Q\oplus C=B^*$ using the metric identification and the fixed orientation of $B$. For the tautological plane bundles let
\[
                      x=e(P),\qquad y=e(Q),\qquad z=e(C).
\]
We use the following standard facts. A double covering induces an injection by transfer since $2$ is a unit. For an oriented real plane the Euler class is the first Chern class of its associated complex line. The complexification of the real plane has total Chern class $(1+e)(1-e)$. We use the Whitney product formulas and naturality \cite{Hat,MS}.

For a continuous surjection of compact semialgebraic spaces, if every fibre has vanishing reduced cohomology in degrees $0$ through $n-1$, pullback is injective in degree $n$ by Vietoris--Begle \cite{Sky}. We use this for semialgebraic maps, so compact spaces and fibres here are triangulable and the compact-space cohomology agrees with singular cohomology. In particular
\begin{equation}\label{VB1}
            H^*(M;\FF_3)\longrightarrow H^*(\mathcal Z;\FF_3)
                          \quad\text{is injective}
\end{equation}
by the convex fibres. No continuous choice of an optimizer is needed.

\begin{lemma}\label{lem:xz}
On every compact semialgebraic subset $Z$ of $\{\rho=2\}\subseteq\mathcal Z$, the class $xz$ vanishes.
\end{lemma}
\begin{proof}
\subp{Adjoining a Gram tensor of constant rank.}
Let $\widehat Z$ consist of points of $Z$ together with a feasible $X$ satisfying $YX=0$, $\rk X\le14$. This incidence is compact semialgebraic. All these $X$ have rank fourteen by \eqref{ass}. We show that the projection onto $Z$ is surjective with fibres either points or spheres of dimension at least five.

For $l=6$, $L=\ker Y$ has dimension fourteen. The optimal tensor on $L$ is unique by \eqref{ind}. For $l=5$, Lemma~\ref{lem:rho2} gives $\dim L=15$. If no optimal tensor is positive definite on $L$, all optimal ranges coincide, since the mean of two positive semidefinite tensors has range the sum of their ranges. Uniqueness follows again by \eqref{ind}. Otherwise the optimal tensors are exactly the feasible tensors on $L$, and form a compact convex body with nonempty relative interior in an affine translate of $\imathx(L)$. Its dimension is at least six by the mixed blocks of Lemma~\ref{lem:rho2}. Its relative boundary consists precisely of the singular members on $L$, all of rank fourteen. Indeed a singular member cannot be extended past itself on a line from a positive definite member, by evaluation on a kernel vector. Radial projection from an interior point identifies this boundary with a sphere of dimension at least five. Thus Vietoris--Begle gives
\begin{equation}\label{VB2}
                H^4(Z;\FF_3)\lhook\joinrel\longrightarrow
                         H^4(\widehat Z;\FF_3).
\end{equation}

\subp{Two maps between bundles of rank eighteen.}
Over $\widehat Z$ let $\mathcal N=\ker X\subseteq V^*$, of constant rank six, and let $W=\im X$. In the trivial bundle $A\otimes B^*$ the quadratic form $M_\lambda$ of \eqref{M} for \eqref{pure} depends only on the projection to $\operatorname{Hom}(C,P)$, using the metrics. It is a fixed nonzero multiple of the determinant there. Indeed in oriented orthonormal bases adapted to $P,Q$ the cost extracts the rectangle for the first two rows and first two columns. In a positive column coframe $\eta_1,\dots,\eta_4$ with $\tau=\eta_1\wedge\eta_2$, the coefficient is
\[
 2\omega(\phi_1\wedge\eta_1,\phi_2\wedge\eta_2)
       =-2(\phi_{13}\phi_{24}-\phi_{14}\phi_{23}),
\]
where $\phi_i=\sum_j\phi_{ij}\eta_j$. This is the minor in the two rows and the \emph{last} two columns up to the displayed factor.

Denote the positive and negative spectral planes by $N_+,N_-$, and set $H_\pm=\rad M_\lambda\oplus N_\pm$. Each $H_\pm$ has rank eighteen. Up to order the planes $N_\pm$ are the complex-linear and conjugate-linear maps of the two oriented metric planes. In fact the determinant of $w\mapsto a w+b\bar w$ is $|a|^2-|b|^2$, and the two summands are orthogonal. Their Euler classes, up to sign and order, are therefore
\begin{equation}\label{euler}
                               x-z,\qquad x+z ,
\end{equation}
by the complex line tensor product formula. Consider the bundle maps
\[
  D_\pm:H_\pm\longrightarrow(\mathcal N^*)^{\oplus3},
       \qquad \Phi\longmapsto\pi_\pm L_\Phi|_{\mathcal N},
\]
where each of the fixed three-spaces is given a basis.

We claim that each map has corank at most one everywhere. If $D_\pm\Phi=0$, then $\pi_\pm L_\Phi$ kills $\im Y\subseteq\mathcal N$. The sign argument of \eqref{M} implies $\Phi\in S(L)$. When $l=6$, $W=L$, so $\Phi\in S(W)$. When $l=5$, Lemma~\ref{lem:rho2} gives $\Phi=u\otimes\gamma$. Now $L_\Phi v$ is decomposable or zero for every $v\in V^*$ and hence isotropic for $\omega$. Its vanishing projection to the designated definite summand for $v\in\mathcal N$ forces $L_\Phi v=0$ there too. Thus again $\Phi\in S(W)$. In both cases \eqref{ind}, Lemma~\ref{lem:rho2} and \eqref{SW} give $\dim S(W)\le1$, proving the claim.

\subp{Removing a possible corank of one.}
Pass if necessary to successive orientation double covers for the real bundles in these maps. Pullback is injective modulo three. For an equal-rank map $D$ of oriented metric bundles let $\cof D$ be its cofactor matrix in oriented orthonormal frames, with entries the signed complementary minors in the same positions. This is a bundle map in the same direction, since it transforms equivariantly under the two special orthogonal groups (for invertible matrices it is $(\det D)D^{-\mathsf T}$, and then use continuity). If $\operatorname{corank}D\le1$,
\[
                         D+\mathrm i\,\cof D
\]
is an isomorphism of complexifications. In oriented singular bases with signed diagonal entries $d_j$, the diagonal entries become $d_j+\mathrm i\prod_{k\ne j}d_k$, none zero. This works across the entire rank-change locus.

Consequently $c_2((H_\pm)_{\C})=0$ modulo three, since the total Chern class of the complexified target is a cube and has no terms of degrees two or four in characteristic three. By injectivity the identity holds on $\widehat Z$. Each $H_\pm$ has complementary plane $N_\mp$ in a trivial bundle. The identity $c((H_\pm)_{\C})(1-e(N_\mp)^2)=1$ gives $c_2((H_\pm)_{\C})=e(N_\mp)^2$. Thus both $(x-z)^2$ and $(x+z)^2$ vanish. Subtracting gives $4xz=0$, hence $xz=0$ on $\widehat Z$ and then on $Z$ by \eqref{VB2}.
\end{proof}

\subp{A geometric interpretation.}
Take $B=\HH$ with its Euclidean structure and an orientation.
The wedge pairing $\xi\wedge\eta=\om(\xi,\eta)\Vol$ on the six-dimensional space
$\Lambda^2B^*$ has positive and negative three-spaces given by the self-dual
and anti-self-dual parts. Under the metric identification of two-forms
with skew endomorphisms, each part is a copy of $\operatorname{Im}\HH$,
coming from left and right multiplication by imaginary quaternions.

In this language $\mathrm{SO}(4)=(\mathrm{Sp}(1)\times\mathrm{Sp}(1))/\{\pm1\}$ acts on $B$ by
$h\mapsto q_Lhq_R^{-1}$, and the two factors act on the self-dual and anti-self-dual
parts separately. The positive and negative three-spaces used in
Sections~\ref{sec:basic} and~\ref{sec:coh} may be taken to be these.

For instance, the three copies of $\mathcal N^*$ in Lemma~\ref{lem:xz}
can be viewed as $\mathcal N^*\otimes\operatorname{Im}\HH$.

\secname{The remaining ranks and the product obstruction}\label{cns:8}\label{sec:cup}
\begin{lemma}\label{lem:rest}
Assume \eqref{ass} and that \eqref{event} never occurs. In addition to the first row proved in Lemma~\ref{lem:xz}, the following vanishings hold on compact semialgebraic subsets of the indicated sets. These four sets exhaust $\mathcal Z$.
\[
\begin{array}{lc}
 \toprule
 \text{Condition}&\text{Class which vanishes}\\
 \midrule
 \rho=2 & xz\\
 \rho=1 & z\\
 \rho=0,\ l=1 & x-y\\
 \rho=0,\ l=2 & x-2y\\
 \bottomrule
\end{array}
\]
\end{lemma}
\begin{proof}
When $\rho=1$ the kernel of the map in \eqref{rho} is a line subbundle of $C$. It is equally the kernel of $b\mapsto (x\mapsto Y(xb))$ on $C$, so is defined without choosing $T$ continuously. On its orientation double cover it gives a nowhere-zero section. Hence $z=0$ by transfer.

When $\rho=0$, $E_0=0$ and $l=h\le2$ by \eqref{hbound}. The metric bundle $\mathcal E=\im Y\subset A^*\otimes Q$ on each constant-rank piece is given the metric for which $Y$ is the sum of the squares of any orthonormal frame $v_i$. Concretely use $Y^{-1}$ on its image in ambient metric coordinates. For $v_i=\alpha_i\otimes q_1+\beta_i\otimes q_2$ and an oriented orthonormal frame of $Q$,
\begin{equation}\label{pureQ}
                      \sigma=\sum_{i=1}^l\alpha_i\wedge\beta_i .
\end{equation}
This follows directly from \eqref{flat}. Every nonzero $v\in\mathcal E$ has matrix rank two. If $l=1$, choose a unit generator on a double cover. It identifies $Q^*$ with $P$ preserving the orientations by \eqref{pureQ}. The metric identifies the oriented real dual $Q^*$ with $Q$. Thus $x=y$ and transfer descends this identity.

Suppose $l=2$ and write $R_1\subseteq A^*$ for the image of contraction
\[
          \mathcal E\otimes Q^*\longrightarrow A^* .
\]
It contains $P$ by \eqref{pureQ} and has dimension at most three, since four independent row coefficients would give $\rk\sigma=4$. If $\dim R_1=2$ then $R_1=P$, so $\mathcal E\subset P\otimes Q$ and any primal optimum realizes \eqref{event}. This case is excluded. Thus $R_1$ has constant rank three.

The kernel of contraction is a line in $\operatorname{Hom}(Q,\mathcal E)$ containing no nonzero rank-one element, because every nonzero $v\in\mathcal E$ is injective on $Q^*$. On the orientation double cover of this line choose a continuous generator $j:Q\to\mathcal E$, an isomorphism. Equip $Q$ temporarily with the metric transported by $j$, keeping its orientation. For a positive orthonormal frame $q_1,q_2$ in this metric put $v_i=j(q_i)$. The contraction of $j$ is zero, so the entries have the form
\[
        v_1=r\otimes q_1+b\otimes q_2,\qquad
        v_2=c\otimes q_1-r\otimes q_2 .
\]
Now $\sigma$ is a \emph{positive} multiple of $r\wedge(b+c)$, since $q_1\wedge q_2$ is a positive multiple of $\tau$. For a symmetric trace-free endomorphism $S$ of $Q$ contract $j\circ S$. This sends the ordered frame
\[
         \begin{pmatrix}1&0\\0&-1\end{pmatrix},\qquad
         \begin{pmatrix}0&1\\1&0\end{pmatrix}
             \quad\text{to}\quad 2r,\ b+c
\]
and gives an oriented plane isomorphism onto $P$. Rotating $q_1,q_2$ by angle $\theta$ rotates the displayed endomorphism frame by $2\theta$, by conjugation. Thus this plane has Euler class $2y$. The metric change does not affect Euler classes. We obtain $x=2y$ on the cover and hence on the base.
\end{proof}

\begin{proposition}\label{prop:force}
Under \eqref{ass}, some triple of planes and some Gram tensor satisfy \eqref{event}.
\end{proposition}
\begin{proof}
Suppose otherwise. Apply a finite semialgebraic triangulation of $\mathcal Z$ compatible with the four sets in Lemma~\ref{lem:rest}, so each set is a union of open simplices \cite{BCR,Shi}. In the barycentric subdivision give each vertex the type of the original open simplex of which it is the barycentre. For each type $i$ take the open set $O_i$ on which the sum of the barycentric weights of vertices of type $i$ is positive. These four open sets cover $\mathcal Z$.

Each $O_i$ deformation retracts onto the compact subcomplex spanned by its type, by setting the other weights to zero, normalizing and using straight interpolation. The subcomplex lies in the claimed set because the largest original face in a chain with positive weight determines the original open simplex containing the point. Thus the image of the subcomplex is a compact semialgebraic subset to which the corresponding vanishing applies. Each class in the table therefore vanishes on its $O_i$. By the exact sequence of a pair it lifts to $H^*(\mathcal Z,O_i)$, so the relative cup product lands in $H^*(\mathcal Z,\bigcup_i O_i)=0$ \cite{Hat}. It follows that
\begin{equation}\label{product}
                       (xz)\,z\,(x-y)(x-2y)=0 .
\end{equation}

On $M$ only $x^3z^2$ contributes to this product. Indeed $z^2$
already has top degree on the second factor, so every term containing
$y$ is zero there. To compute the top evaluations, recall that $\Gr_2^+(\R^n)$ identifies with the smooth complex quadric
\[
           \{[w]\in\mathbb P^{n-1}(\C):\textstyle\sum_j w_j^2=0\}
\]
by taking the line of $u+\mathrm i v$ for an oriented orthonormal frame $u,v$. The real and imaginary parts of an isotropic vector are orthogonal of equal length, giving the inverse. Taking real parts identifies the underlying real tautological complex line with the real plane up to orientation. Hence the Euler class of the plane is, up to sign, the hyperplane class. Its $(n-2)$nd power integrates to $\pm2$, since $n-2$ transverse hyperplanes leave a line meeting the quadric at two simple points. On the second factor the oriented complement map is a diffeomorphism interchanging the tautological and complementary planes. Consequently $x^3$ and $z^2$ on the two factors have top evaluations $\pm2$ and $\pm2$, respectively. The product evaluates to $\pm4$, nonzero modulo three. By \eqref{VB1} its pullback to $\mathcal Z$ remains nonzero, a contradiction.
\end{proof}

Propositions~\ref{prop:local} and \ref{prop:force} contradict each other under \eqref{ass}. By the strict perturbation in Section~\ref{sec:five}, this proves the upper bound for every SOS form, including all boundary forms.

\clearpage
\subp{Four rows.}
For four rows the rank count excludes $\rho=2$, leaving the two
classes $z$ and $x-y$ in the product argument.

\begin{proposition}\label{prop:fourplanes}
Every $4\times4$ biquadratic sum of squares has length at most eleven.
\end{proposition}
\begin{proof}
Suppose $\ell(F)\ge12$. By the perturbation in Section~\ref{sec:five}
we may assume strict feasibility. Take $\dim A=\dim B=4$ and form
the graph $\mathcal Z$ of all optimal slacks for \eqref{pure} as in
Section~\ref{sec:global}. Write $Y=T^*T$, $l=\rk Y$, $L=\ker T$,
$C=\ann Q$, $E_0=T(A\otimes C)$, $l_0=\dim E_0$ and $h=l-l_0$.
The cost is nonzero, and an optimal Gram range has dimension at
least twelve and lies in $L$. Thus $1\le l\le4$.
Its projection modulo $A\otimes C$ has dimension at most $8-h$,
since the $h$ coordinate covectors from $E_0^\perp$ annihilate it.
Applying the transposed form of \eqref{comp} in $V$ to the block $A\otimes C$ and using $\BSR(4,2)\le5$ from \eqref{small} gives $12\le 8-h+5$, hence $h\le1$.

We claim that $\rho=2$ is impossible. Suppose otherwise.
Write $a,a_0$ for the row support dimensions of $T$ and its $E_0$
component, respectively. As in Section~\ref{sec:global}, strict feasibility
excludes simple covectors in $\im Y$ and gives $\sigma_0\ne0$
in \eqref{sigma0}. In particular $a_0\ge2$. The support count and
maximal-slice argument in the proof of Lemma~\ref{lem:rho2}
through \eqref{sigmarank} apply without change. They give
\[
  a\le a_0+h,\qquad l_0\ge a_0,\qquad
  l_0=a_0\ \Longrightarrow\ \rk\sigma_0\ge4.
\]
The case $l_0=a_0$ is impossible. For $h=0$ we have $\sigma_0=\sigma$ of rank two,
and for $h=1$ equality would give $\rk\sigma_0\le a_0=l_0\le3$.
Thus $l\ge a+1$ and $2\le a\le3$.
If $a=2$, two full rows lie in $L$, so \eqref{comp} gives
$\ell(F)\le16-l-8+5\le10$.
If $a=3$, then $l=4$ and $L$ is the entire optimal Gram range
of dimension twelve. As in \eqref{ind}, $\imathx(L)=0$.
But for an unused row $u$, write $A=\R u\oplus A'$ and
$L=uB\oplus L'$ as in Section~\ref{sec:full}. The mixed map
$B\otimes L'\to A'\otimes\Sym^2 B$ has kernel of dimension at least
$4(12-4)-3\cdot10=2$, giving a nonzero relation in $\imathx(L)$.

When $\rho=1$ the kernel line in $C$ gives $z=0$.
When $\rho=0$ we have $l=h=1$. On the orientation double cover
of $\im Y$, a unit generator identifies $Q^*$ with $P$ preserving
orientations by \eqref{pureQ}. Thus $x=y$ by transfer. As in the proof of Lemma~\ref{lem:rest}, these statements hold on every compact semialgebraic subset of the respective part without any assumption on \eqref{event}. The covering argument of Proposition~\ref{prop:force}
gives $(x-y)z=0$ on $\mathcal Z$. Multiplication by $xz$ gives
$x^2z^2=0$, since $yz^2$ exceeds the dimension of the second factor.
Yet $x^2z^2$ evaluates to $\pm4$ on the base by the quadric
calculation there, and pulls back injectively by \eqref{VB1}.
\end{proof}

\clearpage
\begin{center}
\rule{0.55\linewidth}{0.4pt}\\[2pt]
{\scshape Part II. Gram supports and two sharp classes}\\[2pt]
\rule{0.55\linewidth}{0.4pt}
\end{center}
\medskip

\secname{Gram supports and a lower bound}\label{cns:9}\label{p3:lower}

We now allow any number $m\ge2$ of rows. The rectangle and exterior-product identities of Section~\ref{sec:basic} are dimension independent. In the mixed-product count of Section~\ref{sec:full} the target dimension $40$ becomes $10(m-1)$. Fix Euclidean metrics and an orientation of $B$. Retain $\GG(F)$ and abbreviate $\imathx(W)$ by $I(W)$. A subspace $W\subseteq V$ is a support if it contains the image of some $X\in\GG(F)$. Strict feasibility on $W$ means that such an $X$ has image \emph{equal} to $W$, equivalently that it is positive definite as a form on $W^*$. In particular $\ell(F)=\min_{X\in\GG(F)}\rk X$. We use the trace compactness and closedness of $\{\ell\le t\}$ from Section~\ref{sec:five}. In particular a sufficiently small perturbation preserves $\ell(F)\ge t$ for an integer $t$. If $\dim W=t$ and $\ell(F)\ge t$, then $I(W)=0$ by the boundary argument of \eqref{ind}. We also use the compression estimate \eqref{comp}. In its subspace form, if $K\subseteq W$ and every sum on $K$ has length at most $s$, then
\begin{equation}\label{compression}
                      \ell(F)\le\dim W-\dim K+s .
\end{equation}
The $s$ summands may be recompressed in the ambient space. For a two-column block on $d\ge2$ rows we use the bound $d+1$ of Proposition~\ref{prop:smallblocks}. The same bound holds after transposition.

\subp{An extension by three rows.}
We construct a space $W$ with an integral basis such that multiplication
is injective on $\Sym^2 W$ and every Gram range of the sum of the
basis squares is contained in $W$. Each row $u_i$ has an assigned
real zero $u_i^*\otimes\gamma_i$, so its entries lie in
$u_i\otimes\ker\gamma_i$. We choose the column covectors over
$\mathbb Q$. The operation below adds three rows and eight basis
vectors while preserving these properties.

We use a simple multiplication rule. For subspaces $H,H'\subset B$,
\begin{equation}\label{pair}
 \ker[H\otimes H'\longrightarrow\Sym^2 B]=\Lambda^2(H\cap H').
\end{equation}
Indeed a tensor in the kernel is skew and therefore belongs to both
$H\otimes H'$ and $H'\otimes H$. Taking a basis adapted to the
intersection gives the formula. For distinct hyperplanes $\ker\gamma$
and $\ker\eta$ on two rows $u,v$ this kernel is a line.
The cross polarization of $Q$ at $u\otimes\gamma,v\otimes\eta$
is supported there by \eqref{rank1} and is nonzero by \eqref{wedge},
so it spans the line.

Begin with zero, one or two rows according to $m\bmod3$.
One row contributes its entire hyperplane, of dimension three.
For two rows $u,v$ take independent covectors $\gamma_u,\gamma_v,\delta$.
In column coordinates $y_1,y_2,y_0,y_3$ dual to these three and a
fourth covector, take the five forms
\[
 u y_2,\quad u y_3,\quad v y_1,\quad v y_3,\quad (u-v)y_0 .
\]
They span the space defined by the two row zeros and the zero
$(u^*+v^*)\otimes\delta$. All representations respect these zeros.
The first four positions contain no rectangle, so their unordered
products are distinct monomials. Products involving the fifth form
are independent by their degree in $y_0$ and injectivity of
multiplication by a nonzero polynomial.

For the extension choose three independent rational covectors
$\gamma_1,\gamma_2,\gamma_3$ on the new rows, using local indices.
Require that their span contain none of the previously assigned row
covectors. Such a rational hyperplane exists by avoiding finitely
many proper linear subspaces in the dual parameter space.
Write $X=\Span(x_1,x_2,x_3)$ for the new rows and choose rational
column coordinates $y_1,y_2,y_3,y_0$ dual to the three covectors
completed by a fourth. Set $Y_0=\Span(y_1,y_2,y_3)$ and take
\[
 U=\left\{\sum_{i\ne j} a_{ij}x_i y_j:
              1\le i,j\le3,\quad a_{12}+a_{23}+a_{31}=0\right\},
 \qquad W_{\rm new}=U\oplus X y_0 .
\]
This space has dimension eight. Changing the fourth covector changes
the lifts $y_i$ only modulo $\R y_0$ and leaves the space unchanged.

To check the range condition, restrict the sum of squares to the
new rows. In any representation let $v_{ij}$ be the vector of
coefficients of $x_i y_j$ across the summands. The three row zeros
give $v_{ii}=0$. The polynomial determines the norms of the three
vectors $v_{12},v_{23},v_{31}$ and all their pairwise inner products.
For instance the coefficient of $x_1x_2y_2y_3$ is
$2\langle v_{12},v_{23}\rangle$ since $v_{22}=0$.
Thus $\|v_{12}+v_{23}+v_{31}\|^2$ has the same value in every
representation. It is zero for a basis of $W_{\rm new}$.
Restriction to the old rows preserves their range condition as well,
using a basis formed by adjoining the new basis to the old one.

\subp{Injectivity under extension.}
The six off-diagonal positions of a three-by-three array contain no
rectangle. Thus multiplication is injective on $\Sym^2 U$.
Both $X\otimes U$ and $Y_0\otimes U$ also multiply injectively.
Indeed, if $\sum_i x_i f_i=0$ with $f_i\in U$, the coefficients
$a_{ijk}=[x_j y_k]f_i$ are skew in $i,j$ and vanish for $j=k$.
Thus they can be nonzero only when the three indices are distinct.
For each fixed $i$ just one of the positions $12,23,31$ of $f_i$
can then occur, and its coefficient is zero by the defining equation
of $U$. Skew symmetry kills the other position as well.
For $\sum_i y_i f_i=0$ the same argument uses skew symmetry in $i,k$.
Grading by degree in $y_0$ now proves injectivity on
$\Sym^2 W_{\rm new}$.

For mixed products with an old row $u_j$ choose its assigned
covector as the fourth covector. The allowed entries on that row
lie in $u_jY_0$. Multiplication on $Y_0\otimes W_{\rm new}$ is
injective by the preceding calculation and independence of the
monomials $x_i y_k y_0$ for $1\le i,k\le3$. Different old rows
separate by their row variables. This proves injectivity on the
mixed part, and the number of new row factors separates it from
both symmetric squares.

The initial dimensions $0,3,5$ increase by eight at each extension,
giving $\dim W=p(m)$. Scale a rational basis on each block to an
integral one. Every Gram range of the sum of the basis squares lies in $W$.
The difference of any two Gram tensors would then belong to
$I(W)=0$. Hence this sum has a unique Gram tensor of rank $p(m)$ and the $m$ prescribed real zeros have independent row
factors. This proves the lower bounds in Theorems~\ref{th:slope}
and~\ref{th:zero}.

\secname{A dimension difference on row subspaces}\label{cns:10}\label{calc}

Fix an integer $t$ with $\ell(F)\ge t$. Use $ub$ for $u\otimes b$. Restricting the range of $\Phi$ to a row subspace, put for $N\subseteq A$
\[
 \begin{split}
 S_N(W)&=\{\Phi\in\operatorname{Hom}(B,N):\ \Phi(b)c-\Phi(c)b\in W
                                      \text{ for every }b,c\in B\},\\
 q(W)&=\dim W-t,\qquad d_N(W)=\dim S_N(W)-3q(W),\qquad D=3t-8m.
 \end{split}
\]
Omit the subscript when $N=A$. Then $d(V)=D$. Use the exterior-square notation of Section~\ref{sec:basic}, \eqref{wedge}--\eqref{dimS},
\[
 L_\Phi h(b,c)=h(\Phi(b)c-\Phi(c)b),\qquad
 Q_\Phi(h)\operatorname{vol}=(L_\Phi h)\wedge(L_\Phi h).
\]
Here $\operatorname{vol}$ is the unit volume form on $B$. For $\Phi\in S_N(W)$ all the vectors $\Phi(b)c-\Phi(c)b$ belong to $W\cap(N\otimes B)$. Thus $L_\Phi$ kills its annihilator and $Q_\Phi\in I(W\cap(N\otimes B))$ by \eqref{wedge}. Also $Q_\Phi=0$ exactly at rank at most one. For a cost $\lambda\in I(W)^*$ set $M_\lambda(\Phi)=\lambda(Q_\Phi)$ on $S_N(W)$. On $V$, the available $M_\lambda$ span all linear combinations of two-by-two minors of $\Phi$, by the complementary-column minor calculation of Section~\ref{sec:coh}.

\begin{lemma}\label{indexlem}
Suppose $W$ is strictly feasible. Minimizing $\lambda$ on feasible differences gives a support $W_1\subseteq W$ such that
\begin{equation}\label{index}
 S_N(W_1)\subseteq\rad M_\lambda,\qquad
 d_N(W_1)\ge d_N(W)-n_-(M_\lambda),\qquad
 n_+(M_\lambda)\le3q(W).
\end{equation}
If $\lambda\ne0$ the inclusion of supports is proper. If there is no positive definite feasible tensor on $W$, a proper reduction is available with zero cost.
\end{lemma}
\begin{proof}
Apply \eqref{dual} and \eqref{M}--\eqref{dimS} to the restricted domain $S_N(W)$ and take $W_1=\ker Y$ for its optimal slack $Y$. If $Y$ has rank $s$, its $s$ coordinate covectors define $s$ exterior equations on $S_N(W)$. Their common kernel is $S_N(W_1)$, contained in the radical by polarization. On a nonnegative subspace of codimension $n_-$ the positive projections of the equations have the same common kernel there by \eqref{dimS}. They impose at most $3s$ conditions. Thus $\dim S_N(W_1)\ge\dim S_N(W)-n_--3s$, and $q(W_1)=q(W)-s$. On a positive definite subspace these positive projections are injective together, so $n_+\le3s\le3q(W)$. In the singular case separation of the affine space of Gram solutions from the open positive definite cone on $W$ yields a nonzero $Y\succeq0$ annihilating $I(W)$ and killing every feasible tensor. Its value on the affine space is zero by scaling and feasibility. The same estimate applies.
\end{proof}

\subp{Unique Gram tensors.}
Take $t=\ell(F)$ and assume the Gram tensor is unique with image $W$. Starting on $V$, the zero-cost reductions of Lemma~\ref{indexlem} must reach $W$, so $\dim S(W)\ge D$. If $D\ge2$, \eqref{SW} forces a full row $uB\subseteq W$, since $I(W)=0$. For $m\ge6$ the mixed block of Section~\ref{sec:full} then has dimension at least
\[
                 4(t-4)-10(m-1)\ge (2m-10)/3>0 ,
\]
contrary to $I(W)=0$. For $2\le m\le5$ use \eqref{small}, Proposition~\ref{prop:fourplanes} and Theorem~\ref{th:54}. This proves the uniqueness assertion in Theorem~\ref{th:zero}.

\subp{Supports at which reduction stops.}
Call a spanning family $(\Phi_i)$ in $S_N(W)$ balanced if $\sum_i Q_{\Phi_i}=0$. Among supports inside a fixed ambient support, maximize $d_N(W)$ and then minimize $\dim W$. We claim that
\begin{equation}\label{terminal}
\begin{gathered}
 W\text{ admits a positive definite feasible tensor},\qquad
 I(W)=\Span\{Q_\Phi:\Phi\in S_N(W)\},\\
 S_N(W)\text{ admits a balanced family}.
\end{gathered}
\end{equation}
Indeed Lemma~\ref{indexlem} rules out singularity and every nonzero cost with $M_\lambda\succeq0$, including one annihilating the indicated span. The kernel of the linear map $\Sym^2 S_N(W)\to I(W)$ induced by $\Phi^2\mapsto Q_\Phi$ must meet the positive definite cone. Otherwise separation would give a nonzero positive semidefinite test on $S_N(W)$ factoring through that map. Factoring a positive definite tensor in its kernel gives the family.

\begin{lemma}\label{gap}
Suppose $S_N(W)$ has a balanced family and the images of its members span $N$. Put
\[
 n=\dim N,\quad W_0=W\cap(N\otimes B),\quad e=4n-\dim W_0,\quad
 R=\dim W-\dim W_0,\quad b=m-n .
\]
For $n\ge1$ one has
\begin{equation}\label{one}
 0\le g:=4n-3e-\dim S_N(W)=3(t-R)-8n-d_N(W)\le\exc(n)-d_N(W).
\end{equation}
If $g\le1$, then $g=0$ and, for a decomposition $N=U_0\oplus\bigoplus_{i=1}^e\R u_i$,
\begin{equation}\label{normal}
 \begin{split}
 W_0&=(U_0\otimes B)\oplus\bigoplus_{i=1}^e u_i\otimes\ker\gamma_i,\\
 S_N(W)&=(U_0\otimes B^*)\oplus\bigoplus_{i=1}^e\R(u_i\otimes\gamma_i),
                       \qquad 0\ne\gamma_i\in B^* .
 \end{split}
\end{equation}
If \eqref{terminal} also holds, the $\gamma_i$ are pairwise nonproportional.
\end{lemma}
\begin{proof}
Let $Z:V\to V/W$ be the quotient, $Z_vu=Z(uv)$. Write $U_v'$ for the matrix of columns $\Phi_i(v)$ of the family. By \eqref{eq:obstruction} and membership in $S_N(W)$,
\[
 U_v'(U_w')^\mathsf T=U_w'(U_v')^\mathsf T,\qquad Z_vU_w'=Z_wU_v'.
\]

Apply the orthogonal decomposition of Lemma~\ref{lem:slice} to the
maps $(U'_v)^\mathsf T$ on $N^*$, with the first identity giving the
required symmetry. Their common kernel is zero because the images
of the $U'_v$ span $N$. Thus $U'_0$ is onto $N$ for a generic $v_0$.
An orthogonal change of the family and an invertible change of
coordinates on $N$ put $U'_0=[I,0]$.
Substitution into the two identities gives
\begin{equation}\label{pencil}
 \begin{gathered}
 U_0'=[I,0],\qquad U_v'=[C_v,D_v],\qquad C_v=C_v^\mathsf T,\\
 Z_v|_N=Z_0 C_v,\quad Z_0D_v=0,\quad
 [C_v,C_w]=D_wD_v^\mathsf T-D_vD_w^\mathsf T,\quad \rk(Z_0|_N)=e.
 \end{gathered}
\end{equation}

Here $0$ denotes the slice $v_0$. In particular $\im (Z_0|_N)=Z(N\otimes B)$, which explains the last rank in \eqref{pencil}. For $\Phi\in S_N(W)$ choose $\Phi(v_0)$ in $N$. At each of three complementary basis vectors $v$, the equation $Z_0\Phi(v)=Z_v\Phi(v_0)$ determines the value modulo $\ker(Z_0|_N)$. This gives $n+3(n-e)$ parameters. These parameters bound $\dim S_N(W)$ from above. The identity in \eqref{one} follows by substitution and the last inequality by \eqref{compression} on $W_0$.

The extra assertion concerns a possible loss of one parameter. Write $B=\R v_0\oplus B'$ and $U_0=\ker(Z_0|_N)$. Among the parameters above, put $\Phi(v_0)=0$ and $\Phi|_{B'}=u\otimes\alpha$ for fixed $u\in U_0$ and variable $\alpha\in(B')^*$. The remaining equations on this three-space read
\[
                 \alpha\wedge (v\mapsto Z_vu)|_{B'}=0 .
\]
If the vector-valued factor is nonzero, contract it to a nonzero scalar one-form. Wedging with that form imposes two independent equations, impossible at codimension at most one. Thus every slice kills $U_0$. By \eqref{pencil}, the symmetric $C_v$ preserve $U_0$ and its orthogonal complement and commute on the latter. A simultaneous eigenbasis on that complement gives \eqref{normal} with $\gamma_i(v_0)=1$. Counting now gives $g=0$.

If two $\gamma_i$ are proportional, projection to those rows makes every $Q_\Phi$ in \eqref{terminal} zero. Yet the identical hyperplanes contain a nonzero rectangle on those rows, contradicting the span in \eqref{terminal}.
\end{proof}

\subp{Two consequences of the normal form.}
Put $d=d_N(W)$ and $r=n-e$. If $g=0$, then
\begin{equation}\label{p3:eq}
                 3R=8b+D-d,\qquad 4r+e=3q(W)+d.
\end{equation}
If the $\gamma_i$ are pairwise nonproportional and $e\ge2$, a cost supported on their mixed blocks gives
\begin{equation}\label{cost}
                    M_\lambda(\Phi)=\sum_i\xi_i^2-\Big(\sum_i\xi_i\Big)^2,
\end{equation}
where $\xi_i$ is the coefficient of $u_i\otimes\gamma_i$. The mixed block of $Q_\Phi$ on $i,j$ is a nonzero fixed multiple of $\xi_i\xi_j H_{ij}$ in these coordinates. Thus each cross coefficient is available independently. This form has positive index $e-1$, negative index one, and radical $U_0\otimes B^*$. Under \eqref{terminal}, $d\ge2$ therefore forces $r>0$, since $3q(W)\ge e-1$ (automatic also for $e<2$). For $e\ge2$ the resulting support $W_1$ satisfies
\begin{equation}\label{next}
                         d_{U_0}(W_1)=d_N(W_1)\ge d-1 .
\end{equation}

\begin{lemma}[Mixed products]\label{p3:mixed}
For a support and a row subspace write
\[
 \beta_N(W)=\dim I(W)-\dim\Span\{Q_\Phi:\Phi\in S_N(W)\}.
\]
Assume \eqref{normal}. For each basis vector $u$ of $U_0$, split off $uB$ to write $W=uB\oplus W'$ in compatible row coordinates. Suppose the multiplication $B\otimes W'\to A'\otimes\Sym^2 B$ on the other rows has cokernel dimension at least $c$. Then
\begin{equation}\label{mixedbound}
           \beta_N(W)\ge r\max\{0,4R-10b+c-e\}.
\end{equation}
\end{lemma}
\begin{proof}
In the notation $J_u(W)$ of Section~\ref{sec:full}, restrict this multiplication to $W'$ on the other rows of $N$. Its cokernel in the smaller target has dimension precisely $e$, since $B\cdot\ker\gamma_i$ has codimension one. The source dimension decreases by $4R$ and the target dimension by $10b$. The difference of kernel dimensions is at least $4R-10b+c-e$. To identify this difference, project a mixed relation onto the block between $u$ and a fixed row complement of $N$. Its projection is zero exactly when its $W'$ factor lies in $W'\cap(N\otimes B)$, that is, when it belongs to the smaller kernel. The projected spaces for different $u$ lie in disjoint row blocks, while every $Q_\Phi$ counted in $\beta_N(W)$ projects to zero by its support. This proves \eqref{mixedbound}.
\end{proof}

\secname{Inertia and Hankel forms}\label{cns:11}\label{slope}
We record two consequences for contractions and a support criterion. The first bound uses only the limiting slope, proved independently in Section~\ref{integerbounds}.

\begin{corollary}\label{inertia}
Let $H$ be a Hankel form on $A_0\otimes B$, so $H(xb,yc)=H(xc,yb)$, and put $q=n_-(H)$. For $F_D=\sum_i f_i^2$ with $f_i\in D\otimes B$ and $\dim D=d$, the contraction on $D^*\otimes A_0$ defined by
\[
 M_H(F_D)(\lambda\otimes x,\lambda'\otimes y)
     =\sum_i H(x\otimes f_i(\lambda),y\otimes f_i(\lambda'))
\]
satisfies
\[
                    n_-(M_H(F_D))\le\lfloor 8dq/3\rfloor .
\]
\end{corollary}
\begin{proof}
Separate symmetry of $H$ makes the contraction independent of the
representation of $F_D$. Each square pulls back $H$ by a linear map
and contributes at most $q$ negative directions. Intersecting
nonnegative subspaces gives subadditivity of the negative index.
Now sum $k$ copies of $F_D$ on disjoint sets of rows with the same
four columns. The contraction is block diagonal, so taking a shortest
representation of this sum gives
\[
       k\,n_-(M_H(F_D))\le qP(kd).
\]
Divide by $k$, let $k\to\infty$ and apply Theorem~\ref{th:slope}.
Integrality gives the claim.
\end{proof}
For $q=2$ and $d=5$ the bound is $26$ for any number of rows of $H$.
For a multiplier on six rows one can do better.

\begin{proposition}\label{prop:q2}
Let the Hankel form $H$ act on six rows and four columns with $n_-(H)=2$. Then
\[
n_-(M_H(F_D))\le5d .
\]
\end{proposition}
\begin{proof}
Write $H$ as a sum of positive squares minus two covector squares.
Viewed as a map to $B^*$ the first negative covector vanishes on a
real row two-plane $A'$. The restriction to $A'\otimes B$ has negative
index at most one. We claim that no positive semidefinite column
matrix contracts this restriction to a negative definite form on $A'$.

Otherwise absorb a square root of that matrix into the columns and write
the resulting Hankel form as $\sum_i P_i^2-Z^2$, with $P_i,Z$ covectors
viewed as two-row matrices. The partial trace satisfies
$\sum_i P_iP_i^\top\prec ZZ^\top$. By row congruence and a column
isometry arrange $Z=[I_2,0]$. Write $p_i,q_i$ for the two rows of
$P_i$. Separate symmetry gives $\sum_i p_i\wedge q_i=e_1\wedge e_2$,
but the two diagonal inequalities and Cauchy--Schwarz give
\[
 1\le\sum_i\|p_i\|\,\|q_i\|
 \le\Bigl(\sum_i\|p_i\|^2\sum_i\|q_i\|^2\Bigr)^{1/2}<1 .
\]

There must be a trace-one positive semidefinite matrix on $A'$ whose contraction with $H$ is positive semidefinite on $B$. Otherwise the compact convex set of such contractions and the closed positive semidefinite cone would be strictly separated. A separating matrix would be positive semidefinite on $B$ and give a negative definite contraction on $A'$, a contradiction. Write the trace-one matrix as $uu^\top+vv^\top$. For $x=u+iv$ the Hermitian restriction of $M_H(F_D)$ to $(D^*)_\C\otimes x$ is nonnegative. Indeed the cross terms cancel by separate symmetry and the remaining column form is the positive semidefinite contraction just obtained. This gives $d$ nonnegative directions in dimension $6d$. Real symmetric and complex Hermitian inertia agree here.
\end{proof}

\begin{proposition}\label{fullnormal}
Suppose $Y$ is a positive semidefinite Hankel form with $\inn{Y}{X}=0$ for a Gram tensor $X$ of $F$. If $\ker Y$ contains no full row, then $\ell(F)\le p(m)$, and this is sharp.
\end{proposition}
\begin{proof}
Take $t=\ell(F)$ and suppose $D=3t-8m\ge2$. The Hankel condition says that $Y$ annihilates $I(V)$, so every Gram range lies in $\ker Y$. The zero-cost estimate \eqref{M}--\eqref{dimS} gives $d(\ker Y)\ge D$. Inside $\ker Y$ choose $W$ maximizing $d(W)$ and then minimizing $\dim W$. Let $N$ span the images of the maps in $S(W)$. Then $n>0$, $S_N(W)=S(W)$ and \eqref{terminal} holds.

Write $Y=T^*T$ and $T_vu=T(uv)$. By Lemma~\ref{lem:slice} applied on all the rows, the generic $T_{v_0}$ is injective. We can choose $v_0$ generic for \eqref{pencil} as well. Since $T$ factors through the quotient by $W$, the map $Z_0|_N$ is injective. Thus $e=n$ and $D_v=0$ in \eqref{pencil}. The commuting symmetric $C_v$ give \eqref{normal} with $r=0$ by simultaneous diagonalization. This contradicts the consequence of \eqref{cost} for $d\ge2$. For sharpness take the example of Section~\ref{p3:lower} and let $Y$ be the sum of the squares of the $m$ row evaluations $u_i^*\otimes\gamma_i$.
\end{proof}

\secname{Independent zeros with three unrestricted rows}\label{cns:12}\label{free}
We prove the second assertion of Theorem~\ref{th:zero} for $m\ge6$. The smaller cases follow from \eqref{small}, Proposition~\ref{prop:fourplanes} and Theorem~\ref{th:54}. Set $z=m-3$, $t=p(m)+1$ and suppose $\ell(F)\ge t$. Then $D=3t-8m\in\{2,3,4\}$. Choose row coordinates adapted to the zeros. Every Gram range lies in
\[
 K=U\otimes B\ \oplus\ \bigoplus_{i=1}^z e_i\otimes\ker\gamma_i,\qquad \dim U=3 .
\]
We can assume the $\gamma_i$ pairwise nonproportional and strict feasibility on $K$. Perturb their directions, project the original summands onto the resulting spaces, and add a sufficiently small positive definite tensor there. These projections converge to the original projection since each row hyperplane varies continuously. Closedness of the lower length strata preserves the contradiction hypothesis.

Use \eqref{cost} on $S(K)=U\otimes B^*\oplus\bigoplus_i\R(e_i\otimes\gamma_i)$, with zero cost on other blocks. Let the slack be $T^*T$, where $T:K\to\R^l$ is onto. Put $L=\ker T$ and $q=q(L)$. Since $d(K)=D$, Lemma~\ref{indexlem} gives
\begin{equation}\label{freecount}
 S(L)\subseteq U\otimes B^*,\qquad
             \dim S(L)\ge3q+D-1\ge3q+1 .
\end{equation}
For $u\in U$ write $T_u b=T(ub)$, and similarly use $T_i$ on row $e_i$. The restricted form of \eqref{mixed} gives
\begin{equation}\label{freesym}
        \inn{T_u b}{T_j c}=\inn{T_u c}{T_j b}
\end{equation}
for every basis row $j$ and all $b,c$ allowed on it. Indeed the rectangle $(ub)(e_jc)-(uc)(e_jb)$ belongs to $I(K)$ whenever $b,c$ lie in the allowed column space of row $j$. Its cost is zero because one row lies in $U$. The same reasoning works when the other row is also in $U$.

\subp{Rank-one slices.}
If $T_u=g\otimes\alpha$ has rank one, put $h=T^*g$. On a row with allowed column space $C_j$, \eqref{freesym} gives $\alpha(b)h_j(c)=\alpha(c)h_j(b)$ for $b,c\in C_j$. Thus $h_j$ is proportional to $\alpha|_{C_j}$ unless this restriction vanishes. There is at most one such exception, at a row where $\gamma_i\parallel\alpha$. For the block joining this row to any other row, the other restriction vanishes on the common column space. Every relation on $K$ therefore vanishes at $h$. Indeed an off-diagonal block for column spaces $C_1,C_2$ is an alternating bivector in $\Lambda^2(C_1\cap C_2)$ by the rectangle description. The strictly feasible tensor and the optimizer differ by an element of $I(K)$ and so have the same value at $h$. This is impossible because $h\ne0$ and the optimizer kills $\im T^*$. Thus nonzero $T_u$ have rank at least two.

If $q=0$, then $I(L)=0$ and \eqref{freecount} supplies a nonzero simple map in $S(L)$ by \eqref{wedge}--\eqref{rank1}. Writing it as $u\otimes\gamma$, we have $u\in U$ and $T_u(\ker\gamma)=0$. Hence $T_u=0$, forcing a full row in $L$, impossible by the mixed count of Section~\ref{calc}. Hence $q\ge1$.

Write $U=R\oplus U_1$ with $R=\{u:T_u=0\}$ and $r=\dim R$. Set $S_1=S(L)\cap\operatorname{Hom}(B,U_1)$. The maximal-slice assertion of Lemma~\ref{lem:slice} uses only the symmetry \eqref{freesym} on the unrestricted rows, so it applies to $U$ here. For some $b_0$, $u\mapsto T_u b_0$ is injective on $U_1$. Thus $\Phi(b_0)$ determines $\Phi\in S_1$ by $T_{\Phi(b)}b_0=T_{\Phi(b_0)}b$. Consequently
\[
     3q+1\le4r+\dim S_1\le3r+3.
\]
This excludes $r=0$. For $r=2,3$, \eqref{compression} gives $q\ge4r-P(r)$, hence $q\ge3,4$ respectively by \eqref{small}, also impossible. Therefore $r=q=1$.

\subp{The equality case of the full-row perturbation.}
Write $R=\R u$, $A'=U_1\oplus\bigoplus_{i=1}^z\R e_i$ and $L=uB\oplus W'$ with $W'=L\cap(A'\otimes B)$. We use a product metric adapted to this row basis. Use
\[
 J=J_u(L)=\ker(B\otimes W'\to A'\otimes\Sym^2 B).
\]
Here $\dim W'=t-3$. The $z$ functionals $(\alpha_i|_{A'})\otimes\gamma_i^2$ annihilate the image of this multiplication, since each element of $W'$ vanishes at the specified zeros. They are independent by evaluation on their respective rows. Hence
\[
 \dim J\ge4(t-3)-10(m-1)+z\ge7\qquad(m\ge6).
\] If $S(L)$ strictly contains $u\otimes B^*$, apply Lemma~\ref{lem:full}. Its proof only fixes the column dimension and requires $\dim J\ge5$. It gives $\ell(F)\le\dim L-2=t-1$. We must therefore have
\begin{equation}\label{only}
       S(L)=u\otimes B^*,\quad S_1=0,\quad D=2,\quad
       m=3k+2,\quad z=3k-1,\quad t=8k+6,\quad l=k+2 .
\end{equation}
Indeed $4\ge3q+D-1$ with $q=1$ gives $D=2$. This fixes the residue of $m$, and $l=\dim K-t-1$ gives the last equality. The next two sections handle precisely this equality case.

\secname{Relations at a given column direction}\label{cns:13}\label{directions}
Identify $D'\in J$ with a map $B^*\to W'$ whose row blocks are alternating bivectors. For a unit $\eta\in B^*$ set
\[
 J_\eta=\{D'\in J:D'\eta=0\},\quad H=\ker\eta,\qquad
 \Sigma=\{\pm\gamma_i/\|\gamma_i\|:1\le i\le z\}.
\]
Here $\Sigma$ denotes a finite set of directions. Use $\star:\Lambda^2B^*\to\Lambda^2B$ for volume duality. Let $v_1,v_2$ be a basis of $U_1$. If $\eta\notin\Sigma$, the blocks before imposing $TD'=0$ have the form
\begin{equation}\label{blocks}
 D'_{v_j}=\star(\eta\wedge\alpha_j),\quad \alpha_j\in B^*/\R\eta=H^*,
 \qquad D'_i=\xi_i\star(\eta\wedge\gamma_i).
\end{equation}
The free blocks lie in $\Lambda^2H$ and each specified block in $\Lambda^2(H\cap\ker\gamma_i)$. The remaining equation is
\begin{equation}\label{td}
             \sum_{j=1}^2 T_{v_j}D'_{v_j}+\sum_i T_iD'_i=0
                       \quad\text{in }\R^l\otimes H .
\end{equation}
There are $6+z$ parameters and $3l$ equations, a difference of $-1$. We identify a left-kernel vector with a linear map $Z:H\to\R^l$. Pairing it with the contribution of row $j$ in \eqref{td} amounts to contracting the alternating row block with the bilinear form $(b,c)\mapsto\inn{Z(b)}{T_jc}$. This vanishes for all allowed blocks precisely when the form is symmetric on $H\cap C_j$. In particular $T_v|_H$ belongs to the left kernel for every $v\in U_1$ by \eqref{freesym}. These give two independent vectors since no nonzero $T_v$ has rank one. For $\eta\in\Sigma$, the corresponding specified row has an arbitrary block in $\Lambda^2 H$, adding two parameters, with the same two left-kernel vectors. Thus
\begin{equation}\label{special}
                         \dim J_\eta\ge3\quad(\eta\in\Sigma).
\end{equation}

\begin{lemma}\label{lift}
For $\eta\notin\Sigma$, let $p_\eta$ be the dimension of the solutions of \eqref{td} with $\xi=0$. Then $\dim J_\eta=1+p_\eta$, and $D'\mapsto\sum_i\xi_i$ is nonzero on $J_\eta$.
\end{lemma}
\begin{proof}
Write $\Psi=\sum_j v_j\otimes\alpha_j:H\to U_1$. By volume duality the equation at $\xi=0$ becomes
\[
                   T_{\Psi(b)}c=T_{\Psi(c)}b\quad(b,c\in H).
\]
Choose $\eta(b_*)=1$. Each solution gives a further left-kernel vector
$Z_\Psi:H\to\R^l$, $Z_\Psi(b)=T_{\Psi(b)}b_*$. Indeed for a free row $j$, $\inn{Z_\Psi(b)}{T_j c}$ is symmetric in $b,c\in H$ by \eqref{freesym} and the last equation. On row $i$ choose $b_i\in\ker\gamma_i$ with $\eta(b_i)=1$, and set $d_i=b_*-b_i$. For $b,c\in H\cap\ker\gamma_i$,
\[
 \inn{Z_\Psi(b)}{T_i c}
  =\inn{T_{\Psi(b)}c}{T_i b_i}+\inn{T_{\Psi(d_i)}b}{T_i c}.
\]
The first term is symmetric by the equation for $\Psi$, the second by \eqref{freesym}.

If $Z_\Psi=T_v|_H$, extend $\Psi$ by taking $\Psi(b_*)=v$. The extended equation holds on all of $B$, so the extension belongs to $S_1=0$ in \eqref{only}. Thus these $p_\eta$ additional vectors are independent modulo the original two, proving $\dim J_\eta\ge1+p_\eta$.

For the reverse estimate choose representatives for the $\alpha_j$ and set
$\Phi=\sum_j v_j\otimes\alpha_j+\sum_i\xi_i e_i\otimes\gamma_i$. Let $h_\nu$ be a coordinate covector of $T$ extended from $K$ to $V$. Contracting \eqref{td} on the target component $\nu$ and applying volume duality gives
\[
 \eta\wedge\left(\sum_{j=1}^2\alpha_j\wedge (h_\nu)_{v_j}
       +\sum_i\xi_i\gamma_i\wedge(h_\nu)_i\right)=\eta\wedge L_\Phi h_\nu=0.
\]
The extensions do not matter since $\Phi\in S(K)$. Every $L_\Phi h_\nu$ is therefore divisible by $\eta$. It has zero exterior square. By \eqref{M} and \eqref{cost},
\[
                     \sum_i\xi_i^2=\Big(\sum_i\xi_i\Big)^2.
\]
The linear functional $\sum_i\xi_i$ is injective on the coefficient image. Its kernel on $J_\eta$ has dimension $p_\eta$, proving both claims.
\end{proof}

\secname{The remaining full row and a degree calculation}\label{cns:14}\label{degree}

\subp{The Gauss map.}
Fix a feasible tensor supported on $L$ and add a sufficiently small positive multiple of the identity on $L$. This gives $X\succ0$ on $L$ with $\ell(\mu X)\ge t$. All spaces just constructed, including $J_\eta$, are fixed. We use only the new polynomial $\mu X$ in this section. Consider the compact convex body in $J$ defined by
\[
 \mathcal K=\left\{D'\in J:
 X(D')=X+\Delta_{D'}=
 \begin{pmatrix}X_u&C_0^*+(D')^*\\ C_0+D'&X'\end{pmatrix}\succeq0\right\}.
\]
It contains zero in its interior. Every boundary point is singular, and its rank is at least $t$ since $\mu X(D')=\mu X$. As $\dim L=t+1$, it has corank one. The two diagonal blocks remain positive definite. Write a kernel vector as $(\eta,h')$, both components nonzero, with $\|\eta\|=1$. At such a point no nonzero perturbation $\Delta_E$ for $E\in J$ kills the kernel vector. Otherwise symmetry gives $\im\Delta_E\subseteq\im X(D')$, a nonzero relation on a minimal range, excluded by \eqref{ind}. Consequently
\begin{equation}\label{inj}
          J_\eta\longrightarrow\eta^\perp,\qquad E\longmapsto E^*h'
                               \quad\text{is injective}.
\end{equation}

The least eigenvalue is simple near each boundary point and has strictly positive derivative towards the origin, since $X\succ0$. In a nonzero tangent direction $E$, twice differentiating the normalized eigenvector equation gives second derivative
$-2\inn{\Delta_E h}{X(D')^\dagger\Delta_E h}/\|h\|^2<0$ with $h=(\eta,h')$. Here $\dagger$ denotes inversion on the range and zero on the kernel. In fact tangency gives $\Delta_E h\perp h$, so the nonzero vector $\Delta_E h$ lies in the range where the inverse is positive definite. The second fundamental form is definite and the Gauss map is locally invertible. Every normal is attained by compactness, and two points with the same normal would give a boundary segment. At its midpoint the kernel would be killed by the difference, which is impossible. The Gauss map is a diffeomorphism.

Parametrize the boundary by its outward unit normal $\lambda\in S(J)$. Since $d=\dim J\ge7$, the sphere $S(J)$ is simply connected. The map to kernel lines therefore lifts smoothly through the double cover by unit vectors. Rescale the lift as above. Its first component gives $f:S(J)\to S^3$. The differential of the least eigenvalue gives a smooth nowhere-zero scalar $c$ with
\begin{equation}\label{gauss}
            \inn{\lambda}{E}=c(\lambda)\inn{h'(\lambda)}{E f(\lambda)}
                           \qquad(E\in J).
\end{equation}
In particular $\lambda\perp J_{f(\lambda)}$.

If $a\in\Sigma$ is attained, \eqref{special} and \eqref{inj} give $\dim J_a=3$. The fibre lies in $E_a=S(J_a^\perp)$. At a point of the fibre, differentiating \eqref{gauss} with $E\in J_a$ gives
\[
 \inn{\dot\lambda}{E}=c(\lambda)\inn{E^*h'}{\dd f_\lambda(\dot\lambda)} .
\]
The three test vectors on the right span $a^\perp$ by \eqref{inj}. Hence the differential is onto with kernel $T_\lambda E_a$. The regular value theorem makes the fibre a submanifold of dimension $d-4$, equal to $\dim E_a$. The inclusion is a local diffeomorphism by the tangent-space calculation. The fibre is therefore open in $E_a$, and is closed by continuity. Connectedness gives
\begin{equation}\label{fibre}
                         f^{-1}(a)=E_a .
\end{equation}
Any two such spheres meet because $d\ge7$. Therefore at most one point of $\Sigma$ is attained, counting antipodes separately.

\subp{A continuous choice despite changing kernel dimension.}
We construct a continuous $\phi:S^3\to J$ satisfying the following conditions.
\begin{align}
 &\phi^{-1}(0)=\Sigma,\qquad
       \phi(\eta)\in J_a\text{ on a neighborhood of each }a\in\Sigma,\label{caps}\\
 &|\inn{\lambda}{\phi(f(\lambda))}|<\|\phi(f(\lambda))\|
                    \quad\text{whenever }\phi(f(\lambda))\ne0,\label{trans}\\
 &K_\phi=\overline{\{\phi(\eta)/\|\phi(\eta)\|:\eta\notin\Sigma\}}
                \text{ has empty interior in }S(J).\label{thin}
\end{align}
Let $A_\eta E=E\eta$ on $J$. For $\eta\notin\Sigma$ let $B_\eta\in J$ represent the linear functional
\[
 E\mapsto\sum_i\frac{\inn{E_i}{\star(\eta\wedge\gamma_i)}}
                             {\|\star(\eta\wedge\gamma_i)\|^2}.
\]
It is continuous and semialgebraic. Lemma~\ref{lift} gives $B_\eta\not\perp\ker A_\eta$. Normalize
\[
      Z_\varepsilon=(A_\eta^*A_\eta+\varepsilon I)^{-1}B_\eta,
      \qquad w_\varepsilon=Z_\varepsilon/\|Z_\varepsilon\|.
\]
On compact subsets off $\Sigma$, $\|A_\eta w_\varepsilon\|\to0$ uniformly. Indeed for $\varepsilon_j\to0$ and $\eta_j\to b\notin\Sigma$, bounded $Z_{\varepsilon_j}$ along a subsequence would imply $A_b^*A_b Z=B_b$. Thus the norms tend to infinity, and the normalized equation places every limiting unit vector in $J_b$.

Use chordal distance and take disjoint caps of radius $2\delta$ about $\Sigma$. Choose one $\varepsilon=\varepsilon(\delta)$ making $\|A_\eta w_\varepsilon\|<\delta$ outside the open $\delta$-caps. Put $\nu(v)=v/\|v\|$ for $v\ne0$. Off the larger caps take $\phi_\delta=w_\varepsilon$. On an annulus $\delta\le r=\|\eta-a\|\le2\delta$, put
\[
 \phi_\delta(\eta)=\nu\big((r/\delta-1)w_\varepsilon+
                   (2-r/\delta)\Pi_{J_a}w_\varepsilon\big).
\]
Indeed $\|A_a w_\varepsilon\|=O(\delta)$ there, so the distance to $J_a$ tends uniformly to zero by the fixed map $A_a$ on $J_a^\perp$. Thus normalization is valid. For $0<r<\delta$ take $r/\delta$ times the value on the inner boundary with the same angular direction in $a^\perp$. Set $\phi_\delta(a)=0$. This continuous semialgebraic map satisfies \eqref{caps}.

If $\delta\to0$ and $\eta\to b$, every limit of the nonzero unit directions belongs to $J_b$, including at a cap center. Failure of \eqref{trans} for arbitrarily small $\delta$ would therefore give a unit $\lambda$ parallel to an element of $J_{f(\lambda)}$ of norm one, contradicting \eqref{gauss}. Fix such a sufficiently small $\delta$. The closure of the image of the normalized semialgebraic map has dimension at most three \cite{BCR}, giving \eqref{thin}.

\subp{A reflection in the three kernel directions.}
Put $h=\phi\circ f$. For all $s\in\R$ the sphere map
\[
        F_s(\lambda)=\nu(\lambda+s h(\lambda))
\]
is defined by \eqref{trans} and has degree one by homotopy to $F_0$. If $h$ never vanishes, the maps converge uniformly as $s\to+\infty$ to a map into $K_\phi$. For large $s$ they miss a point, impossible for degree one. Thus $f$ attains exactly one $a\in\Sigma$.

Let $G=J_a$ and $R_G=I-2\Pi_G$. The reflection $R_G$ has degree $-1$ on $S(J)$ since $\dim G=3$. By \eqref{fibre} the zero set of $h$ is $S(G^\perp)$. Choose an open neighborhood $O$ of this sphere on which $\Pi_{G^\perp}\lambda\ne0$ and $h(\lambda)\in G$, using \eqref{caps}. For fixed sufficiently large $s>0$, consider the homotopy
\[
 H_t(\lambda)=\nu\big((I-2t\Pi_G)\lambda-s h(\lambda)\big),
                  \qquad 0\le t\le1.
\]
On $O$ the $G^\perp$ component prevents a zero. On its compact complement the norm of $h$ is bounded below by a positive number, while $\|(I-2t\Pi_G)\lambda\|\le1$. Thus $H_0=F_{-s}$ and $\deg H_1=1$.

On $O$ we have $H_1=R_G\circ F_s$. Choose $y$ outside the union of the two closed sets $-K_\phi$ and $R_G K_\phi$, which have empty interior by \eqref{thin}. On the complement of $O$, the two maps converge uniformly as $s\to+\infty$ to $-\nu(h)$ and $R_G\nu(h)$, respectively. Both maps therefore avoid $y$ there for large $s$. They have the same degree by excision. Indeed, they agree on an open neighborhood of the full inverse image of $y$ and induce the same map on relative top homology at $y$ \cite[\S\S2.1--2.2]{Hat}. This gives $1=\deg H_1=\deg(R_G\circ F_s)=-1$, a contradiction. This proves Theorem~\ref{th:zero}.\hfill$\square$

\clearpage
\begin{center}
\rule{0.55\linewidth}{0.4pt}\\[2pt]
{\scshape Part III. Thresholds and exact values}\\[2pt]
\rule{0.55\linewidth}{0.4pt}
\end{center}
\medskip

\secname{A retained optimal slack}\label{cns:15}\label{fixedsetup}

For an integer $i$, write $[w]_i$ for the least integer at least $w$ congruent to $i$ modulo three. Define
\begin{equation}\label{sequence}
\begin{aligned}
 h(s)&=\left\lfloor (s+1)^2/4\right\rfloor+\mathbf 1_{\{2\mid s\}}
             \qquad(s\ge1),\\
 B_2&=8,\quad J_2=12,\quad A_i=[h(J_i)]_1,\\
 B_{i+1}&=B_i+A_i,\qquad J_{i+1}=J_i+(2A_i+4)/3\qquad (i\ge2),\\
 M_k&=[B_{k-2}+4+h(J_{k-2})]_k\qquad(k\ge4).
\end{aligned}
\end{equation}
Here $h(s)$ counts zeros that can be imposed simultaneously. In the primary problem below we use $h$ without an argument for a rank difference.
\begin{theorem}\label{th:threshold}
For $k\ge4$ and $m\ge2$,
\begin{equation}\label{thresholds}
            \exc(m)\ge k\quad\Longrightarrow\quad m\ge M_k .
\end{equation}
In particular $M_4=55$, $M_5=518$, $M_6=31671$ and $M_7=111576955$.
\end{theorem}
These are necessary conditions. The proof in Section~\ref{integerbounds} uses the bounds through five rows and is independent of the following corollary.
\begin{corollary}\label{cor:seven}
If $2\le m<55$ and $m\equiv1\pmod3$, then $P(m)=p(m)$. In particular $P(7)=z_2(7,4)=19$ and $P(52)=139$.
\end{corollary}
\begin{proof}
We have $\exc(m)\le3$ and $\exc(m)\equiv m\pmod3$, so $\exc(m)\le1$. Use Section~\ref{p3:lower}. The second-order value at seven rows is given in \cite{XY}.
\end{proof}

\subp{The primary problem.}
For the primary problem assume $m\ge6$, $D=3t-8m\ge3$, and
\begin{equation}\label{prior}
              \exc(n)\le D-1\qquad(2\le n\le m-2).
\end{equation}
Assume that $\ell(F)\ge t$. We may suppose $F$ has a positive definite Gram tensor on $V$ by the strict perturbation of Section~\ref{sec:five}. We apply the oriented-plane optimization of \eqref{pure}--\eqref{rho} on $m$ rows. Let $\Pi\subset A^*,Q\subset B^*$ be oriented two-planes with unit area forms $\sigma,\tau$, respectively. Set $C=\ann Q$, $D_\Pi=\ann \Pi$. On the product of the two oriented Grassmannians use the graph $\mathcal Z$ of all optimal slacks $Y=T^*T$, taking the positive square root $T$ and $E=\im T$. The cost is $\sigma\otimes\tau$ on rectangles, so
\begin{equation}\label{p3:flat}
  \inn{T(ub)}{T(vc)}-\inn{T(uc)}{T(vb)}
                      =\sigma(u,v)\tau(b,c).
\end{equation}
Use
\[
\begin{gathered}
 T_bu=T(ub),\quad L=\ker T,\quad
 \rho=\rk[b\in C\mapsto T_b],\quad U=\{u:T(uB)=0\}\subset D_\Pi,\\
 k=\dim U,\qquad a=m-k,\qquad l=\dim E,\qquad h=l-a,\quad
 f=3m-t,\qquad H=f+1 .
\end{gathered}
\]
The letter $\Pi$ here denotes a plane, as distinct from the number $P(m)$. For $Y$ the optimality condition is \eqref{p3:flat} together with $YX=0$ for some $X\in\GG(F)$, by \eqref{dual}. The metric lets us view the image of the positive square root as a subspace of the same fixed Euclidean space even when its dimension changes. The compact semialgebraic graph and convex-fibre assertions of Sections~\ref{sec:basic}, \ref{sec:global} apply unchanged. We use the two consequences of strict feasibility following \eqref{flat} there. In terms of the array $T$ they give
\begin{enumerate}
\item[(A)] $\im T^*$ contains no nonzero simple covector.
\item[(B)] For every nonzero subspace $E'\subseteq E$, the form $T^*\Pi_{E'}T$ has nonzero restriction to $I(V)$ (nonzero rectangle cost).
\end{enumerate}
Indeed $0\preceq T^*\Pi_{E'}T\preceq Y$, so this nonzero form kills the same feasible tensor. A zero rectangle cost would make its pairing with every feasible tensor zero, contradicting strict feasibility.

Write $E_0=T(A\otimes C)$ and $E_1=E\ominus E_0$, with dimensions $l_0$ and $l_1$. Use superscripts $0,1$ for projections of $T$ and let $R_0,R_1\subset A^*$ denote their row supports, the annihilators of their unused rows. Put $a_0=\dim R_0$. Compression onto the two columns of $C$ as in \eqref{hbound} gives $t\le 2m-l_1+(m+1)$ by Proposition~\ref{prop:smallblocks}. Thus $0\le l_1\le H\le m-3$. In particular $l\le H$ when $\rho=0$.

\begin{lemma}\label{rank}
Let $T:A\otimes B\to E$ be surjective and satisfy \eqref{p3:flat} and \textup{(A)}, \textup{(B)}. For $\rho=2$ one has $a_0\ge2$, $l_0\ge3$ and $l\ge a+1$. This estimate also holds for such an array without a specified Gram tensor.
\end{lemma}
\begin{proof}
Let $\sigma_0$ be the row two-form of $T^0$, with the column factor $\tau$. By \eqref{sigma0}, $\sigma_0=\sigma-\sum_{i=1}^{l_1}\alpha_i\wedge\beta_i\in\Lambda^2R_0$, where $\alpha_i,\beta_i$ are the row coefficients of the $E_1$ components in the oriented frame of $Q$. This form is nonzero by (B) applied to $E_0\ne0$, giving $a_0\ge2$.

Here $l_1$ can exceed two. Write $p_0=a-a_0$, choose $\sigma=p_1\wedge p_2$, and form
\[
 J=(p_1,p_2,\alpha_1,\beta_1,\ldots,\alpha_{l_1},\beta_{l_1}):A\to\R^{2(l_1+1)} .
\]
The standard area form on the first pair minus the sum of the remaining area forms pulls back to $\sigma_0$. We have $R_0+R_1=\ann U\supseteq \Pi$ since $U\subseteq D_\Pi$. Thus $\ker J\cap\ann R_0=U$ and the space $I=J(\ann R_0)$ has dimension $p_0$. As $\sigma_0\in\Lambda^2 R_0$, the symplectic orthogonal $I^\omega$ contains $J(A)$ and $I$ is isotropic. The pairing on $J(A)$ factors through $I^\omega/I$, so
\[
                       \rk\sigma_0\le 2(l_1+1-p_0).
\]
Thus $p_0\le l_1$. The maximal-slice argument in the proof of Lemma~\ref{lem:rho2} and \eqref{sigmarank} uses only \eqref{p3:flat} on $T^0$, $\rho=2$ and exclusion of simple target functionals. It gives $l_0\ge a_0$, with equality forcing $\rk\sigma_0\ge4$. In the equality case $p_0\le l_1-1$. In both cases $l_0\ge3$ and $l_0+l_1\ge a+1$.
\end{proof}

\subp{Ruling out a two-plane in a Gram kernel.}
Suppose a feasible $X$ has a real two-plane $E'\subseteq\ker X$ contained in $\Pi\otimes Q$ for some pair of planes. This is the configuration of \eqref{event}. It contains no nonzero simple covector since $F$ has a positive definite representative on $V$. Work on $K=(E')^\perp$, perturbing within $K$ to obtain strict feasibility there with length at least $t$. The splitting and complementary-column cost of \eqref{K}--\eqref{localM} involve just the selected two rows and the splitting $B=C\oplus C^\perp$. The $m-2$ untouched rows give $D_\Pi\otimes B^*$ in $S(K)$, and the same two-dimensional summand in the selected rows has definite determinant. Thus
\[
 \dim K=4m-2,\quad \dim S(K)=4(m-2)+2,\quad
 M_\lambda\succeq0,\quad\rad M_\lambda=D_\Pi\otimes B^* .
\]
Since $d(K)=(4m-6)-3(4m-2-t)=D$, \eqref{index} gives a support $W$ with $d_{D_\Pi}(W)=d(W)\ge D$. Inside $W$ maximize $d_{D_\Pi}$ and then minimize the supporting dimension. At that support take $N$ to be the span of the images of the maps into $D_\Pi$ so that \eqref{terminal} still holds with $N$. Positive dimension difference forces $n>0$. For $n=1$ the span in \eqref{terminal} is zero and two independent maps into a single row force the full row by \eqref{rank1}. Its mixed relations have dimension at least $4(t-4)-10(m-1)>0$, a contradiction. For $n\ge2$, \eqref{one} gives $\exc(n)\ge D$ with $n\le m-2$, violating \eqref{prior}. This proves the required exclusion for general $m$.

\secname{Cohomology of the primary graph}\label{cns:16}\label{primaryclasses}
In the primary graph and chain arguments, cohomology has coefficients in $\FF_3$. All spaces to which we apply the Vietoris--Begle theorem are compact semialgebraic spaces, hence triangulable \cite[Ch.~9]{BCR}. Their singular and \v{C}ech cohomology agree. We use the following form of the theorem \cite[Ch.~I, \S1, p.~42]{Sky}. If a continuous surjection between these spaces has fibres with vanishing reduced cohomology in degrees $0,\ldots,d-1$, pullback is an isomorphism below degree $d$ and injective in degree $d$. In particular, contractible fibres give an isomorphism in all degrees.

For a real bundle $R$ put $p_1(R)=-c_2(R_\C)$. It is additive by the Whitney formula since $c_1(R_\C)=0$ modulo three \cite{MS}. In particular $p_1$ vanishes on a direct sum of three copies of a real bundle. Orient $C$ as in Section~\ref{sec:coh}, with the metric identification between $B$ and $B^*$. Denote the three Euler classes by $x=e(\Pi), y=e(Q), z=e(C)$, also writing them for their pullbacks. We use the injection for the graph, the oriented-quadric calculation and the compact semialgebraic covering argument of \eqref{VB1} and the proof of Proposition~\ref{prop:force}. The quadric computation there is stated for arbitrary ambient dimension. Here its two top powers have exponents $m-2$ and $2$. Thus
\begin{equation}\label{top}
   x^{m-2}z^2\ne0,\qquad yz=z^3=0,\qquad z|_{\rho=1}=0 .
\end{equation}
Here $yz=e(Q\oplus C)=0$ since $Q\oplus C$ is trivial, and $z^3=0$ by dimension. The last assertion uses the kernel line in Lemma~\ref{lem:rest}. Throughout, a vanishing on a semialgebraic part is required only on each of its compact semialgebraic subsets. We use the covering argument in the following form. For a finite semialgebraic partition of a compact semialgebraic space, if a class for each part vanishes on all its compact semialgebraic subsets, the product of the classes vanishes on the whole space. We use the compatible subdivision and relative cup product of the proof of Proposition~\ref{prop:force}. Its construction employs one open neighborhood of a compact subcomplex for each part and applies to any finite number of parts.

\begin{lemma}\label{eylemma}
On each fixed-rank part of $\rho=0$ one has $x=l y$.
\end{lemma}
\begin{proof}
For $l=1,2$ this is the calculation in Lemma~\ref{lem:rest} with the exclusion just proved. We give the extension to $l\ge3$. The bundle $\mathcal E=\im Y\subseteq A^*\otimes Q$ has the inverse metric of $Y$ on its image. In an orthonormal frame for this metric define
\[
       j:A\to\mathcal E\otimes Q,\qquad j(u)=\sum_i v_i\otimes v_i(u).
\]
This definition is frame independent. The symplectic pairing on the target given by the metric times the area form of $Q$ pulls back to $\sigma$ by \eqref{p3:flat}, since $Y=\sum_i v_i^2$. Its restriction to $W=j(A)$ has rank two, so $a=\dim W$ satisfies $a-2\le2l-a$. Evaluation on either column is injective on $\mathcal E$ since a nonzero element cannot be simple. Hence $l\le a\le l+1$. If $a=l$, identifying the first column with the row support expresses the second as an endomorphism without a real eigenvector. A nonreal eigenvector and its conjugate give an invariant real two-plane. Restricting the first column to this plane gives a two-plane of $\mathcal E$ supported on two rows and $Q$, contradicting Section~\ref{fixedsetup}. Thus $a=l+1$.

Let $J$ be the positive quarter-turn on $Q$, and let $\mathcal R$ be the radical of $W$, now its symplectic orthogonal. The bundle $\mathcal R\oplus J\mathcal R$ is the complexification of a real bundle and has zero first Chern class modulo three. Its metric orthogonal is a complex line contained in $(J\mathcal R)^\perp=W$ and projects isomorphically to $W/\mathcal R$. The symplectic orientation identifies this quotient via $j$ with $A/D_\Pi$ and hence with the oriented plane $\Pi$. The full complex bundle is $\mathcal E_\C\otimes_\C(Q,J)$ of first Chern class $l y$. This proves the formula.
\end{proof}

In particular $xz$ cannot vanish on every compact semialgebraic subset of $\rho=2$. Otherwise the cover would give $(xz)z\prod_{i=1}^H(x-iy)=0$, violating \eqref{top} after multiplication by $x^{m-3-H}$. An empty product means one.

\subp{The two projections.}
For the primary cost let $H_\pm$ be the radical plus the corresponding definite spectral plane of $M_\lambda$ on $\operatorname{Hom}(B,A)$. The determinant calculation of Section~\ref{sec:coh}, \eqref{euler} takes place on $\operatorname{Hom}(C,\Pi)$, using the metric to identify $\Pi$ with a row plane. The remaining coordinates belong to the radical for every $m$. Consequently $\dim H_\pm=4m-2$ and the two omitted planes have squared Euler classes $(x+z)^2,(x-z)^2$ in some order. The stacked projection
\begin{equation}\label{stack}
       H_\pm\longrightarrow ((L^\perp)^*)^{\oplus3},\qquad
                \Phi\longmapsto\pi_\pm L_\Phi|_{L^\perp}
\end{equation}
has kernel $S(L)$ by \eqref{M}--\eqref{dimS}. Here $\pi_\pm$ project to the two framed three-spaces in a fixed orthogonal splitting for the exterior pairing. Indeed $S(L)$ lies in the radical by polarization, and on $H_\pm$ the simultaneous vanishing of the indicated components forces both signs to vanish. Counting dimensions gives
\begin{equation}\label{primary}
                 d(L)\ge D-2,\qquad q(L)=k+f-h.
\end{equation}

\secname{Reduction inside the chosen kernel}\label{cns:17}\label{retain}
Fix a point with $\rho=2$ and keep its $T$ throughout this section. Only supports $W\subseteq L$ are used.

\begin{lemma}\label{compress}
Under the hypotheses of Lemma~\ref{gap}, $T(N\otimes B)\perp E_0$. Thus
\[
          n\le m-2,\qquad R\le 4b-l_0,\qquad t\le4b-l_0+P(n).
\]
If \eqref{normal} holds then $U_0\subseteq U$.
\end{lemma}
\begin{proof}
As $W\subseteq\ker T$, the map $T$ factors through the quotient $Z$. Thus the identities \eqref{pencil} give $T_v|_N=T_{v_0}|_N C_v$ and $T_{v_0}|_N D_v=0$. Set $G=(T_{v_0}|_N)^\mathsf T(T_{v_0}|_N)$. For $c\in C$ equation \eqref{p3:flat} says that $T_c^\mathsf T T_v$ restricted to $N$ is symmetric for every $v$. First take $v=v_0$ and then arbitrary $v$ to obtain $[G,C_c]=[GC_c,C_v]=0$. A nonzero eigenspace of $GC_c$ lies in $\im G$ and is invariant under all $C_v$. The $C_v$ commute on it by \eqref{pencil} and $D_v^\mathsf T G=0$. A common eigenvector $u$ there would give $T_vu=g\gamma(v)$ with $g\ne0$ and $\gamma(c)\ne0$. Equation \eqref{p3:flat} with $c$ then gives
\[
        \inn{g}{T_v w}=\gamma(v)\inn{g}{T_c w}/\gamma(c),
\]
a nonzero simple covector in $\im T^*$. Consequently $GC_c=0$, so $T_cN=0$. Another application of \eqref{p3:flat} gives the orthogonality. Hence $N\subseteq\ann R_0$ and the $l_0$ independent equations from $T^0$ survive on the quotient by $N\otimes B$, killing the projection of $W$. Now use Lemma~\ref{rank} and \eqref{compression}. The last inclusion follows from $W\subseteq L$.
\end{proof}

\subp{A bound for all supports.}
We have
\begin{equation}\label{alld}
                    d(W)\le D-1\qquad (W\subseteq L).
\end{equation}
Indeed maximize $d(W)$ and minimize dimension as in \eqref{terminal}. Take $N$ to span the images. If $d(W)\ge2$, $n\le1$ is excluded by the full-row argument of Section~\ref{fixedsetup}, while $n\ge2$ gives $d(W)\le\exc(n)$ by \eqref{one} and $n\le m-2$ by Lemma~\ref{compress}. This proves \eqref{alld}. Since $S(L)$ contains $U\otimes B^*$, we also have
\begin{equation}\label{rowineq}
     4k\le3(k+f-h)+D-1,\qquad a\ge3h+1\ge4.
\end{equation}

\subp{The additional mixed constraints.}
For the mixed multiplication of Lemma~\ref{p3:mixed}, one may now take $c=a-2$. Indeed
\[
        v\otimes(bc')\ \longmapsto\ \inn{T(yb)}{T(vc')}
                         \qquad(y\in D_\Pi\ \bmod U)
\]
gives well-defined functionals by \eqref{p3:flat}. They annihilate the mixed image since $W'\subseteq\ker T$. To check independence, a vanishing linear combination gives $y\in D_\Pi$ with $T(yB)\perp T(A'\otimes B)$. The omitted row is a full row of $W\subseteq L$ and is killed by $T$, so $T(A'\otimes B)=E$. Hence $y\in U$, giving $a-2$ independent functionals. This gives the dimension-dependent form of the improvement in Lemma~\ref{lem:count}. In particular
\begin{equation}\label{retained}
              \beta_N(W)\ge r\max\{0,4R-10b+a-2-e\}.
\end{equation}

\secname{Two reductions in the primary kernel}\label{cns:18}\label{iterate}
We need only the first two levels inside $L=\ker T$. For $i=1,2$ with $D-i\ge2$, suppose there is a support $W\subseteq L$ with $d(W)\ge D-i$. Minimize $\dim N$ among pairs $(N,W)$ with $W\subseteq L$ supporting the fixed form and $d_N(W)\ge D-i$. Put $b_i=m-\dim N$. For this $N$, maximize $d_N(W)$ and then minimize $\dim W$ inside $L$. At $i=2$ existence follows from \eqref{primary} when $D\ge4$.
\begin{lemma}\label{iter}
At either selected level, \eqref{normal} holds with distinct column lines, $d_N(W)=D-i$, $r>0$ and
\begin{equation}\label{recur}
 3R=8b_i+i,\qquad b_i\equiv i\pmod3,\qquad
 e\ge (2b_i+4i)/3+a-2 .
\end{equation}
If the first level exists then $b_1\ge4$. If also $D\ge4$, then $b_2\ge11$.
\end{lemma}
\begin{proof}
Minimality makes the images span $N$, and \eqref{terminal} holds. As in the proof of \eqref{alld}, $2\le n\le m-2$. By \eqref{prior} and \eqref{one} the gap is at most $i-1\le1$. Lemma~\ref{gap} gives the normal form with distinct lines. We have $r>0$ by \eqref{cost}. Since $\beta_N(W)=0$, \eqref{retained} gives
\[
 e\ge 4R-10b_i+a-2=(2b_i+4(D-d_N(W)))/3+a-2\ge 2,
\]
using \eqref{alld} and \eqref{rowineq}. Now \eqref{next} permits $U_0$ at value at least $d_N(W)-1$. This forces $d_N(W)=D-i$ by minimality. Equation \eqref{p3:eq} gives the remaining identities. If $i=1$ then $b_1\ge2$ rounds up to four. When both levels are allowed, $b_2\ge b_1+e\ge10$ rounds up to eleven.
\end{proof}

\secname{Removing any number of simple rows}\label{cns:19}\label{cubeSec}
We give a family argument with no upper limit on the number of special rows. The main point is to describe \emph{all} intermediate slacks with decomposable rectangle cost. Their set is a cube, even though a choice of coordinates on it may become singular in a family.

\subp{A fixed-rank observation.}
On every compact semialgebraic part of $\rho=2$ with $l$ fixed, $xz=0$. Denote the two maps in \eqref{stack} by $D_\pm:H_\pm\to G_0$, where $G_0=((L^\perp)^*)^{\oplus3}$. Both have kernel $S(L)$ and cokernel dimension $d(L)-(D-2)\le1$ by \eqref{alld}. The spaces $H_\pm$ are generally different bundles. To compare them, let $J:H_+\to H_-$ be orthogonal projection. The square block map
\[
     \begin{pmatrix}J&D_-^*\\ D_+&0\end{pmatrix}
     :H_+\oplus G_0\longrightarrow H_-\oplus G_0
\]
has corank at most one. Indeed for a kernel vector $(v,w)$ one has $v\in S(L)$, $Jv=v$ and $D_-v=0$. Pairing the first equation with $v$ gives $\|v\|^2=0$. The kernel is therefore $\{0\}\oplus\ker D_-^*$, of dimension at most one. Apply the cofactor isomorphism and double-cover transfer of Section~\ref{sec:coh} to this block map. Additivity of $p_1$ gives $p_1(H_+)=p_1(H_-)$. By \eqref{stack} and the complementary planes described there, the two classes are $-(x\pm z)^2$ in some order. Subtraction gives $4xz=0$.

Write $A'=U^\perp$, $K=L\cap(A'\otimes B)$ and use $S(K)$ for the maps valued in $A'$ in this section. Write $R_v=T(v\,\cdot)$.

\begin{lemma}\label{limitrow}
Suppose $\rho_i=\rho=2$, $l_i=a_i+1$ along a convergent sequence and $l=a+1$ at its limit. Pass to a subsequence with $l_i=l+s$, $E_i\to E\oplus G$, $G\perp E$, and converging row-map spaces $\mathcal A_i=\{R_{i,u}:u\in A\}$. Then
\[
  \lim\mathcal A_i=\mathcal A\oplus\mathcal W,\qquad
  \mathcal W=\Span\{d_j\otimes\eta_j:1\le j\le s\},
\]
where $\mathcal A$ is the actual limiting array's row-map space, the $d_j$ are an orthonormal basis of $G$ and $\eta_j\ne0$. In particular projection of any limiting row map onto $E$ belongs to $\mathcal A$.
\end{lemma}
\begin{proof}
For the limiting array, every map $Z_0:B\to E$ satisfying
\begin{equation}\label{extension}
       \inn{Z_0 b}{T(vc)}=\inn{Z_0 c}{T(vb)}
                   \quad(v\in A,\ b,c\in B)
\end{equation}
belongs to $\mathcal R=\{R_u:u\in D_\Pi\}$. If in $\mathcal A$, this is immediate from \eqref{p3:flat}. Otherwise adjoin $Z_0$ as an extra row, extending $\sigma$ by zero. The array still satisfies \eqref{p3:flat} and has effective row dimension $a+1$ and target dimension $l=a+1$. The new array has $\rho=2$ by restriction to the original rows. A nonzero simple target functional would restrict to a simple functional, nonzero by surjectivity of the original $T$, contradicting (A). A projected form of zero rectangle cost would also have zero cost on the original rows, contradicting (B). Hence Lemma~\ref{rank} applies to the enlarged array and requires $l\ge a+2$, impossible. No feasibility assertion for the enlarged array is needed.

After a further subsequence let $\mathcal R_i$ of dimensions $a+s-2$ converge to $\mathcal R_\infty$. This limit contains $\mathcal R$ because each $u\in D_\Pi$ can be approximated by $u_i\in D_{\Pi_i}$. For every map in the limit, projection to $E$ satisfies \eqref{extension}, hence belongs to $\mathcal R$. Thus $\mathcal W=\mathcal R_\infty\ominus\mathcal R$ takes values in $G$. Its dimension is $s$, and its maps satisfy
\[
       \inn{Rb}{R'c}=\inn{Rc}{R'b}\qquad(R,R'\in\mathcal W)
\]
by passing to the limit on the varying $D_{\Pi_i}$. The evaluation map $\mathcal W\times B\to G$ is flat, has no unused row and satisfies $\dim\mathcal W=\dim G=s$. The maximal-slice and simultaneous diagonalization arguments of Lemma~\ref{lem:slice} and its proof give the asserted diagonal form. The full limiting space contains both $\mathcal A$ and $\mathcal W$, whose dimensions add up to $a+s$. This proves the claim.
\end{proof}

\begin{theorem}[The interval of intermediate slacks]\label{cube}
Let $Z$ be a compact semialgebraic subset of the locus $\rho=2$ with $l=a+1$. Suppose at each point $S(K)$ has a basis
\[
              v_i\otimes\gamma_i,\quad 1\le i\le p_*,
\]
with independent $v_i\in A'$ and pairwise nonproportional $\gamma_i$. Allow $p_*=0$ and assume $l-p_*$ is constant on $Z$. Write $H_*$ for the span of the images of the $R_{v_i}$, and put $Y_\infty=T^*(I-\Pi_{H_*})T$. Then the following hold.
\begin{enumerate}
\item $Y_\infty$ is continuous of rank $l-p_*$.
\item In the order interval $Y_\infty\preceq Y'\preceq Y$, the slacks of rectangle form $\sigma'\otimes\tau$ with $\sigma'$ decomposable form a closed $p_*$-cube up to homeomorphism. All have $\sigma'\ne0$.
\item $xz|_Z=0$.
\end{enumerate}
\end{theorem}

\begin{proof}
\subp{The target space of the simple rows.}
For $v_i$ we have $R_{v_i}=g_i\otimes\gamma_i\ne0$. If $\gamma_i$ is nonzero on some $c\in C$, \eqref{p3:flat} with $c$ makes $T^*g_i$ simple, a contradiction. Thus $\gamma_i\in Q$, and the same equation gives $g_i\perp E_0$. The given basis lines are the only simple lines of $S(K)$, by independence of row factors and distinct column lines.

Choose $b_0,b_1$ modulo $C$ with $\tau(b_0,b_1)=1$ and every $\gamma_i(b_0)\ne0$. The vectors $h_i=T(v_i b_0)$ are independent. Otherwise a nonzero combination $v$ of the $v_i$ would satisfy $R_v(b_0)=0$. Since $R_v(C)=0$ and $v\in A'$, it would be a nonzero rank-one map with a new column line vanishing at $b_0$. This contradicts the description of $S(K)$. In particular $\dim H_*=p_*$, proving the rank assertion.

\subp{Continuity when rank changes.}
For a row-map space $\mathcal A=\{R_u:u\in A\}$ define its first prolongation by
\[
 \mathcal A^{(1)}
  =\{M\in\operatorname{Hom}(B,\mathcal A):M(b)c=M(c)b
                               \text{ for all }b,c\}.
\]
The isomorphism $A'\to\mathcal A$, $v\mapsto R_v$, identifies $S(K)$ with $\mathcal A^{(1)}$. Hence $H_*$ is intrinsically the span of all values $M(b)c$.

For a sequence converging in $Z$, take any subsequence along which the ranks $l_i=l+s$ are fixed and the spaces $E_i,\mathcal A_i,\mathcal A_i^{(1)},H_{*,i}$ converge in their Grassmannians. Such further subsequences exist by compactness. Since $T_i\to T$, the limiting target contains $E$ and has the form $E\oplus G$, orthogonally. By Lemma~\ref{limitrow},
\[
 \lim\mathcal A_i=\mathcal A\oplus\mathcal W,\qquad
 \mathcal W=\Span\{d_j\otimes\eta_j:1\le j\le s\}
\]
with $d_j$ a basis of $G$ and $\eta_j\ne0$. The prolongation of $\mathcal W$ is spanned by $d_j\otimes\eta_j^2$. Prolongation commutes with this direct sum since the targets are disjoint. Every limit of $\mathcal A_i^{(1)}$ lies in $\mathcal A^{(1)}\oplus\mathcal W^{(1)}$, and equality holds by dimension $p_{*,i}=p_*+s$. Each element of the limiting prolongation is approximated by elements of $\mathcal A_i^{(1)}$. Evaluating on fixed $b,c$ gives $H_*\oplus G\subseteq\lim H_{*,i}$. Both sides have dimension $p_*+s$, giving equality. The projections onto $H_{*,i}$ may thus gain an extra term $\Pi_G$ in the limit. In the endpoint this term disappears, since
\[
 T_i^*(I-\Pi_{H_{*,i}})T_i\longrightarrow T^*(I-\Pi_{H_*}-\Pi_G)T
                         = T^*(I-\Pi_{H_*})T .
\]
Every convergent subsequence of the auxiliary spaces gives the same endpoint, proving continuity. All these spaces and the endpoint are semialgebraic, by their defining equations on rank strata.

\subp{A Schur complement description of the interval.}
For a single point with $p_*=0$ the interval is a singleton. Otherwise use the $h_i$ as a basis of $H_*$ and let $G_*=(\inn{h_i}{h_j})$. Set
\[
  V_*=\Span\{v_i\},\qquad A_1=\ker\big(u\mapsto\Pi_{H_*}T(u b_0)\big).
\]
Then $A=V_*\oplus A_1$. In these row coordinates the two column slices of $\Pi_{H_*}T$ at $b_0,b_1$ have matrices
\[
             [I,0],\quad [\Lambda,B_1],\qquad
       \Lambda=\operatorname{diag}\big(\gamma_i(b_1)/\gamma_i(b_0)\big)
\]
with distinct diagonal entries. All slices on $C$ vanish. The array $(I-\Pi_{H_*})T$ kills $V_*$, and on $A_1$ the removed component has zero rectangle cost. Thus the row two-form of $Y_\infty$ is $\sigma|_{A_1}$ extended by zero on $V_*$. Because $H_*\perp E_0\ne0$, condition (B) applied to $E\ominus H_*$ shows that this restriction is nonzero. Its rank is at most two by restriction, hence exactly two.

Each $Y'$ in the interval is $Y_\infty+(\Pi_{H_*}T)^* R(\Pi_{H_*}T)$ for a unique symmetric form $0\preceq R\preceq I$ on $H_*$, by surjectivity and factorization through the kernel. In the $h_i$ basis its matrix $M$ satisfies $0\preceq M\preceq G_*$. The row two-form is the skew matrix
\begin{equation}\label{blockcube}
   \begin{pmatrix}
    M\Lambda-\Lambda M & MB_1\\
    -B_1^\mathsf T M & \sigma|_{A_1}
   \end{pmatrix}.
\end{equation}
For $M=G_*$ the rank is two. On $A_1$ the restriction already has rank two, so $A_1$ maps onto the quotient of $A$ by $\rad\sigma$. Thus its radical is $A_1\cap\rad\sigma$. The upper right block $G_*B_1$ vanishes on this subspace, and $G_*$ is invertible. Passing to the two-dimensional quotient, write $J_1$ for its nonsingular skew matrix and $B_2$ for the induced matrix of $B_1$. By the Schur complement, rank two in \eqref{blockcube} is equivalent to
\begin{equation}\label{ricc}
             M\Lambda-\Lambda M+M B_2 J_1^{-1} B_2^\mathsf T M=0 .
\end{equation}
Applying \eqref{ricc} to a vector in $\ker M$ gives $M\Lambda v=0$ for each such $v$. Thus $\ker M$ is invariant under $\Lambda$ and is a coordinate subspace because the eigenvalues are distinct. Let $S$ index the surviving coordinates. Multiplication by $M_{SS}^{-1}$ on both sides of the restricted equation, and comparison with the equation for $G_*$, gives
\[
       [\Lambda_{SS},\,M_{SS}^{-1}-(G_*^{-1})_{SS}]=0 .
\]
The difference is diagonal. The condition $M\preceq G_*$ is exactly
$M_{SS}\preceq((G_*^{-1})_{SS})^{-1}$, by taking a Schur complement on the omitted coordinates. Thus the diagonal entries of the difference are nonnegative. Conversely these conditions suffice, by reversing the computation.

Consequently all intermediate slacks of the required kind are parametrized bijectively by $w\in[0,\infty]^{p_*}$ via
\[
   S=\{i:w_i<\infty\},\qquad
   M_{SS}=\big((G_*^{-1})_{SS}+\operatorname{diag}(w_i:i\in S)\big)^{-1},
\]
with zeros elsewhere. The empty set yields $M=0$. To check continuity at an infinite coordinate, take a converging sequence of parameters and pass to a subsequence with a fixed set of finite indices. Split this set into those staying finite in the limit and those diverging. The off-diagonal block in the matrix to be inverted is fixed and the inverse of the diverging diagonal block tends to zero in norm. Block inversion gives precisely the stated formula on the limiting finite indices, with zeros elsewhere. Compactness gives a homeomorphism. The lower block in \eqref{blockcube} guarantees nonvanishing throughout.

\subp{Passing from fibres to a family.}
Let $\mathcal I$ be the graph of the admissible intervals over $Z$. The row form $\sigma'$ is recovered continuously by contracting the rectangle cost with the unit form $\tau$. Proportionality in the column factor and the condition $\rk\sigma'\le2$ are closed. Every $Y'$ satisfies $0\preceq Y'\preceq Y$ and dominates the nonzero endpoint. Thus $\mathcal I$ is compact semialgebraic, even if the dimension of its fibres changes. Projection onto $Z$ induces an isomorphism on cohomology by Vietoris--Begle \cite{Sky}, since each fibre is contractible. Both endpoint sections therefore induce the inverse of this isomorphism on cohomology. The graph maps to the original graph $\mathcal Z$ by normalizing $Y'$ and $\sigma'$ by $\|\sigma'\|$, taking the oriented plane of $\sigma'$ and retaining $Q$. Indeed a feasible $X$ killed by $Y$ is also killed by $Y^\prime$ since $0\preceq Y^\prime\preceq Y$, proving optimality by \eqref{dual}. Before normalization $Y'-Y$ vanishes on $(A\otimes C)\times V$, since $\Pi_{H_*}T(A\otimes C)=0$. Thus $\rho=2$ persists. The first section gives the inclusion of $Z$. The second has constant rank, so its pullback of $xz$ vanishes by the fixed-rank observation. Indeed the endpoint still kills the same feasible tensor after normalization, so \eqref{alld} applies there as well. This proves the claim.
\end{proof}

\subp{The class of points used below.}
Let $\mathcal C$ denote the semialgebraic subset of $\rho=2$ with $h=1$ and a basis as in Theorem~\ref{cube} with $p_*=a-5$. Thus $l-p_*=6$. In particular $xz$ vanishes on every compact semialgebraic subset of $\mathcal C$.

\secname{Mixed relations and minimal blocks}\label{cns:20}\label{nested}
Fix $m,t$. For a row subspace $N$, let $\pi_N$ denote the quotient by $N$ and its tensor extension. A block consists of $N$ and
\[
 \mathcal L=\pi_N^{-1}(K),\qquad K\subseteq(A/N)\otimes B .
\]
It is feasible if it supports some form of length at least $t$. Put $n=\dim N$, $b=m-n$, $R=\dim K$ and
\[
 \begin{split}
 \Delta&=3(t-R)-8n=d_N(\mathcal L),\\
 J(K)&=\ker[B\otimes K\longrightarrow(A/N)\otimes\Sym^2B],
       \qquad j=\dim J(K).
 \end{split}
\]
For a nested block $N'\subseteq N$, $\mathcal L'\subseteq\mathcal L$, the map $A/N'\to A/N$ takes $K'$ into $K$. The induced surjection of multiplication targets pulls annihilators of the old image injectively into annihilators of the new image. Since $j=4R-10b+\dim\operatorname{coker}$, we obtain
\begin{equation}\label{pullblock}
 j'\ge j+\frac{2(n-n')+4(\Delta-\Delta')}{3}.
\end{equation}
This argument uses only the inclusions. The two supported forms can differ.

\subp{The initial block.}
Return temporarily to a selected level of Lemma~\ref{iter}, writing $L_T=\ker T$, $A'=U^\perp$, $K_T=L_T\cap(A'\otimes B)$. Set $K=\pi_N(W)$ and $b=b_i$. This gives a feasible block with $\Delta=D-i$ and $3R=8b+i$. The enlarged space $\mathcal L$ need not lie in $L_T$.
\begin{lemma}\label{startblock}
At level one, $b\ge4$ and $j\ge6$. At level two with primary point outside $\mathcal C$, $b\ge8$ and $j\ge12$.
\end{lemma}
\begin{proof}
Write $p_*=\dim((N+U)/U)$. The full rows in \eqref{normal} lie in $U$. Choose $p_*$ hyperplane rows $v_\alpha$ independent modulo $U$. Then $T(v_\alpha c)=g_\alpha\gamma_\alpha(c)$ with $g_\alpha\ne0$. Their projected simple maps lie in $S(K_T)$, so
\begin{equation}\label{prank}
 a-b\le p_*\le\dim S(K_T)=a-3h+d(L_T)-D\le a-4 .
\end{equation}
For $y\in D_\Pi$ the functional $c\mapsto\inn{T(yc)}{g_\alpha}$ is proportional to $\gamma_\alpha$ by \eqref{p3:flat}. Setting these multiples to zero costs at most $p_*$ dimensions in $D_\Pi/U$. Now $T(yB)\perp T(N\otimes B)$ and
\[
 [v]\otimes(c_1c_2)\longmapsto \inn{T(yc_1)}{T(vc_2)}
\]
is well defined, symmetric and annihilates $B\cdot K$ since $T(W)=0$. Testing on $[y]\otimes c^2$ shows injectivity modulo $U$. Thus
\begin{equation}\label{jseed}
            j\ge(2b+4i)/3+a-2-p_* .
\end{equation}
This proves the first claim and the second when $b\ge11$. Otherwise at level two we must have $d(L_T)=D-2$ by Lemma~\ref{iter} and \eqref{primary}--\eqref{alld}. Hence $p_*\le a-5$. Equality forces $h=1$ and a simple basis with distinct column lines as in Theorem~\ref{cube}, contrary to the exclusion of $\mathcal C$. Thus $a-b\le p_*\le a-6$. Since $b\equiv2\pmod3$, we have $b=8$ and \eqref{jseed} gives $j\ge12$.
\end{proof}

\subp{Minimization at an arbitrary level.}
From now on consider any feasible block $(N_0,\mathcal L_0)$ with $\Delta_0\ge v\ge2$, $j_0\ge5$, for an integer $v$. Among feasible blocks nested in it with $\Delta\ge v$, minimize $n$, then $R$, allowing the form to change. Call the choice a minimal block at $v$.
\begin{lemma}\label{minimum}
A minimal block satisfies $\Delta=v$, $j\ge j_0$. Fix any form of length at least $t$ supported there. In any support $W\subseteq\mathcal L$ of this form with $d_N(W)\ge v$ there is a support $W'$ satisfying \eqref{terminal}, \eqref{normal}, with $\pi_N(W')=K$, $d_N(W')=v$ and
\begin{equation}\label{erange}
                  j\le e\le n-4 .
\end{equation}
There is a further support $W_1\subseteq W'$ with $d_{U_0}(W_1)\ge v-1$.
\end{lemma}
\begin{proof}
We have $n>0$ since $n=0$ would require $R<t$ on a support of dimension $R$. Dropping one row from $N$ while keeping $\mathcal L$ fixed raises $R$ by four and lowers $\Delta$ by four. Hence $v\le\Delta\le v+3$ and \eqref{pullblock} gives $j\ge j_0-4\ge1$.

Suppose $N'\subseteq N$ and $d_{N'}(W)\ge v$. Inside $W$ maximize $d_{N'}$ for the fixed form and minimize dimension among maximizers. The result $W'$ satisfies \eqref{terminal}. Take $N''$ spanned by the images of $S_{N'}(W')$. This preserves $S$ and $d$ and gives $n''>0$. By \eqref{one},
\[
 \Delta''=3(t-\dim\pi_{N''}W')-8n''=d_{N''}(W')+g\ge v .
\]
The block $W'+N''\otimes B$ is nested in $\mathcal L$. The two minimizations force $N''=N'=N$ and $\pi_N(W')=K$. Thus no proper $N'$ reaches $v$. When $d_N(W)\ge\Delta$, we also obtain $g=0$ and $d_N(W')=\Delta$.

First take $W=\mathcal L$. We have \eqref{normal} with distinct column lines and $r>0$ by \eqref{cost}. In Lemma~\ref{p3:mixed} the target after removing a full row still projects onto $(A/N)\otimes\Sym^2B$. Pulling back the annihilators for $K$ gives $c=10b-4R+j$. Thus $\beta_N(W')=0$ implies $e\ge j\ge1$. In particular $n\ge2$. For $e\ge2$ use \eqref{next} to get $d_{U_0}(W_1)\ge\Delta-1$. For $e=1$ take $W_1=W'$, losing just the single simple map. Since $U_0$ is proper, $\Delta=v$, and now $j\ge j_0$ by \eqref{pullblock}.

We may repeat this argument for every $W$ in the statement. Rotate a representation on $W'$ to put its projection modulo $N\otimes B$ into at most $R$ summands. The remaining squares give a form $G$ supported on $W_0=W'\cap(N\otimes B)$, with
\begin{equation}\label{transfer}
  \ell(G)\ge t-R>p(n),\qquad G(u_i^*,\gamma_i)=0\quad(1\le i\le e).
\end{equation}
The first inequality follows by replacing the remaining squares by a shortest representation. The strict inequality uses $\Delta\ge2$. The dual row coordinates $u_i^*$ are independent. Theorem~\ref{th:zero} now gives $n-e\ge4$.
\end{proof}

\secname{Real zeros of the Schur complements}\label{cns:21}\label{contact}
Fix a minimal block of Lemma~\ref{minimum}. Choose a supported form of length at least $t$ and perturb its Gram tensor by a small positive multiple of the identity on $\mathcal L$. Closedness of the shorter length stratum preserves the lower bound. Fix this new form $F$. Using a row complement, identify $\mathcal L=(N\otimes B)\oplus K$. Write its chosen positive definite representative and the mixed variations as
\[
 X_0=\begin{pmatrix}A_1&C_0^*\\ C_0&G\end{pmatrix},\quad
 C=C_0+D',\quad D'\in N\otimes J(K),\quad
 F_{D'}=\mu(A_1-C^*G^{-1}C).
\]
The mixed variations preserve the original polynomial. Write $\Omega$ for the parameters for which $F_{D'}$ is SOS. Completing squares gives $\ell(F_{D'})\ge t-R$ on $\Omega$. We call a real projective zero of the residual form a contact.
\begin{lemma}\label{schur}
For every $D'\in\Omega$, the contacts are nondegenerate minima on $\PP(N^*)\times\PP(B^*)$. Their row factors are independent, their column lines are distinct and their number is at most $n-4$. The set $\Omega$ is a compact convex body containing zero in its interior. For unit $x\in N^*$, $y\in B^*$ and $z=x\otimes y$, it is given by
\begin{equation}\label{omegaineq}
 f_{x,y}(D')=A_1(z,z)-\|G^{-1/2}Cz\|^2\ge0 \qquad\forall x,y .
\end{equation}
\end{lemma}
\begin{proof}
For a feasible parameter let $W_*$ be the sum of all Gram ranges of the residual form. A finite average realizes this range. On $N\otimes B$ use threshold $t-R$ and perform the zero-cost reductions in Lemma~\ref{indexlem} until strict feasibility. Each step preserves all representatives, so the last support is $W_*$. The initial dimension difference is $\Delta=v$, hence
\[
       \dim S_N(W_*)-3(\dim W_*-(t-R))\ge v.
\]
Adjoin the graph $\{(C^*G^{-1}z',z'):z'\in K\}$ to $W_*$. The resulting $\widehat W$ supports $F$, meets $N\otimes B$ in $W_*$ and has $d_N(\widehat W)\ge v$. Lemma~\ref{minimum} supplies $W'\subseteq\widehat W$ with $W_0\subseteq W_*$. In particular
\[
  W_*^\perp\subseteq\Span\{u_i^*\otimes\gamma_i:1\le i\le e\}
                       \subset N^*\otimes B^* .
\]
The only simple lines on the right are the displayed lines. At one of them, a tangent vector $\dot x\otimes\gamma_i+u_i^*\otimes\dot y$ in the span must have $\dot x\parallel u_i^*$ and $\dot y\parallel\gamma_i$, by comparison of row coordinates. Thus no nonzero projective tangent vector kills the differentials of all summands of a representative with range $W_*$. Their squared differentials give a positive definite Hessian up to a factor two. This proves the contact assertions using \eqref{erange}. The choice of $W'$ is made separately at each parameter.

To prove sufficiency of \eqref{omegaineq}, suppose a nonnegative residual form is outside the SOS cone. Along the segment from zero to this parameter the first boundary point occurs strictly before the endpoint. Its residual form is strictly positive by concavity of the evaluations. A nonzero supporting functional of the SOS cone gives a positive semidefinite Hankel form whose image lies in $W_*^\perp$. Expand it in the displayed simple covectors. Testing the Hankel symmetry on rows $i,j$ gives the off-diagonal coefficient times $\gamma_i\wedge\gamma_j$ equal to zero. The matrix is therefore a nonzero nonnegative combination of evaluations at real points, contradicting strict positivity. This proves sufficiency. The inequalities imply closedness and convexity. Testing on product basis vectors bounds $C$, and strict positivity at zero is uniform on the compact set of unit pairs.
\end{proof}

\subp{Slices and their normal cones.}
On an affine slice fix $k$ contacts, meaning that the values and first projective derivatives vanish identically there. Require a parameter $D_*$ on the slice with exactly these contacts. Its direction space is $U'\otimes M$, where $U'$ is the common kernel of the fixed row factors and $M\subseteq J(K)$. Put $u=n-k$, $s=\dim M$. Initially $k=0$ and $M=J(K)$. The conditions at the fixed points and compactness away from them make $D_*$ a relative interior point by Lemma~\ref{schur}.

For $s>0$ maximize a nonzero linear objective $\lambda:M\to U'^*$ on the feasible slice. At an optimum $D'$ write the new contacts as $(x_i,y_i)$ and put $z_i=x_i\otimes y_i$. Regard $P\in J(K)$ as a map $B^*\to K$. The outward normals of the active new inequalities are $\bar x_i\otimes\bar w_i$, with bars denoting restrictions to $U'$ and $M$, where
\[
             w_i(P)=2\inn{G^{-1}Cz_i}{P(y_i)} .
\]
The $\bar x_i$ are independent. Each $\bar w_i$ is nonzero since the inequality is strict at $D_*$ and concave. All directions strictly inward at the new contacts are feasible for a sufficiently short positive step. Indeed, near each new contact use strict positivity of the directional derivative, near each fixed contact use stationarity and positive definite Hessian, and elsewhere use compactness. Independence gives a strictly inward direction. Separation from the cone of normals, followed if necessary by adding a small strictly inward direction, gives the unique expansion omitting zero coefficients
\begin{equation}\label{positiveatoms}
 \lambda=\sum_i A_i,\qquad A_i=c_i\bar x_i\otimes\bar w_i,\quad c_i>0,
 \qquad\Span\{\bar w_i\}=\im\lambda^* .
\end{equation}
The span identity follows from row independence. For a maximal rank objective this gives $\min(u,s)\le u-4$ by Lemma~\ref{schur}, so $u\ge s+4$.

\begin{lemma}\label{atomic}
The positive terms in \eqref{positiveatoms} are independent of the choice of optimum. The probability measure
\[
        \nu_\lambda=\frac{\sum_i\|A_i\|\,\delta_{[\bar w_i]}}{\sum_i\|A_i\|}
\]
on $\PP(M^*)$ varies weakly continuously over all nonzero objectives, including changes of rank. On any set where the number of positive terms is constant they vary continuously as an unordered set.
\end{lemma}
\begin{proof}
At another optimum each supporting inequality with positive coefficient is an equality in its linearization. Expanding the squared norm in \eqref{omegaineq} shows that the difference $H$ of the two parameters satisfies $Hz_i=0$ for every positive term. Thus those contacts and their normals persist. Uniqueness at the second optimum gives the same expansion.

For $\lambda_a\to\lambda\ne0$, pass to a subsequence with fixed number of terms and convergent optimizers and contact pairs. The limiting optimizer is optimal. Two new contacts cannot coalesce, nor can one approach a fixed contact. In a small coordinate ball at the limiting zero the Hessian stays positive definite for nearby parameters, giving at most one stationary point there. Pair the expansion with $D'_a-D_*$. Before multiplication by $c_i$ each pairing is at least $f_{x_i,y_i}(D_*)$ by concavity, with strictly positive limit. Hence all coefficients stay bounded. Subsequence limits, with zero terms removed, give the unique expansion at $\lambda$. The denominator is at least $\|\lambda_a\|$, proving both assertions.
\end{proof}

\subp{Passing to a smaller slice.}
At the chosen optimum take a line or plane $P\subset M^*$. Fix all new contacts with $\bar w_i\in P$, including those with zero coefficient. Denote their index set by $S$. Through this optimum use the slice with directions
\begin{equation}\label{newslice}
 \left(U'\cap\bigcap_{i\in S}\ker x_i\right)\otimes\ann_M P .
\end{equation}
For a direction $H$ here the contraction $H(x_i)$ vanishes. Values and column derivatives at the retained points stay zero. The change in the derivative along $\dot x$ is $-w_i(H(\dot x))=0$. At the other new contacts the restricted second factors are nonzero, and the restricted row factors remain independent. If any remain, move a short distance strictly inward at all of them by the preceding neighborhood argument. Thus the smaller slice again has a feasible point with precisely its fixed contacts.

\secname{Circle moments on a disk bundle}\label{cns:22}\label{disk}
We use integral cohomology in this section. Over each oriented plane we allow the two singular values and their axes to vary. At rank one the span identity in \eqref{positiveatoms} determines the whole measure. This boundary condition supplies one additional moment equation.
\begin{lemma}\label{planemom}
On a slice with $s\ge3$ there is a rank-two objective whose positive terms have at least $s$ distinct second-factor lines.
\end{lemma}
\begin{proof}
Use Euclidean identifications and an isometric embedding $I:M^*\to U'^*$. Over $X=\widetilde{\Gr}_2(M^*)$ write $\mathcal P$ for the oriented tautological plane, viewed as a complex line using positive quarter-turn. For $P\in X$ take all positive semidefinite self-adjoint endomorphisms $S$ of $P$ of trace one and put
\[
         \lambda_{P,S}=I S\pr_P .
\]
In an oriented orthonormal frame the coordinate
\[
       \zeta=S_{11}-S_{22}+2\mathrm i S_{12},\qquad |\zeta|\le1,
\]
identifies this parameter space with the unit disk bundle $\pi:\mathbb D(\mathcal P^{\otimes2})\to X$. Indeed $S=ww^\top$ on the boundary gives $\zeta=(w_1+\mathrm i w_2)^2$, and the same transformation rule holds on the whole disk by linearity. The objectives never vanish. By \eqref{positiveatoms} the measure is supported on $\PP(P)$ and on the boundary it is the point mass at $[w]$.

For $1\le a\le s-1$ the moments
\[
 \sigma_a(P,S)=\int_{\PP(P)}w^{\otimes_{\C}2a}\,d\nu_{\lambda_{P,S}}([w]),
                  \qquad \|w\|=1 ,
\]
are continuous sections of $\pi^*\mathcal P^{\otimes 2a}$ by Lemma~\ref{atomic}. The even powers remove the sign ambiguity. The first section equals $\zeta$ on the sphere bundle.

Put $E=\bigoplus_{a=2}^{s-1}\mathcal P^{\otimes2a}$. The relative Euler class of the moment tuple on the disk bundle relative to its boundary is unchanged by the linear homotopy to $(\zeta,0)$, since the first component stays nonzero on the boundary. By the Thom isomorphism this class is the Thom class of $\mathcal P^{\otimes2}$ times $\pi^*c_{s-2}(E)$ \cite{MS}. Equivalently one may replace the zero component by the pullback of a transverse section of $E$. All zeros are then on the zero section of the disk, with the same local indices as on the base.

Writing $\eta=c_1(\mathcal P)$, we have
\begin{equation}\label{relchern}
 \left|\langle c_{s-2}(E),[X]\rangle\right|
 =2^{s-2}(s-1)!\,\left|\langle\eta^{s-2},[X]\rangle\right|
 =2^{s-1}(s-1)!\ne0 .
\end{equation}
Indeed $(v,w)\mapsto[v+\mathrm i w]$ identifies $X$ with the smooth quadric in $\C\PP^{s-1}$. Up to sign $\eta$ is the hyperplane class there, and $s-2$ generic hyperplanes cut the quadric in two points. Thus the moments have a common zero in the interior, where the objective has rank two.

Use a unit complex coordinate there and merge equal lines. For the distinct atoms of masses $t_i$ put $z_i=w_i^2$ and $V_i=(1,z_i,\ldots,z_i^{s-1})^\top$. The positive moments and their conjugates give
\[
                      \sum_i t_i V_iV_i^*=I_s .
\]
Each term has rank one, proving the assertion.
\end{proof}

\begin{lemma}\label{endtwo}
With $s=2$ some feasible point has at least three new contacts.
\end{lemma}
\begin{proof}
Suppose every point has at most two. Each rank-two objective then has exactly two positive terms. If a rank-one objective had two, \eqref{newslice} with its second-factor line would fix both. The remaining one-dimensional mixed space admits another nonzero objective and yields a third contact. Thus a nonzero rank-one objective has just one term.

The space of rank-two objectives retracts onto the space of orthonormal two-frames in $\R^u$. This is connected and simply connected by the sphere fibration with base $S^{u-1}$ and fibre $S^{u-2}$, since $u\ge6$. By Lemma~\ref{atomic} and independence the two terms can therefore be labeled continuously. At a nonzero rank-one limit exactly one survives, by the noncoalescence and uniqueness in that proof. In a small adapted coordinate ball about any such objective, the rank-two part is connected since the rank-one stratum has codimension $u-1$. The larger term thus has a fixed label nearby. This label is locally constant on the connected nonzero rank-one stratum, hence constant.

Take a rank-two decomposition $A_1+A_2$. Along $(1-\tau)A_1+\tau A_2$, $0<\tau<1$, the same point remains optimal, and the positive terms are precisely the two indicated multiples. They survive at opposite endpoints with different labels, a contradiction.
\end{proof}

\begin{proposition}\label{drop}
Under Lemma~\ref{minimum}, $n\ge4+h(j)$. For $v\ge3$ a minimal block at $v-1$ nested in the current block satisfies
\begin{equation}\label{dropbound}
   \Delta'=v-1,\qquad a'=n-n'\ge[h(j)]_1,\qquad j'\ge j+(2a'+4)/3 .
\end{equation}
\end{proposition}
\begin{proof}
With one mixed direction any nonzero objective yields a contact. With two we have three by Lemma~\ref{endtwo}. For $s\ge3$ use Lemma~\ref{planemom} and \eqref{newslice} to retain at least $s$ new contacts at the cost of two directions. Since $h(1)=1$, $h(2)=3$ and $h(s)=s+h(s-2)$ for $s\ge3$, one feasible residual has at least $h(j)$ contacts. Apply the construction of $\widehat W$ in Lemma~\ref{schur} at this parameter. For the resulting $W'$ we have $e\ge h(j)$ and \eqref{erange} proves the first bound.

For $v\ge3$ take $W_1$ from this same application of Lemma~\ref{minimum}. Within $W_1$ maximize $d_{U_0}$ for the current form and then minimize support dimension. For the resulting support $W_2$ let $N_2$ span the images of the maps in $S_{U_0}(W_2)$. As in \eqref{one}, $W_2+N_2\otimes B$ gives a candidate at level at least $v-1$ with $\dim N_2\le n-e$. Start the new minimization from the current block, whose $j\ge5$. The candidate bounds the new minimum even if another form realizes it. Thus $\Delta'=v-1$ and $n'\le n-e$. Since $\Delta\equiv n\pmod3$, we have $a'\equiv1\pmod3$. Use \eqref{pullblock} to finish.
\end{proof}

\secname{The integer bounds and the limiting slope}\label{cns:23}\label{integerbounds}
\begin{proof}[Proof of Theorem~\ref{th:threshold}]
First let $D=\exc(m)\ge4$ be a strict record over the preceding orders starting at two, and take $t=P(m)$. By \eqref{small}, Proposition~\ref{prop:fourplanes} and Theorem~\ref{th:54} we have $m\ge6$ and \eqref{prior} holds. There is a point of $\rho=2$ outside $\mathcal C$. Otherwise Theorem~\ref{cube} would make $xz$ vanish on every compact semialgebraic subset of $\rho=2$, contradicting Section~\ref{primaryclasses}. Use Lemma~\ref{startblock} at level two and minimize at $v=D-2$. By \eqref{pullblock} and Lemma~\ref{minimum}, the new block still has $b\ge B_2=8$ and $j\ge J_2=12$.

Proposition~\ref{drop} now gives $b\ge B_i$, $j\ge J_i$ at each successive level $v=D-i$ down to two, by induction in \eqref{sequence}. At the last level,
\[
 m=b+n\ge B_{D-2}+4+h(J_{D-2}),\qquad m\equiv D\pmod3 .
\]
This proves $m\ge M_D$. The $M_k$ increase strictly since already $B_{i+1}-B_i\ge43$ and rounding adds at most two. If any order has excess at least $k$, the first such order is a strict record with value $D\ge k$, so it is at least $M_D\ge M_k$.
\end{proof}
\[
\begin{array}{r|rrrr}
 k&B_{k-2}&J_{k-2}&h(J_{k-2})&M_k\\ \hline
 4&8&12&43&55\\
 5&51&42&463&518\\
 6&514&352&31153&31671\\
 7&31667&21122&111545283&111576955\\
 8&111576951&74384646&1383268927328653&1383269038905608
\end{array}
\]
For example, $h(12)=12+10+8+6+4+3=43$. An excess of four needs at least eight rows outside the block, forty-three contacts inside it and four rows left over. At $m=52$, the congruence therefore gives $\exc(52)\le1$.

\begin{proof}[Proof of Theorem~\ref{th:slope}]
The lower bound is in Section~\ref{p3:lower}. Since $h(s)\ge s^2/4+s/2$, \eqref{sequence} implies
\[
 J_{i+1}+4\ge (J_i+4)^2/6,\qquad
 J_i+4\ge6(8/3)^{2^{i-2}} .
\]
For $s\ge12$ we have $h(s)\ge(s+4)^2/9$. Thus for $k=\exc(m)\ge4$,
\[
 m\ge M_k\ge 4(8/3)^{2^{k-3}} .
\]
As $\log_2(8/3)>\sqrt{2}$, this gives $k<5/2+\log_2\log_2 m$. The same weak bound holds if $k\le2$, and if $k=3$ use $m\ge3$. Substitution into $3P(m)=8m+k$ proves the claim.
\end{proof}

\secname{Dual rank and independent zero tensors}\label{cns:24}\label{dualrank}
Call a nonzero positive semidefinite Hankel form $Y=T^*T$ a dual support of $F$ if it pairs to zero with one Gram tensor of $F$, hence with all of them. Take $T$ onto, set $l=\rk Y$, and let $a$ be the codimension of $\{u:T(uB)=0\}$.
\begin{theorem}\label{dualsharp}
For $m\ge2$ a dual support of rank $l\ge m-3$ implies $\ell(F)\le p(m)$. In particular it suffices to have $\max(0,m-3)$ independent real zero tensors $x_i\otimes y_i$, with no independence condition on the $x_i$ separately.

If $\im Y$ contains no simple covector and $\ell(F)>p(m)$, then for $s_0=\max\{\lceil a/3\rceil,\lceil l/4\rceil\}$ one necessarily has
\begin{equation}\label{dualcount}
               m\ge 3s_0+4+h(2s_0+a)\ge16 .
\end{equation}
\end{theorem}
\begin{proof}
Suppose $t=\ell(F)>p(m)$ and $D=3t-8m\ge2$. By the bounds through five rows, $m\ge6$. If $a\le2$ and $l\ge m-3$, then $m\le11$ since $l\le4a$. The unused rows give $t\le4a-l+P(m-a)$. Put $s=m-a$, so $4\le s\le10$. Since $s<M_4=55$, Theorem~\ref{th:threshold} gives $3P(s)\le8s+3<9s$. Thus $P(s)\le3s-1$. Hence $t\le2m+a+2\le p(m)$, a contradiction.

If $\im Y$ has no simple covector, $a\ge3$. With a single active row every nonzero image vector would be simple. With two active rows write $T$ in slices $T_1,T_2:B\to\R^l$. The first must be onto, since a nonzero annihilator of its image gives a simple covector. Hankel symmetry forces $T_2$ to kill $\ker T_1$, so $T_2=CT_1$ with $C$ symmetric. An eigenvector would give a simple covector.

Assume therefore $a\ge3$. For this fixed form first minimize $n=\dim N$ subject to $d_N(W)\ge D$ over all supports. For the chosen $N$ maximize $d_N(W)$ and then minimize $\dim W$. We start with $(A,V)$ and make these choices before imposing any kernel constraint. By \eqref{terminal} the resulting $W$ is a Gram range, hence $W\subseteq\ker T$. The images of the maps span $N$. Comparison with $W+N\otimes B$ gives $g=0$ in \eqref{one}, so \eqref{normal} holds with distinct column lines and $r=n-e>0$. Write $d=d_N(W)$. Restricting $N$ to a hyperplane loses at most four dimensions of maps, hence $0\le d-D\le3$.

In Lemma~\ref{p3:mixed} we may take $c=a$. Indeed all active rows give independent functionals $v\otimes bc\mapsto\inn{T(yb)}{T(vc)}$ by Hankel symmetry, testing on $v=y$ modulo the unused rows. The omitted full row is unused. Since $\beta_N(W)=0$,
\[
             e\ge 4R-10b+a=(2b-4(d-D))/3+a .
\]
If $e=0$ then $b\ge a$ and the right side is at least $(5a-12)/3>0$. Thus $e>0$. Use \eqref{next}, or restrict to $U_0$ if $e=1$, to obtain $d=D$ by minimality of $n$. As in \eqref{transfer}, $n-e\ge4$ by Theorem~\ref{th:zero}. Consequently
\[
        b=3s,\qquad R=8s,\qquad e\ge2s+a,\qquad m\ge5s+a+4
\]
for an integer $s\ge0$. Write $T(u_i c)=g_i\gamma_i(c)$. Nonzero $g_i$ are pairwise orthogonal by Hankel symmetry and distinctness of the lines. Their rows are independent modulo unused rows, so $l'=\dim T(N\otimes B)\le a$. After quotienting by this image the map on the remaining rows kills $\pi_N(W)$, giving
\[
           l\le l'+4b-R\le a+4s\le m-4-s .
\]
This proves the rank assertion. For independent zero tensors use the sum of their covector squares. When no zeros are required use the small-order bounds.

In the absence of simple covectors in $\im Y$, all $g_i$ vanish. A nonzero $g_i$ would make $T^*g_i$ simple by Hankel symmetry. Thus $T$ kills $N\otimes B$, so $3s\ge a$ and $4s\ge l$. On the block $W+N\otimes B$ we have $\Delta=D$, and the same $a$ functionals descend to the quotient by $N$, giving $j\ge 2s+a\ge5$. Minimizing as in Lemma~\ref{minimum} only decreases $n$ and preserves this lower bound on $j$. Proposition~\ref{drop} gives \eqref{dualcount}, since $h(5)=9$.
\end{proof}

\begin{proposition}\label{strictpositive}
For every $m\ge3$ there is a strictly positive form on the boundary of the SOS cone with length $p(m)$. Here strict positivity means positivity when both arguments are nonzero. For $3\le m\le16$ this is the maximum on that part of the boundary.
\end{proposition}
\begin{proof}
For the upper bound, any nonzero supporting functional gives a dual support whose image has no simple covector, since such a covector would be a real zero. Use \eqref{dualcount} up to fifteen and Corollary~\ref{cor:seven} at sixteen.

For attainment deform the triples of Section~\ref{p3:lower}. Use cyclic indices $1,2,3$ within one triple and write $E_{ij}=u_i^*\otimes\gamma_j$. For $0<\epsilon<1$ set
\[
 Z=E_{12}+E_{23}+E_{31},\qquad
 C_i=E_{ii}+\epsilon E_{i-1,i+1},\qquad
 Y_\epsilon^{(3)}=\sum_{i=1}^3 C_i^2+\epsilon Z^2 .
\]
Here squares are symmetric tensors of covectors. This positive semidefinite form is Hankel. Indeed in rows $(i-1,i)$ and columns $(i,i+1)$ the minor of $C_i$ is $-\epsilon$ and that of $Z$ is one, and these account for all nonzero minors. The three independent column covectors may be completed to a basis. The image has dimension four and contains no simple covector. In these coordinates an element has matrix with nonzero columns confined to the block
\[
 \begin{pmatrix}
   a&d&\epsilon b\\
   \epsilon c&b&d\\
   d&\epsilon a&c
 \end{pmatrix}.
\]
Rank at most one gives $d^2=\epsilon a^2=\epsilon b^2=\epsilon c^2$ and $ab=\epsilon cd$. If $d\ne0$, taking absolute values forces $\epsilon^{3/2}=1$. Otherwise all entries vanish.

Sum these forms over the disjoint triples, extending by zero on leftover rows, to obtain $Y_\epsilon$. Its image contains no simple covector by restriction to each triple. Let $K_\epsilon=\ker Y_\epsilon$ and impose on the leftover rows precisely the constraints of Section~\ref{p3:lower} to obtain $W_\epsilon$. As $\epsilon\downarrow0$ the four-dimensional spans on each triple tend to $\Span(E_{11},E_{22},E_{33},Z)$, even though the limiting positive semidefinite form drops rank. Thus $W_\epsilon$ tends to the space constructed there. It has dimension $p(m)$ and $I(W_\epsilon)=0$ for sufficiently small $\epsilon$, by openness of injectivity.

A sum of squares of a basis of $W_\epsilon$ has every Gram range in $K_\epsilon$ by the dual support. The real zeros prescribed on the remaining one or two rows in Section~\ref{p3:lower}, if any, then force every Gram range into $W_\epsilon$. Thus its Gram tensor is unique and its length is $p(m)$. Add a sufficiently small positive multiple of the identity on $K_\epsilon$ to this tensor. The length stays at least $p(m)$ by closedness, and is at most $p(m)$ by Theorem~\ref{dualsharp} since $\rk Y_\epsilon=4\lfloor m/3\rfloor\ge m-3$. The new form is still on the boundary and has no real projective zeros, since $K_\epsilon^\perp=\im Y_\epsilon$ contains no simple covector.
\end{proof}

\clearpage

\secname{The excess-three case}\label{cns:25}\label{low}
We proceed by induction through the four rows of the following table, seeking a contradiction to the existence of a form of length at least $t$. In each test take the primary graph of Section~\ref{fixedsetup}.
\[
\begin{array}{c|rrr}
 m&t&D&H\\ \hline
 6&17&3&2\\
 9&25&3&3\\
 12&33&3&4\\
 15&41&3&5
\end{array}
\]
For \eqref{prior}, orders $2,3,4,5$ use \eqref{small}, Proposition~\ref{prop:fourplanes} and Theorem~\ref{th:54}. Up to $m-2$, orders congruent to one are covered by Corollary~\ref{cor:seven}, those congruent to two have excess at most two by Theorem~\ref{th:threshold} and congruence, and smaller multiples of three have already been treated. Sections~\ref{orders} and~\ref{fifteen} finish the induction.

\begin{lemma}\label{exact}
For each test, at $\rho=2$ every support $W\subseteq L$ satisfies $d(W)\le1$, and $d(L)=1$.
\end{lemma}
\begin{proof}
Otherwise the first level of Lemma~\ref{iter} exists. Lemma~\ref{startblock} gives a block with $\Delta=2$, $b\ge4$ and $j\ge6$. Minimize at two. Lemma~\ref{minimum} and Proposition~\ref{drop} give $m\ge4+4+h(6)=21$, a contradiction. Now use \eqref{primary}.
\end{proof}

\subp{Positive steps.}
Call $W'$ a successor of $W$ if there is a nonzero positive semidefinite form $H'$ on $W$, extended by zero on its orthogonal complement, with $W'=W\cap\ker H'$ a support and
\begin{equation}\label{sign}
         M_{H'}(\Phi)=\inn{H'}{Q_\Phi}\ge0\qquad (\Phi\in S(W)).
\end{equation}
A descendant is obtained by finitely many such steps, allowing the empty sequence. For $H'=\sum_{i=1}^s h_i^2$ with independent covectors on $W$ the positive projection
\begin{equation}\label{plus}
                 S(W)\longrightarrow(\Lambda^2_+B^*)^s,\qquad
                     \Phi\longmapsto(\pi_+ L_\Phi h_i)_i
\end{equation}
has kernel $S(W')$ by the sign calculation of \eqref{M}--\eqref{dimS}. Here $\Lambda^2_+B^*$ denotes the positive summand chosen in Section~\ref{primaryclasses}. The map has target dimension $3s$ and $q(W')=q(W)-s$, so $d(W')\ge d(W)$. By Lemma~\ref{exact}, $d=1$ at every descendant, including the root $L$, and \eqref{plus} is onto at each step. The same dimension count makes \eqref{stack} onto at $L$.

For a descendant $W$, consider the single map $\Phi\mapsto\pi_+L_\Phi|_{W^\perp}$ on $H_+$. It restricts to \eqref{stack} on $L^\perp$. Each further group of equations, restricted to the kernel of the preceding ones, is \eqref{plus}. Successive surjectivity gives surjectivity of the whole map and identifies its kernel with $S(W)$. This description depends only on $W$ and the base point, so on each family with fixed $\dim W$ we have an exact sequence of bundles
\begin{equation}\label{bundle}
         0\longrightarrow S(W)\longrightarrow H_+
              \longrightarrow ((W^\perp)^*)^{\oplus3}\longrightarrow0 .
\end{equation}
All kernels here are continuous on a constant-dimensional family by constant rank. Fix $\epsilon\in\{1,-1\}$ so that the squared Euler class of the plane complementary to $H_+$ is $\theta=(x+\epsilon z)^2$. The sign is global by the fixed determinant coefficient in Section~\ref{sec:coh}. Using the three copies in \eqref{bundle} and the omitted plane, we obtain
\begin{equation}\label{last}
            p_1(S(W))=-\theta,\qquad
            \theta=0\text{ at level }q(W)=0 ,
\end{equation}
the last assertion following because $S(W)$ is a line there.

\secname{Families of chains and their cohomology}\label{cns:26}\label{closedsec}
Fix a compact semialgebraic subset $Z$ of the part $\rho=2$ of the graph. We call its initial support $L(\xi)$ at $\xi\in Z$ the root of the order at $\xi$. At each $\xi\in Z$ order descendants of $L(\xi)$ by $W'\preceq W$ if $W'$ is a descendant of $W$. Use the disjoint union of the Grassmannians for supports of different dimensions.

\begin{lemma}\label{closed}
Over $Z$ the space of descendants and the relation $\preceq$ are compact semialgebraic, even if the root $L(\xi)$ changes dimension.
\end{lemma}
\begin{proof}
Semialgebraicity follows by projection, since each proper step decreases dimension. For closedness pass to subsequences with fixed dimensions at each stage and convergent subspaces. All limits are supports by compactness of $\GG(F)$. A limiting step may require several steps.

First suppose that $W_i\to W$ with $W$ already known to be a descendant of the limiting root, and a single step takes $W_i$ to $W_i'\to W'$. The spaces $S(W_i)$ converge to $S(W)$, since any limit lies in $S(W)$ and both dimensions are $3q(W)+1$ by the equality for descendants in Section~\ref{low}. Diagonalize the step forms as
\[
 H_i=\sum_{j=1}^d \lambda_{ij}h_{ij}^2,\quad
 \lambda_{i1}\ge\cdots\ge\lambda_{id}>0,\qquad h_{ij}\longrightarrow h_j,
\]
where the $h_{ij}$ are orthonormal and supported on $W_i$ under the metric identification. Take a subsequence for which each consecutive ratio has a limit and break into groups at ratios tending to zero. Within a group all weights divided by its first weight have positive limits. The limiting joint kernel in $W$ is $W'$.

Impose the groups on $W$ in order. Each intermediate subspace contains $W'$ and hence supports $F$. For the first group, dividing \eqref{sign} by $\lambda_{i1}$ and taking limits gives the required sign on $S(W)$. Suppose the groups before a given group have been imposed, leaving $W_*$. For $\Phi\in S(W_*)$ choose $\Phi_i\in S(W_i)$ with
\[
 \Phi_i\to\Phi,\qquad
 \pi_+L_{\Phi_i}h_{ij}=0\quad\text{for all earlier indices }j.
\]
To see this, let $A_i$ collect the positive equations for the earlier indices on $S(W_i)$. In converging frames the limiting map $A$ is onto by stacking \eqref{plus} for the steps already obtained. For an arbitrary approximation $\Psi_i\to\Phi$ in these spaces, $A_i\Psi_i\to0$ because $\Phi\in S(W_*)$. When there are earlier indices, take
\[
 \Phi_i=\Psi_i-A_i^*(A_i A_i^*)^{-1} A_i\Psi_i .
\]
The inverses are bounded since $AA^*$ is positive definite. The contributions of all earlier indices to $M_{H_i}(\Phi_i)$ are nonpositive, as their positive components vanish. If $j_0$ is the first current index, we therefore have
\[
 0\le \sum_{j\ge j_0}\frac{\lambda_{ij}}{\lambda_{ij_0}}Q_{\Phi_i}(h_{ij}).
\]
Later groups disappear in the limit. The current group gives a positive semidefinite step form on $W_*$ with the required sign. Its kernel imposes exactly the current equations because the limiting weights in this group are strictly positive. This proves $W'\preceq W$.

It remains to start the induction when $L_i=\ker Y_i$ tends to a subspace of $L=\ker Y$. Use the same grouping on the positive eigenvalues of $Y_i$. The first eigenvalue tends to $\|Y\|_{\rm op}>0$ because the primary cost is nonzero. The first group consists exactly of the eigenvalues having positive limits, and its unscaled limit gives $Y$. Its kernel is $L$. Use $H_{+,i}\to H_+$ as initial domains in place of $S(W_i)\to S(W)$, since $M_{Y_i}$ is nonnegative there. For the first group the limiting map is onto with kernel $S(L)$ by \eqref{stack} and Lemma~\ref{exact}. For each subsequent group the preceding correction argument applies, giving steps starting at $L$. All intermediate kernels contain $\lim L_i$, a support by compactness of the feasible tensors. Thus $\lim L_i$ is a descendant, even when it is a proper subspace of $L$. Applying the single-step argument along a chain, also keeping any marked intermediate vertices, proves both closedness claims.
\end{proof}

\subp{Spaces of chains.}
A point of the order complex is a finite chain with nonnegative weights summing to one, where zero weights are discarded. More explicitly, record the base point and, for each possible $j=q(W)$, a weight $w_j$ and the matrix $w_j\Pi_W$ of the weighted orthogonal projection, with zero matrix at weight zero. At most one positive vertex has a given $j$. These spaces are compact semialgebraic by Lemma~\ref{closed}, using the finitely many possible lists of dimensions. This model allows weights to tend to zero without retaining irrelevant vertices.

For a fixed vertex $W$ let $\mathcal L(W)$ be the order complex of its proper descendants. For $q(W)>0$ define
\begin{align*}
 \mathcal C_W&=\{\lambda\in I(W)^*:\lambda(Q_\Phi)\ge0
                                  \text{ for all }\Phi\in S(W)\},\\
 b(W)&=\dim I(W)-\dim\Span\{Q_\Phi:\Phi\in S(W)\}.
\end{align*}
The lineality space $\mathcal C_W\cap(-\mathcal C_W)$ has dimension $b(W)=\beta_A(W)$.

\begin{lemma}\label{link}
For an integer $d_0\ge1$ and $q(W)>0$, the space $\mathcal L(W)$ is nonempty and $\widetilde H^j(\mathcal L(W))=0$ for $0\le j<d_0$ if at least one of the following holds.
\begin{enumerate}
\item There is no feasible tensor positive definite on $W$.
\item Some $\lambda\in\mathcal C_W$ gives a nonzero quadratic form on $S(W)$.
\item $b(W)\ge d_0+1$.
\end{enumerate}
\end{lemma}
\begin{proof}
Call a Gram tensor on $W$ eligible if a proper descendant contains its range. The incidence of chains in $\mathcal L(W)$ with a Gram tensor supported on every positive vertex is compact, as seen by taking limits or using $(w_j\Pi_W)X=w_jX$ at each vertex. This is a closed condition even when $w_j$ tends to zero. Projection to chains has nonempty compact convex fibres, determined by the smallest vertex.

For a fixed eligible $X$, any two proper descendants $W_1,W_2$ containing its range have a common descendant $W_1\cap W_2$ containing that range. Starting on $W_1$, restrict the steps from $W$ to $W_2$ to the current intersection. A restriction of a positive semidefinite form has kernel the intersection with its kernel. Zero restrictions may be omitted. The sign is preserved since $S$ decreases under inclusion and $Q_\Phi$ is supported on the current intersection. Each intersection supports $X$. Interchanging the two roles proves the assertion in both orders. A vertex of minimum dimension among those supporting $X$ is therefore a least vertex, since its intersection with any other such vertex must coincide with it and be a descendant of the other. The fibre over $X$ contracts by moving all weight to that vertex. The Vietoris--Begle theorem \cite{Sky} applied to both projections identifies the cohomology of the chain space with that of the eligible tensors.

In case 1 all tensors are eligible by the zero-cost separation of Lemma~\ref{indexlem}. Their nonempty compact convex set is contractible. Otherwise choose a strictly feasible tensor on $W$. A tensor is eligible precisely when it minimizes some cost in
\[
             \Sigma_W=\mathcal C_W\cap\{\|\lambda\|=1\}.
\]
Indeed the first step gives a nonzero cost by pairing its nonzero slack with the strictly feasible tensor, and conversely duality supplies such a step for every minimizing tensor. Consider the compact incidence of minimizers and costs in $\Sigma_W$. Fibres over costs are nonempty convex. Fibres over eligible tensors are spherical sections of pointed convex cones. In fact a cost minimized together with its negative at the same tensor must be constant on a relative open ball in the affine space of differences $I(W)$, and hence zero. Each such nonempty section is contractible by normalized linear interpolation. Thus the eligible tensors have the cohomology of $\Sigma_W$.

In case 2, interpolate in $\Sigma_W$ to a unit cost outside the lineality space. Its opposite does not belong to the cone, so normalization always works. If case 2 fails and case 3 holds, $\Sigma_W$ is a sphere of dimension $b(W)-1\ge d_0$. These arguments also prove nonemptiness under each hypothesis.
\end{proof}

\begin{lemma}\label{truncate}
Let $\mathcal D_j$ be the space of chains over $Z$ supported in levels $q\le j$. If every vertex of level $j>0$ satisfies a hypothesis of Lemma~\ref{link} for $d_0$, then
\[
                   H^{d_0}(\mathcal D_j)\longrightarrow H^{d_0}(\mathcal D_{j-1})
\]
is injective. The same holds when attaching only the cones from a compact semialgebraic subfamily of such vertices. Pullback from $Z$ to the full space of chains is injective in all degrees.
\end{lemma}
\begin{proof}
Let $\mathcal V_j$ be the indicated compact family of vertices and $B_j$ the pairs of a vertex $W$ with a chain in $\mathcal L(W)$. The forgetful map $f_j:B_j\to\mathcal V_j$ is a compact surjection with fibres as in Lemma~\ref{link}. By Vietoris--Begle \cite{Sky}, $f_j^*$ is an isomorphism through degree $d_0-1$ and injective in degree $d_0$. If the family is empty there is nothing to prove.

Attach the mapping cylinder of $f_j$ to $\mathcal D_{j-1}$ by the map forgetting $W$ on $B_j$. The weight of $W$ is the cylinder coordinate, with the remaining weights scaled by one minus that coordinate. This identifies the compact pushout with the indicated Hausdorff space of chains. Collapsing $\mathcal D_{j-1}$ gives the mapping cone of $f_j$. The pair is compact semialgebraic and triangulable \cite{BCR}. In the reduced cohomology sequence of this cone the map induced by $f_j$ in degree $d_0-1$ is onto and that in degree $d_0$ is injective. Thus the relative group in degree $d_0$ vanishes. The long exact sequence of the pair gives the required injection. This argument uses only the chosen compact family of vertices, so also proves the restricted version. Finally the full space projects onto $Z$ with contractible fibres, since each fibre has a greatest vertex $L$. Apply Vietoris--Begle once more. No continuous choice of the greatest vertex is required.
\end{proof}

\secname{The first three tests and the remaining vertices}\label{cns:27}\label{orders}
At six rows let $Z$ be any compact semialgebraic subset of $\rho=2$. At nine, twelve and fifteen take $Z$ in $\{\rho=2\}\setminus\mathcal C$. For a positive-level vertex failing all the tests of Lemma~\ref{link} in degree $d_0$, strict feasibility holds, separation as in \eqref{terminal} gives a balanced family, and $\beta_A(W)\le d_0$. We need only balance here.

\subp{Counting the possible vertices.}
Let $N$ span the images of $S(W)$. Then $S_N(W)=S(W)$, $\beta_N(W)=\beta_A(W)$ and $n>0$ by $\dim S(W)=3q+1$. If $n=1$, then $3q+1=\dim S(W)\le4$ gives $q=1$, and $W$ contains the full row. All $Q_\Phi$ vanish there. The mixed count gives
\[
             \beta_A(W)\ge4(t-3)-10(m-1)+a-2 .
\]
This gives at least $9,11,13,15$ at the four orders respectively, since $a\ge3h+2\ge5$ by Lemma~\ref{exact}. If $n\ge2$, Lemmas~\ref{compress} and \ref{gap} give $g\le\exc(n)-1\le1$. Thus \eqref{normal} holds with $g=0$, even though $\beta_A(W)$ need not be zero. By \eqref{p3:eq} and $d(W)=1$,
\begin{equation}\label{screen}
 n=3j+1,\qquad q=j+r,\qquad e=3j+1-r,\qquad
             3R=8b+2,\quad b=m-n,\quad j\ge1 .
\end{equation}
Since $R\le4b-l_0$ and $l_0\ge3$, $b\ge3$. The congruence in \eqref{screen} gives $b\equiv2\bmod3$, hence $b\ge5$.

At six rows no such $n$ exists. For the other tests exclude $n=m-5$ as follows. Project the row factors in \eqref{normal} onto $A'=U^\perp$. Full rows project to zero. With $K=L\cap(A'\otimes B)$ the projected simple maps lie in $S(K)$ and their row factors span at least $n-k=a-5$ dimensions. By Lemma~\ref{exact},
\[
                    \dim S(K)=a-3h-2\le a-5.
\]
Thus $h=1$ and the selected simple maps are a basis. Their column factors are pairwise nonproportional. Otherwise two independent rows with the same column line span a plane isotropic for $\sigma$ by \eqref{p3:flat}. Its projection onto the two-dimensional quotient by $D_\Pi$ has dimension at most one. A nonzero combination $v\in D_\Pi\cap A'$ then has $R_v=g\otimes\gamma\ne0$, making $T^*g$ simple by \eqref{p3:flat}. This is impossible. The point would belong to $\mathcal C$, contrary to the choice of $Z$.

At six and nine rows Lemmas~\ref{link} and \ref{truncate} with $d_0=4$ now apply at every positive level. Since $\theta=0$ at level zero by \eqref{last}, we get $\theta|_Z=0$.

\subp{The remaining counts.}
Outside $\mathcal C$ we have $a\ge6$ since $a=5$ gives $h=1$ and $S(K)=0$. By \eqref{screen} and \eqref{retained} only the following cases still require attention.
\[
 \begin{array}{c|rrrc}
 m&n&R&q&\text{lower bound for }\beta_A(W)\\\hline
 12&4&22&1+r&r(8+r)\\
 15&4&30&1+r&r(10+r)\\
 15&7&22&2+r&r(5+r)
 \end{array}
\]
At twelve rows, in degrees up to eight, only $q=1$, $n=e=4$, $r=0$ can be exceptional. At fifteen rows this is still the only possible exception at level one. In degree eight at level two we must also consider $n=7$, $r=0$. In degree twelve at level three only $n=7$, $r=1$ remains. Above level three all vertices satisfy a hypothesis of Lemma~\ref{link} in degree twelve.

\begin{lemma}\label{exception}
On every compact semialgebraic family of the exceptional level-one vertices just described, $\theta=0$.
\end{lemma}
\begin{proof}
The four column lines in \eqref{normal} are distinct. Otherwise a two-by-three grid would save at least two squares by \eqref{compression} and Proposition~\ref{prop:smallblocks}, contradicting $q=1$. The four rank-one lines are exactly the rank-one locus in the projectivization of $S(W)$, by the independent row factors. They vary locally continuously. Indeed choose $b_0$ with evaluation $S(W)\to N$ invertible, then compose its inverse with evaluation at a second column $b_1$ giving distinct eigenvalues. These choices persist locally, and the four eigenlines identify the four simple maps. The bundle $N$ is continuous since it is the constant-dimensional span of the images. In a local labeling each line admits two choices of unit vector. Choose one vector on each line, retaining the choices as an unordered set. Local relabeling only permutes these choices. The resulting cover has degree $2^4=16$, so transfer makes pullback injective over $\FF_3$ \cite[\S3.G]{Hat}. Keeping an ordering would introduce a factor of $4!$, so transfer would no longer give injectivity modulo three.

The intersection $W_0=W\cap(N\otimes B)$ has constant dimension twelve. On a compact family of these vertices, choose continuously a positive definite Gram tensor on $W$ with polynomial in a fixed convex ball about $F$ disjoint from $\{\ell\le t-1\}$. Project pointwise strictly feasible tensors to nearby supports, shrink the neighborhoods and average by a semialgebraic partition of unity. Take the Schur complement of the block on the orthogonal complement of $W_0$ inside $W$. This uses $R=t-11$ squares and leaves a positive definite representative on $W_0$ whose polynomial has length at least eleven.

On the cover, use \eqref{cost} on the coefficients relative to the four chosen unit vectors. The cost is independent of their ordering and varies continuously. Indeed the six cross polarizations are a basis of $I(W_0)$ by \eqref{pair}. Its optimal slack on $W_0$ has rank exactly one. It is nonzero and every optimizer has rank at least eleven on a twelve-dimensional space. The optimizing Gram tensor therefore has rank eleven and is unique. Two distinct optimal ranges would give a larger range after averaging. Two optimal tensors on the same range would yield a nonzero relation on a minimal range.

These optimizers vary continuously. In local frames the relation spaces $I(W_0)$ vary continuously by constant dimension. At a limiting parameter mix any feasible tensor with a small positive proportion of the chosen positive definite tensor. Project its difference from that tensor onto the nearby relation spaces and add the nearby positive definite tensor. The approximants are feasible for parameters sufficiently close. The trace bound gives sequential compactness, and this approximation, followed by sending the mixing proportion to zero, makes every subsequential limit optimal. Uniqueness proves continuity.

Let $\mathcal N$ be the kernel line of the optimal tensor in $W_0^*$. The cost is positive definite on the three-plane $\sum_i\xi_i=0$. The map $\Phi\mapsto\pi_+L_\Phi|_{\mathcal N}$ on this three-plane is injective. Indeed the rank-one slack is supported on $\mathcal N$, so vanishing of the positive projection would make the cost nonpositive by \eqref{M}--\eqref{dimS}. This evaluation on $W_0^*$ is well defined since $S(W)=S_N(W_0)$. The two bundles have equal rank, giving an isomorphism onto $(\mathcal N^*)^{\oplus3}$. The remaining quotient is a real line. Thus $p_1(S(W))=0$ on the cover, and by transfer also on the original family. Apply \eqref{last}.
\end{proof}

\subp{The first level.}
Let $\mathcal E_1\subseteq\mathcal D_1$ consist of the singleton level-one chains failing all hypotheses of Lemma~\ref{link} for $d_0=4$. This set is semialgebraic, since strict feasibility and the sign test are finite-dimensional polynomial conditions with quantifiers. Lemma~\ref{exception} gives $\theta=0$ on each compact semialgebraic subset of $\mathcal E_1$.

Take a compact semialgebraic subset $K'$ of its complement in $\mathcal D_1$. Its vertices of weight one at level one form a compact set $G'$ of nonexceptional vertices. Attach all their lower cones to $\mathcal D_0$. By Lemma~\ref{truncate} with $d_0=4$ and \eqref{last}, $\theta$ vanishes on the resulting compact subspace, hence in a neighborhood of it by compatible triangulation. For all vertices sufficiently near $G'$ their entire lower cones lie in this neighborhood by compactness and the closed order relation. Consequently, for some $\delta>0$ each chain in $K'$ with top weight $w>1-\delta$ has its top vertex in this range. Replace that weight by $\max(0,(w-1+\delta)/\delta)$, rescaling the others proportionally. At weight one the vertex is fixed. Linear interpolation of the top weights gives a homotopy into the neighborhood. If $G'$ is empty one can simply push the top weights to zero. Thus $\theta|_{K'}=0$.

By the covering argument of Section~\ref{primaryclasses}, $\theta^2|_{\mathcal D_1}=0$ at both twelve and fifteen rows. At twelve rows all higher levels give injections in degree eight by Lemma~\ref{truncate} and the table above. Hence $\theta^2|_Z=0$ there.

\subp{Three products.}
Use the partition by $\rho=1$, the fixed ranks on $\rho=0$, and $\rho=2$, splitting the last part into $\mathcal C$ and its complement only at nine and twelve rows. By Section~\ref{primaryclasses} and Theorem~\ref{cube}, the products in the second column vanish on $\mathcal Z$.
\[
\renewcommand{\arraystretch}{1.24}\begin{array}{c|c|c|c}
 m&\text{product}&\text{extra factor}&\text{result after multiplication}\\ \hline
 6 &\theta\,z\prod_{i=1}^2(x-iy)&z&x^4z^2\\
 9 &\theta\,(xz)\,z\prod_{i=1}^3(x-iy)&x&x^7z^2\\
 12&\theta^2(xz)\,z\prod_{i=1}^4(x-iy)&x&x^{10}z^2
\end{array}
\]

Using $yz=z^3=0$ gives the last column, contradicting \eqref{top} at each successive order. Thus $P(6)=16$, $P(9)=24$ and $P(12)=32$ by Section~\ref{p3:lower}. It remains to handle the two seven-row cases in the table for $m=15$.

\secname{Compatibility of the two seven-row levels}\label{cns:28}\label{sevenjoin}
For the remainder of the induction take $m=15$, $t=41$, with $Z$ as in Section~\ref{orders}. Use coefficients in $\FF_3$. For $q=2,3$ let $E_q$ consist of all descendant vertices at that level with the following structure. The images of $S(W)$ span a seven-dimensional $N$, and $W_0=W\cap(N\otimes B)$ and $S(W)$ have the form \eqref{normal} with $r=q-2$, $e=7-r$. Thus $\dim W_0=19+q$ and $\dim W-\dim W_0=22$. We include vertices without strict feasibility. Along either family the spaces $N,W_0,S(W)$ and the full row space $U_0$ are continuous by constant rank.

\begin{lemma}\label{join}
Take compact semialgebraic families of vertices in $E_2,E_3$ and any compact semialgebraic family of comparable pairs between them. On the union of these vertices and the entire edges of the indicated pairs, with common endpoints identified, $\theta=0$.
\end{lemma}
\begin{proof}
We construct a single bundle map over the edges, after pullbacks injective in degree four. Separate arguments at the vertices alone would not control this union.

\subp{Representatives and relations.}
On each compact vertex family choose continuous semialgebraic positive definite starting tensors $X_\pm$ on the whole $W_\pm$, using the minus sign at level two. Locally project a feasible representative to nearby supports and add a small positive multiple of the identity there before averaging as in Lemma~\ref{exception}. All polynomials stay in one convex ball about $F$ avoiding length at most $40$. Completing $22$ squares leaves a positive definite representative on $W_0$ of length at least $19$. There is at most one repeated pair of column lines. Three equal lines give a $(3+r)\times3$ grid, and two disjoint equal pairs give a $(4+r)\times2$ grid by using two common columns. Since $r=0,1$, Proposition~\ref{prop:smallblocks} bounds the two lengths by $2(3+r)$ and $5+r$, respectively. Either grid saves at least $3+r>q$ squares, contrary to \eqref{compression}.

Let $c=3re+\binom e2$. With all directions distinct, $I(W_0)$ has dimension $c$ and is spanned by $Q_\Phi$ for $\Phi\in S(W)$. Indeed the mixed blocks between a full and a hyperplane row have dimension three, while \eqref{pair} gives one between distinct hyperplanes. The polarizations of $Q$ give these blocks. At a repeated pair its block grows from one to three and its polarization vanishes. Adjoin to each vertex a choice
\[
        \Span Q(S(W))\subseteq I'\subseteq I(W_0),\qquad \dim I'=c .
\]
The fibre is a point or $\R\PP^2$, each acyclic over $\FF_3$. We vary the whole tensor only by $I'$. Via the Schur complement this is optimization on $W_0$ with the same variations.

\subp{The edge and its choices.}
For $W_-\subset W_+$ we have $S_-\subset S_+$, where $S_\pm=S(W_\pm)$, and the seven-dimensional row spans coincide. Let $R_*$ be the upper full row line. Since $7+4-10=1$, the intersection $S_-\cap(R_*\otimes B^*)$ has dimension at least one. Two independent maps would force a full row below by \eqref{rank1}. Thus the intersection is $R_*\otimes\gamma_*$ for a unique column line $[\gamma_*]$. In the lower decomposition, group the rows by their column lines. A simple map lies in one such group, by comparison of row coordinates. Hence passing to the upper decomposition releases this marked row and projects the remaining groups modulo $R_*$. If its group has dimension two we mark only $R_*$ in that group.

Require $I'_-\subseteq I'_+$ on the edge. When the marked line is distinct from the upper column lines,
\[
             I'_+\cap\Sym^2 W_{0,-}=I'_- .
\]
Indeed the assertion holds for the full relation spaces. If a repeated pair persists, the quotients by $\Span Q$ on both sides identify with the same three-dimensional alternating block, and one chooses the same line there. If the marked line coincides with an upper line, the upper relations are full and the lower choice is free. In this case the intersection has two extra dimensions. Keep both choices in the edge interior and only the relevant one at each endpoint. This is a compact incidence by the closed inclusions and the weighted projection model of Section~\ref{closedsec}. Its fibres are points or $\R\PP^2$, so pullback is injective by Vietoris--Begle.

\subp{A continuous family of costs.}
Work in $N/U_0$ with its quotient metric. For each singleton group choose unit representatives $u_i,\gamma_i$. Let $\alpha_i$ be the dual row coordinate, zero on all other groups. Write $\xi_i$ for the coefficient of $u_i\otimes\gamma_i$ in the projected map, and set
\[
 d_{ij}=\|\gamma_i\wedge\gamma_j\|,\qquad
 w_i=\|\alpha_i\|^{-1}\prod_{j\ne i}d_{ij}^2,\qquad
 a_i=\pm w_i\xi_i,\quad f_0=\sum_i a_i .
\]
Count directions with multiplicity in the product. Omit a repeated group from the sum, setting its weights to zero. Use the cost
\begin{equation}\label{weighted}
                  \lambda(Q_\Phi)=\sum_i a_i^2-f_0^2.
\end{equation}
Use only the cross blocks between singleton groups, extending by zero on other blocks. On unit rows the polarization is a fixed nonzero multiple of the volume dual of $\gamma_i\wedge\gamma_j$. Its dual functional, scaled to give the desired coefficient, can therefore be extended to the ambient space with norm at most
\[
             C\,w_i w_j\|\alpha_i\|\,\|\alpha_j\|/d_{ij}.
\]
Terms involving colliding lines tend to zero, including the corresponding linear coordinates since $w_i\|\alpha_i\|$ tends to zero. The remaining terms are continuous locally after labeling. Indeed choose a column at which evaluation modulo full rows is invertible, and compose its inverse with evaluation at a second column separating the distinct ratios. The spectral projections for separated groups are continuous, including the projection onto a whole double group.

Along an edge match the signs of common singleton maps by projecting and normalizing their row factors. Count the choices with multiplicity $2^7$ in total. A repeated pair persisting on both levels gives multiplicity four per effective choice. A collision with the marked direction gives multiplicity two, since the upper singleton retains its sign while both lower weights vanish. At the lower endpoint this gives the original multiplicities and at the upper endpoint twice the original multiplicities. This defines a continuous multiset of signed data on the edge space, forgetting the opposite endpoint at a vertex. The estimates above ensure continuity at collisions. In particular both signs of a surviving upper singleton occur equally often.

Pullback to the finite graph of these choices is injective over $\FF_3$. Indeed weighted summation of locally constant functions on the graph is locally constant on the base by continuity of the multiset. This gives a transfer on the direct image of the constant sheaf. Higher direct images vanish by proper base change and finiteness of the fibres \cite{Stacks}. Hence the same transfer acts in cohomology, and its composite with pullback is multiplication by $128$, a unit in $\FF_3$.

On the lower level decrease the marked weight continuously to zero, leaving it zero if already in a double group. On the upper level use the transition weights $\widetilde a_i^+=\|\gamma_i\wedge\gamma_*\|^2a_i^+$. They restrict to exactly the unmarked lower terms. Indeed if a unit lower row projects to length $c_i$, its upper coefficient gains the factor $c_i$ and the lower dual row norm is $1/c_i$ times the upper norm. The remaining factor in the product is the displayed squared distance. At a marked collision both restricted terms are zero. Thus the transition costs agree on $I'_-$, and their linear functionals $f_0$ agree on $S_-$. The upper weights can finally be restored by linear interpolation.

\subp{Ranks and fibres.}
At a positive definite start minimize the cost over positive semidefinite tensors in the given translate of $I'$. Use the seven-row Schur complement. Duality as in \eqref{dual}, now on $I'$, gives a slack $T_0^*T_0$ of rank $s_0$ on $W_0$. Write $p_+$ for the number of nonzero weights minus one, the positive index of \eqref{weighted}. Then $p_+\le3s_0$, $s_0\le q$. On $\ker f_0$ the cost is nonnegative, with kernel the omitted groups and the full row maps. The positive projection of the slack equations on that kernel has rank at most $3s_0-p_+$. Indeed vanishing of the positive projection on $\ker f_0$ forces the cost and the full exterior equations to vanish, by \eqref{M}. Thus the positive definite part contributes $p_+$ dimensions independently of this kernel.

Below, $p_+\ge4$ except possibly at the end of the marked decrease with another repeated pair, where $p_+=3$. If $s_0=1$ there, the positive projection is saturated and the slack kills both repeated hyperplane rows by \eqref{rank1}. Their two-by-three grid saves two further squares, exceeding the one remaining. Hence $s_0=2$ throughout. The argument also applies with all lower relations allowed at a marked collision.

Above, $p_+=5$ with six nonzero weights, $4$ at a marked collision with one additional zero weight, and $3$ in the presence of an upper double group. A rank-one slack is possible only in the last count and would kill both that group and the full row. By Proposition~\ref{prop:smallblocks} the resulting three-by-three grid saves $9-6=3$ more squares with only two remaining. Thus $s_0=2$ or $3$.

If $s_0=2$ above, the slack kills the full row. To prove this, a nonzero slice of $T_0$ on that row contributes three positive-projection dimensions for rank one and four for higher rank. Indeed a simple two-form with zero positive part is zero, so the kernel is the common line of the nonzero slice covectors, or zero. Since $3s_0-p_+\le3$, only rank one with a double group needs examination. Its three dimensions exhaust the allowance in one target line tensored with the positive three-space. Projecting the double-group equations onto the orthogonal target line then gives zero positive part. Each such equation for a single row is a simple two-form, hence zero. Thus the two hyperplane rows also map into the first target line. The slack kernel contains at least eight dimensions of a three-by-three grid, saving at least $8-6=2$ further squares by Proposition~\ref{prop:smallblocks}, although only one remains.

For $s_0=q$ the optimum is unique of residual rank $19$. Its range is the entire slack kernel and a nonzero feasible difference there would permit a rank drop. For $s_0=q-1$ the kernel has dimension $20$ and contains the full row. If no optimizer fills it, averaging shows that all ranges coincide in dimension $19$, again giving uniqueness. Otherwise the relative boundary of the optimal set consists precisely of its rank-$19$ members. Its affine dimension is at least
\[
                 4(20-4)-10\cdot6+6=10.
\]
Indeed the six independent row evaluations give six annihilators of the mixed multiplication image after removing the full row, and all these mixed relations lie in $I'$ since the full-row blocks are spanned by polarizations. They give feasible variations about a relative interior optimizer. The rank-$19$ fibre is then a sphere of dimension at least nine by radial projection.

\subp{Joining the optimizations.}
With continuous positive definite starts and fixed-dimensional moving $I'$, the graph of optimizers is closed. In fact mix a limiting feasible tensor with a small positive proportion of the starting tensor, project the difference from the start onto nearby relation spaces and add the nearby start. The resulting tensors are feasible nearby. Letting the proportion tend to zero proves optimality of every limit. Compactness follows from the trace bound.

On the closed set $C_*$ of marked collisions optimize at $X_-$ with the transition cost and \emph{all} lower relations. The unique optimizer $Y_*$ is continuous there by the preceding argument, since the dimension of the full relation space is constant there. It represents the polynomial of $X_-$. Extend it to starting tensors $A_*$ on the lower supports, positive definite off $C_*$, with polynomials still in the chosen ball. Indeed use a semialgebraic neighborhood retraction onto $C_*$ from compatible triangulation, project the retracted tensors to the current $W_-$ and add distance to $C_*$ times the identity on $W_-$. Shrink the neighborhood and use a semialgebraic cutoff to mix with $X_-$. For empty $C_*$ use $X_-$ throughout.

After the lower weight decrease use starts $(1-u)X_-+uA_*$ for $0\le u\le1$ with variations $I'_-$. At the only possibly singular junction, $u=1$ on $C_*$, the start itself is the unique optimum even with all relations. Every optimal limit is feasible with value no larger than that of the start, hence equals $Y_*$. Extend the transition functionals $f_0$ to $H_+$ by orthogonal projection onto $S_\pm$. Interpolate these two extensions with lower optimization fixed at $A_*$. Their restrictions to $S_-$ agree.

Now use the upper transition cost with starts $(1-v)A_*+vX_+$ and variations $I'_+$ for $0<v\le1$. Every feasible limit as $v\to0$ is supported on $W_-$. Indeed a defining covector of $W_-$ in $W_+$ restricts on $W_{0,+}$ to a simple covector of the marked row, choosing a complement in its group if necessary. All upper relations have zero quadratic value there. Positivity makes the limiting tensor kill this covector.

Off $C_*$ the intersection identity puts the limit in $A_*+I'_-$. Conversely any lower feasible $Y$ is approximated by $(1-v)Y+vX_+$, first approximating $Y$ on nearby lower slices if the edge varies. Hence the optimum converges to the unique lower one. On $C_*$ the limit belongs to $Y_*+I(W_{0,-})$ and has value no larger than $Y_*$, so uniqueness for the full lower problem applies. Finally restore the upper weights. Use consecutive subintervals for the stages just described. All endpoint data retained there depend only on the corresponding vertex and its choices.

\subp{One map on the union.}
Adjoin a rank-$41$ optimum $\widehat X$ on the full support. By the preceding limits the incidence is compact, since rank at most $41$ suffices. Its fibres are points or spheres of dimension at least nine by the rank calculation after completing $22$ squares. Pullback is injective in degree four by Vietoris--Begle. On this incidence take $\mathcal N=\ker\widehat X\subset V^*$ and the map
\begin{equation}\label{joinmap}
 H_+\longrightarrow\R\oplus(\mathcal N^*)^{\oplus3},\qquad
 \Phi\longmapsto\big(f_0(\Phi),\pi_+L_\Phi|_{\mathcal N}\big).
\end{equation}
Both ranks are $58$. Equations on $W^\perp$ first restrict the kernel to $S(W)$ by \eqref{bundle}. Restriction to $W_0$ identifies $\mathcal N/W^\perp$ with the kernel of the residual optimum by completing squares. For $\Phi\in S(W)$ only the $W_0$ coordinates enter $L_\Phi$. When $f_0(\Phi)=0$, vanishing positive projections on the slack covectors force the full exterior equations there, as above.

For $s_0=q$ the kernel is therefore contained in $S$ of the shortest residual range. Such a range has no relation. It cannot contain a full row, since the six remaining row evaluations would yield at least $4(19-4)-60+6=6$ mixed relations. Thus \eqref{SW} bounds the kernel dimension by one. For $s_0=q-1$ the slack kernel has just the four full-row maps in its $S$ space. Any extra map, together with the ten mixed relations counted above, would save two squares by Lemma~\ref{lem:full} in dimension twenty. The extra covector cutting out the shortest range is nonzero on that row, since the shortest range cannot contain it. The positive part of wedging with this nonzero covector leaves only one dimension. At the singular junction use the full lower optimum $Y_*$ in the first case.

Thus \eqref{joinmap} has corank at most one. The cofactor isomorphism on orientation double covers in Section~\ref{sec:coh} yields $p_1(H_+)=3p_1(\mathcal N^*)=0$ modulo three. Since $p_1(H_+)=-\theta$, the successive injections prove the lemma.
\end{proof}

\secname{Fifteen rows}\label{cns:29}\label{fifteen}
We finish the argument on the full chain space. All closures below are over the compact set $Z$ of Section~\ref{orders}. Let $V_3=\overline{E_3}$ in level three. If $W\in V_3$ has a descendant $W_-\in E_2$, then $W\in E_3$. Indeed $W$ retains a full row by compactness. The images of $S(W)$ span at most seven dimensions by constant rank of $S(W)$ and passage to the limit, and at least seven by $W_-$. As in Lemma~\ref{join}, the full-row maps meet $S(W_-)$ in exactly a line. Releasing the marked row gives a standard subspace of dimension $22$ in $W\cap(N\otimes B)$. A larger intersection would leave at most $44-23=21$ squares outside, and adding $P(7)=19$ contradicts $t=41$. The span of $S(W_-)$ and the full-row maps already has dimension ten. This proves the assertion.

\subp{Restriction to the cones over $V_3$.}
Let $D(G)$ be $\mathcal D_2$ with the lower cones from a compact semialgebraic family $G$ at level three attached. Put $D_*=D(V_3)$. Then
\[
                  H^{12}(\mathcal D_3)\longrightarrow H^{12}(D_*)
\]
is injective. For a class restricting to zero choose a neighborhood of $D_*$ where it vanishes, by compatible triangulation. By compactness and the closed order, there is a closed semialgebraic neighborhood $V_3'$ of $V_3$ in level three whose entire cones are in that neighborhood. Let $G$ be the complement of its interior. Both $G$ and $G\cap V_3'$ avoid $E_3$, so all their vertices satisfy a test of Lemma~\ref{link} in degree twelve by Section~\ref{orders}. For either family the relative cohomology of its attachment modulo $\mathcal D_2$ vanishes through degree twelve by the mapping cone proof of Lemma~\ref{truncate}. Relative Mayer--Vietoris for $D(G)$ and $D(V_3')$ gives injectivity of restriction to $D(V_3')$ in relative degree twelve. Lift the original class relative to $\mathcal D_2$. Its restriction there to the pair $(D(V_3'),\mathcal D_2)$ is a boundary from $H^{11}(\mathcal D_2)$. Subtract the same boundary upstairs and apply injectivity.

\subp{The two pieces.}
Let $B_*$ be the chains in $D_*$ supported entirely in $E_2$ and $E_3$. On any compact semialgebraic subset of $B_*$ replace each weight by $(w-\delta)_+$ and normalize, with $0<\delta<1/2$. Interpolation gives a homotopy, and the retained vertices and pairs come from compact families where the original relevant weights were at least $\delta$. Lemma~\ref{join} gives $\theta=0$ on this subset.

On compact semialgebraic subsets of $\mathcal D_2$ avoiding the singleton chains of $E_2$ one has $\theta^2=0$. Indeed the weight-one vertices of level two satisfy the degree-eight test. Attach their lower cones to $\mathcal D_1$, use Lemma~\ref{truncate} and $\theta^2|_{\mathcal D_1}=0$, and lower the top weights as in Section~\ref{orders}.

Now let $K'$ be compact semialgebraic in $D_*\setminus B_*$. Delete level three and renormalize wherever possible, and take the closure of the lower chains obtained. This closure avoids singleton chains of $E_2$. For a limiting top weight less than one, such a singleton would either put the limit in $B_*$ or give a vertex in $V_3\setminus E_3$ with an $E_2$ descendant. For limiting weight one the apex belongs to $K'$ and hence to $V_3\setminus E_3$, which again has no such descendant by the closed order and the first paragraph. Add to this closure the entire lower links of all apices in $K'$. This still gives a compact semialgebraic subset of $\mathcal D_2$ avoiding the excluded singletons.

On this last set $\theta^2=0$. Attach the cones of those apices. The same mapping cone argument applies because all their lower links were included and the degree-eight test holds. Thus $\theta^2$ vanishes on the enlarged set and in a neighborhood. Lowering the top weight on $K'$ as in Section~\ref{orders} maps it into this neighborhood up to homotopy. Indeed if chains approach weight one, every limit of their entire downward segments lies in an included cone by compactness and the closed order. This proves $\theta^2|_{K'}=0$.

By the covering product $\theta^3|_{D_*}=0$. The degree-twelve injection just proved and Lemma~\ref{truncate} at all higher levels give $\theta^3|_Z=0$. On the primary graph we now have
\[
                 z\prod_{i=1}^5(x-iy)\,(xz)\,\theta^3=0 .
\]
Multiply by $x$ and use $yz=z^3=0$ to obtain $x^{13}z^2=0$, contradicting \eqref{top}. Hence $P(15)=40$. This completes Theorem~\ref{th:finite}.\hfill$\square$

\secname{Scope of the results}\label{cns:30}
\begin{conjecture}
For every integer $m\ge2$,
\[
 \BSR(m,4)=\left\lfloor\frac{8m+1}{3}\right\rfloor.
\]
\end{conjecture}

The first unsettled order is eight. For $2\le m<55$ we have $\exc(m)\le3$, so every order in this range not covered by Theorem~\ref{th:finite} has only the possibilities $p(m)$ and $p(m)+1$. The five such orders below nineteen are $m=8,11,14,17,18$, and their intervals are collected in the table near the end of this section. In particular $21\le P(8)\le22$. For the extended parameter $z_{2M}$ of \cite{OQY}, the inequalities \eqref{eq:z2mle} give $21\le z_{2M}(8,4)\le22$, and the construction of \cite[Corollary~1.2]{OQY} raises the lower end at twenty-one rows to $56$, so $56\le z_{2M}(21,4)\le57$.

\subp{Comparison with the second-order Zarankiewicz number.}
Write $z_{RL}$ for the recursive-line number, $z_2$ for the second-order number and $z_{2A}$ for the augmented number of \cite{LQ}. Irreducibility gives the last inequality in $z_{RL}\le z_2\le z_{2A}\le\BSR$. For four columns and $m\ge5$, Ouyang and Qi \cite{OQ} prove $z_{2A}=z_2$ and identify $z_2$ with $z_{RL}$ except at $12$ and $14$. Using $z_{RL}(m,4)=\lfloor(5m+6)/2\rfloor$ for $m\ge15$ \cite{CC}, we obtain for $m=6k+r\ge15$, $0\le r<6$,
\[
 p(m)-z_2(m,4)=
 \begin{cases}
 k-3,&r=0,2,\\
 k-2,&r=1,3,4,5 .
 \end{cases}
\]
Thus $P(m)>z_2(m,4)$ at $m=19$ and every $m\ge21$. At the exact orders $19,22,52$ the respective differences are $1,1,6$. More generally Theorem~\ref{th:slope} gives
\[
                 P(m)-z_2(m,4)=m/6+O(\log\log m).
\]

\subp{Agreement with the second-order and extended values.}
For $4\le m\le13$ one has $z_2(m,4)=z_{RL}(m,4)$ \cite{CC,LQ,OQ,XY}, the order $m=12$ being Corollary~\ref{cor:z212} below; at $m=14$ the value is $z_2(14,4)\in\{37,38\}$; and for $m\ge15$ it is $z_2(m,4)=\lfloor(5m+6)/2\rfloor$ \cite{CC,OQ}. At $m=2$ one has $z_2(2,4)=\BSR(2,4)=5$, since $z(2,4)\le z_2\le\BSR$; at $m=3$ we use only $z_2(3,4)\le\BSR(3,4)=8$. At the ten determined orders with $4\le m\le18$ the comparison is
\[
\begin{array}{c|rrrrrrrrrr}
m&4&5&6&7&9&10&12&13&15&16\\ \hline
\BSR(m,4)&11&13&16&19&24&27&32&35&40&43\\
z_2(m,4)&10&13&16&19&24&27&32&35&40&43
\end{array}
\]
Nine of the ten agree with $z_2(m,4)$. The exception is $m=4$, where the SOS length is one more than the second-order value:
\begin{equation}\label{eq:overtake44}
 \BSR(4,4)=z_{2A}(4,4)=z_{2M}(4,4)=11>10=z_2(4,4)=z_{RL}(4,4).
\end{equation}
Proposition~\ref{prop:fourplanes} gives the upper bound $11$. The value $z_2(4,4)=10$ is \cite{XY}, $z_{2A}(4,4)\ge11$ is \cite{QC}, and $z_{2M}(4,4)\ge11$ is \cite[\S3.2]{OQY}. This is the only order $m\ge4$ at width four with $z_{2A}>z_2$: for $m\ge5$ it is \cite[Theorem~17]{OQ}, and $m=4$ is the display above. Since $z_{2A}\le\BSR$, the strict inequalities in \eqref{eq:overtake44} also separate $z_2$ from both extended parameters; the two extended parameters coincide here, and neither class contains the other in general, since one drops the maximum-cardinality condition and the other permits sharing.

\subp{The extended parameter above five rows.}
The extended second-order number $z_{2M}(m,4)$ of \cite{OQY} keeps the requirement that $S$ be a maximum rectangle-free cell set but allows the pairs in $E$ to share one endpoint, counting only irreducible displays. An irreducible extended display of size $s$ is a sum of $s$ squares, so
\begin{equation}\label{eq:z2mle}
                              z_2(m,4)\le z_{2M}(m,4)\le\BSR(m,4).
\end{equation}
Ouyang, Qi and Yu \cite[Corollary~1.2]{OQY} prove for $m\ge15$ that
\[
 z_{2M}(m,4)-z_2(m,4)\ \ge\ a(m),\qquad
 a(m)=
 \begin{cases}
  2,&m=25\ \text{or}\ m\ge27,\\
  1,&m\in\{19,21,22,23,24,26\},\\
  0,&\text{otherwise}.
 \end{cases}
\]
Writing $L(m)=\lfloor(5m+6)/2\rfloor+a(m)$ and using the values of Theorem~\ref{th:finite} gives
\[
\begin{array}{c|rrrrrrrrrrrr}
m&19&22&25&28&31&34&37&40&43&46&49&52\\ \hline
z_2(m,4)&50&58&65&73&80&88&95&103&110&118&125&133\\
L(m)&51&59&67&75&82&90&97&105&112&120&127&135\\
\BSR(m,4)&51&59&67&75&83&91&99&107&115&123&131&139\\ \hline
\BSR(m,4)-L(m)&0&0&0&0&1&1&2&2&3&3&4&4
\end{array}
\]
For $m\ge15$ the lower bound of \cite{OQY} strengthens \eqref{eq:z2mle} to
\[
 L(m)\le z_{2M}(m,4)\le\BSR(m,4).
\]
The two endpoints agree in the first four columns of the table. Hence
\begin{equation}\label{eq:z2mfour}
            z_{2M}(m,4)=\BSR(m,4)\qquad(m=19,22,25,28).
\end{equation}
For $19$ and $22$ this is the exact value of \cite[Corollary~1.2]{OQY}. For $25$ and $28$ it follows from the lower bound of \cite{OQY} together with $\BSR(25,4)=67$ and $\BSR(28,4)=75$ of Theorem~\ref{th:finite}; those two orders were left open there, where only $\BSR(25,4)\le68$ and $\BSR(28,4)\le76$ were available. For $m\ge25$ with $m\equiv1\pmod3$ we have $a(m)=2$. Substituting $m=6k+1$ and $m=6k+4$ into $p(m)-L(m)$ gives $k-4$ in both cases. Thus
\begin{equation}\label{eq:residual}
 p(m)-L(m)=\left\lfloor\frac{m}{6}\right\rfloor-4
                        \qquad(m\equiv1\pmod3,\ m\ge25).
\end{equation}
For $25\le m\le52$ in this residue class, Theorem~\ref{th:finite} gives $\BSR(m,4)=p(m)$. Consequently,
\[
 0\le\BSR(m,4)-z_{2M}(m,4)\le\BSR(m,4)-L(m)
 =\left\lfloor\frac{m}{6}\right\rfloor-4.
\]
For $m>52$ in the same residue class, \eqref{eq:residual} still compares the two lower bounds. Our results leave open whether $\BSR(m,4)=p(m)$ there.

The four equalities in \eqref{eq:z2mfour} complement the ten smaller cases in the first table. Indeed, \eqref{eq:overtake44} handles $m=4$, and \eqref{eq:z2mle} gives equality throughout at the other nine orders since $z_2(m,4)=\BSR(m,4)$. Thus $z_{2M}(m,4)=\BSR(m,4)$ at all fourteen orders in the two tables up to $28$. For the remaining columns, $L(m)<\BSR(m,4)$ leaves the question of equality open.

\subp{The five undetermined orders below nineteen.}
At $m=8,11,14,17,18$ the value of $\BSR(m,4)$ is not known, and in each case the interval has width one. The lower bound is $\max\{z_2(m,4),p(m)\}$, using $z_2\le\BSR$ of \eqref{eq:z2mle} and $p(m)\le\BSR$ of Section~\ref{p3:lower}; the upper bound is $\BSR(m,4)\le\lfloor(8m+3)/3\rfloor$, which is $\exc(m)\le3$ for $m<55$ from Section~\ref{integerbounds}. At $m=14$ the bound $\BSR(14,4)\le38$ of Proposition~\ref{prop:14} is used, the two upper bounds coinciding there.
\[
\setlength{\arraycolsep}{11pt}
\begin{array}{c|ccccc}
m&8&11&14&17&18\\ \hline
z_2(m,4)&21&29&\{37,38\}&45&48\\
\BSR(m,4)&\{21,22\}&\{29,30\}&\{37,38\}&\{45,46\}&\{48,49\}\\
z_{2M}(m,4)&[21,22]&[29,30]&[37,38]&[45,46]&[48,49]
\end{array}
\]
The last row follows from \eqref{eq:z2mle}. At each of these five orders the two parameters $z_{2M}$ and $\BSR$ differ by at most one. An irreducible extended display attaining the upper endpoint would determine both values by \eqref{eq:z2mle}. Equality of the two parameters alone would still leave two possible common values.

\begin{corollary}\label{cor:z212}
$z_2(12,4)=32=z_{RL}(12,4)$.
\end{corollary}
\begin{proof}
Ouyang and Qi \cite{OQ} prove $z_{RL}(12,4)=32$ and leave $z_2(12,4)\in[32,33]$. The hierarchy
$z_{RL}\le z_2\le\BSR$ above and $\BSR(12,4)=32$ from
Theorem~\ref{th:finite} close the interval at its lower end.
\end{proof}

\begin{proposition}\label{prop:14}
$\BSR(14,4)\le38$, and hence $z_2(14,4)\in\{37,38\}$.
\end{proposition}
\begin{proof}
If $\BSR(14,4)\ge39$, then $\exc(14)\ge5$ and
Theorem~\ref{th:threshold} would give $14\ge M_5=518$.
Thus $\BSR(14,4)\le38$. Now use $37\le z_{RL}(14,4)$ from
\cite[Table~1]{CC} and $z_{RL}\le z_2\le\BSR$.
\end{proof}

\clearpage
\appendix
\section{The small blocks used in compression}\label{app:blocks}

The plane costs of Section~\ref{sec:global} also control sums of
squares on two or three rows. We use rational cohomology throughout
this appendix. With these coefficients the rank of an optimal slack
will be visible as an integer multiplying an Euler class.

\begin{proposition}\label{prop:smallblocks}
For $d\ge2$ one has $\BSR(d,2)\le d+1$. Moreover,
$\BSR(3,3)\le6$ and $\BSR(4,3)\le8$.
\end{proposition}
\begin{proof}
We use the symmetry of the two factors and take $\dim A=m$, $\dim B=n$.
In the three cases the length $t$ to be excluded and the maximum
possible slack rank $r_{\max}$ are
\[
\begin{array}{c|c|c}
 (m,n)&t&r_{\max}=mn-t\\ \hline
 (2,d)&d+2&d-2\\
 (3,3)&7&2\\
 (3,4)&9&3 .
\end{array}
\]
Suppose $\ell(F)\ge t$. By the trace argument in Section~\ref{sec:five}
we may assume that $F$ has a positive definite Gram tensor.
Use Euclidean metrics to identify planes with their duals.
For oriented planes $P\subset A$, $Q\subset B$ write $\sigma,\tau$
for their area forms extended by zero on the orthogonal complements.
When $m=2$ take $P=A$ with a fixed orientation.
The base $M$ is the product of the two oriented Grassmannians,
with this first factor a point for $m=2$.

\subp{The graph of optimal slacks.}
On the rectangle relations of Section~\ref{sec:basic} use the cost
$\sigma\otimes\tau$. The construction in \eqref{dual} gives the
compact semialgebraic graph $\mathcal Z$ of all optimal slacks.
Write $T=Y^{1/2}$ with target $E=\im T$, $r=\dim E$, $L=\ker T$.
At every point
\begin{equation}\label{app:cost}
 \langle T(ub),T(vc)\rangle-\langle T(uc),T(vb)\rangle
             =\sigma(u,v)\tau(b,c).
\end{equation}
The cost is nonzero and $L$ contains an optimal Gram range, so
$1\le r\le r_{\max}$. No simple covector belongs to $\im T^*$
since it would give a real projective zero of $F$. If $r=r_{\max}$ then $L$
is itself an optimal Gram range of dimension $t$, and $\imathx(L)=0$
by the argument following \eqref{ind}.

The projection $\mathcal Z\to M$ has nonempty compact convex fibres.
Thus pullback is an isomorphism in every degree by Vietoris--Begle
\cite{Sky}, and is a ring isomorphism by naturality. Put
$x=e(P)$ and $y=e(Q)$ and use the same symbols after pullback.
On $\Gr_2^+(\R^k)$, $k\ge3$, the top power of the tautological Euler
class has exponent $k-2$ and evaluates to $\pm2$. Indeed $u,v\mapsto[u+\mathrm i v]$
on orthonormal frames identifies this Grassmannian with the smooth
quadric in $\C\PP^{k-1}$. The real part identifies the tautological
complex line with the real plane up to orientation. Its Euler class
is therefore the hyperplane class up to sign. Intersecting with
$k-2$ general hyperplanes leaves two points.

For later use, a finite semialgebraic partition of $\mathcal Z$ gives
an open cover with one set for each part. In a compatible triangulation
take the barycentric subdivision, and for each part take the open set
where the sum of weights at its barycentres is positive. Normalizing
just these weights retracts the open set onto the subcomplex they
span, which lies in the part by the largest-face rule for a chain
of faces. A class vanishing on a part vanishes on its open set.
The product of one such class for each part vanishes by relative cup
product \cite{Hat}.

\subp{A rank and an Euler class.}
Let $A_0$ and $B_0$ be the orthogonal complements of the unused
rows and columns of $T$, of dimensions $a$ and $b_0$, respectively.
By \eqref{app:cost}, $P\subseteq A_0$ and $Q\subseteq B_0$.
On a part of the graph where $a=2$ and $r$ is fixed, we claim
\begin{equation}\label{app:weight}
 b_0\le r+1,\qquad
 b_0=r+1\quad\Longrightarrow\quad y=r x
 \quad\text{on that locus}.
\end{equation}
For a positive orthonormal frame $u,v$ of $P=A_0$ put
$R=T(u\,\cdot\,)$ and $S=T(v\,\cdot\,)$ on $B_0$.
If $w=\xi+\mathrm i\eta\ne0$ lies in the complex kernel of
$R+\mathrm i S$, then $R\xi=S\eta$ and $R\eta=-S\xi$. Hence
\[
 \tau(\xi,\eta)=\|R\xi\|^2+\|R\eta\|^2>0 .
\]
Indeed $R,S$ have no common kernel on $B_0$. The real-linear map
$w\mapsto\operatorname{pr}_Q\xi$ on this complex kernel is injective
since $\tau$ vanishes when its first argument lies in $Q^\perp$.
It follows that the complex kernel has dimension at most one.

If $b_0=r+1$, the kernel is a line. The spaces $B_0$ and $E$ are
continuous bundles on this locus by constant rank. Pass to their
orientation double covers if necessary. Pullback is injective over
$\mathbb Q$ by transfer. The vector of signed maximal minors of
$R+\mathrm i S$ in oriented orthonormal frames defines a nonzero
vector $w$ of the kernel, independent of those frames of $B_0$ and
$E$ by the volume identifications. Under the frame change
\[
 u'=\cos\theta\,u+\sin\theta\,v,\qquad
 v'=-\sin\theta\,u+\cos\theta\,v
\]
the matrix is multiplied by $e^{-\mathrm i\theta}$, so $w$ is
multiplied by $e^{-\mathrm i r\theta}$. Its projected real and imaginary
parts form a positive frame of $Q$ and transform by the displayed
frame change with angle $r\theta$. Thus on the cover $Q$ is isomorphic as an
oriented real plane bundle to the underlying bundle of the $r$th
tensor power of the complex line $P$. Transfer gives \eqref{app:weight} on the original locus.
Interchanging the factors gives $x=r y$ when $b_0=2$ and $a=r+1$.

\subp{Two rows.}
We induct on $d$. For $d=2$ the rank interval is empty.
If $b_0\le r$, the $k=d-b_0\ge2$ unused columns may be compressed
using the preceding orders, since $b_0\ge2$. Projection of $L$
modulo those columns has dimension $2b_0-r$. Hence
\[
 \ell(F)\le2b_0-r+(k+1)=d+1+b_0-r\le d+1 .
\]
Thus $b_0=r+1$ at every point, and $y=r x=0$ on each rank stratum
since $P$ is fixed. The cover just constructed now gives $y^{d-2}=0$,
a contradiction. Empty strata contribute empty open sets.

\subp{Three rows.}
For $r=1$, the rectangle values are the two-by-two minors of one
matrix. Its second exterior power has rank one by \eqref{app:cost},
so the matrix has rank two, with supports $P,Q$.
Thus $y=x$ by \eqref{app:weight}.

Let $d_0$ span $P^\perp$ and put $D=T(d_0\,\cdot\,)$,
$s=\rk D$. For every $c\in\ker D$, \eqref{app:cost} gives
$T(Ac)\perp\im D$. Consequently the $s$ independent coordinate
covectors of $T$ along $\im D$ are supported on the $s$ columns
$(\ker D)^\perp$. In particular $s=1$ is impossible.
We shall also use the following observation when $r=r_{\max}$.
If there are both an unused row $u$ and an unused column $c$,
$L$ contains $uB+Ac$. In both sizes $t>m+n-1$, so $L$ also
contains a nonzero $g=\sum g_{ij}u_i b_j$ on complementary rows
and columns, after subtracting its components on $uB+Ac$.
Then
\[
 (uc)\odot g-\sum g_{ij}(u_i c)\odot(u b_j)
\]
is a nonzero element of $\imathx(L)$, where $\odot$ denotes
symmetric tensor product. This is impossible.

\subp{The $3\times4$ block.}
Two independent slack covectors cannot be supported on the same
two columns. Otherwise the optimal range projects onto these
columns in dimension at most $6-2=4$, and the complementary
$3\times2$ block costs at most four squares, giving $\ell(F)\le8$.
This excludes $s=2$.

If $s=3$, then $r=3$ and $D$ is onto. Thus $T(Ac)=0$ for a generator
$c$ of $\ker D$. Choose a complement $B'$ to $\R c$ and write
$L=Ac\oplus L'$ with $L'\subset A\otimes B'$ of dimension six.
The map
\[
 A\otimes L'\longrightarrow \Sym^2 A\otimes B',
 \qquad u\otimes(vb)\longmapsto (uv)\otimes b
\]
has source and target of dimension eighteen. It is injective,
since a kernel element $\sum u_i\otimes g_i$ would give the relation
$\sum (u_i c)\odot g_i$ in $\imathx(L)$, and the mixed block
$Ac\otimes L'$ embeds in $\Sym^2 L$. But $c\in Q^\perp$, so there is a
nonzero $f\in Q^\perp\cap B'$ with $Df\ne0$. The functional
\[
 (uv)\otimes b\longmapsto\langle T(uf),T(vb)\rangle
\]
is well defined by \eqref{app:cost}, vanishes on the image and
is nonzero at $d_0^2\otimes f$. This contradiction excludes $s=3$.

We have $s=0$, hence $a=2$. For $r=2$ the two-column exclusion gives
$b_0\ge3$. For $r=3$ the observation about an unused row and column
gives $b_0=4$. Therefore $y=r x$ on each rank stratum by
\eqref{app:weight}. Using the open cover associated with the rank strata gives
\[
 0=(y-x)(y-2x)(y-3x)=-6xy^2 ,
\]
since $x^2=y^3=0$. The class $xy^2$ evaluates to $\pm4$ on the
base and pulls back injectively. This proves the assertion for
$3\times4$.

\subp{The $3\times3$ block.}
At $r=2$ either $s=0$, so $a=2$, or $s=2$, so $D$ is onto and
$b_0=2$. The two supports cannot both have dimension two by
the observation above. The rank-two locus is thus the disjoint
union of two open sets $U,V$ in $\mathcal Z$, defined by
$(a,b_0)=(3,2),(2,3)$, respectively. Indeed rank two is open here,
as are the conditions $a=3$ and $b_0=3$. By \eqref{app:weight},
\[
 x-2y=0\text{ on }U,\qquad 2x-y=0\text{ on }V .
\]
On the closed rank-one locus $Z_1$ we have $x-y=0$.
Lift $x-y$ to $H^2(\mathcal Z,Z_1;\mathbb Q)$. Put
$K_U=\mathcal Z\setminus U$ and $K_V=\mathcal Z\setminus V$.
They are closed subcomplexes of a compatible triangulation, with
union $\mathcal Z$ and intersection $Z_1$. Relative simplicial
cochains split as
\[
 C^*(\mathcal Z,Z_1)=
 C^*(\mathcal Z,K_U)\oplus C^*(\mathcal Z,K_V),
\]
since each simplex outside $Z_1$ lies in exactly one of $K_U,K_V$.
Let $u,v$ be the ordinary cohomology classes of the two components
of the lift. Then
\[
 u+v=x-y,\qquad (x-2y)u=(2x-y)v=uv=0 .
\]
Indeed $u$ vanishes on an open neighborhood of $K_U$ retracting
onto $K_U$, and similarly for $v$ and $K_V$. These neighborhoods
cover $\mathcal Z$, giving $uv=0$. The first neighborhood together
with $U$ is another cover, giving $(x-2y)u=0$, and similarly for $v$.
Now $M=S^2\times S^2$ and the ring on $\mathcal Z$ is
$\mathbb Q[x,y]/(x^2,y^2)$. Thus $u=\alpha(x+2y)$ and
$v=\beta(2x+y)$. Their sum gives $\alpha=-1$, $\beta=1$, whereas
$uv=5\alpha\beta\,xy\ne0$. This last contradiction proves the proposition.
\end{proof}

\clearpage
\section*{Acknowledgments}
We thank Carles Marín for carefully reading an earlier version of this paper, pointing out a gap in our original argument for the seven-row case, and suggesting several useful simplifications.
\end{document}